\documentclass[11pt]{amsart}
\usepackage[T1]{fontenc}
\usepackage[utf8]{inputenc}
\usepackage{lmodern}
\usepackage{amsmath,amssymb,amsthm,mathtools}
\usepackage{microtype}
\usepackage[margin=1.12in]{geometry}
\usepackage{enumitem}
\usepackage{xcolor}
\usepackage[colorlinks=true,linkcolor=blue,citecolor=blue,urlcolor=blue]{hyperref}

\numberwithin{equation}{section}

\newtheorem{theorem}{Theorem}[section]
\newtheorem{proposition}[theorem]{Proposition}
\newtheorem{lemma}[theorem]{Lemma}

\newtheorem{corollary}[theorem]{Corollary}
\theoremstyle{definition}
\newtheorem{definition}[theorem]{Definition}
\theoremstyle{remark}
\newtheorem{remark}[theorem]{Remark}

\newcommand{\C}{\mathbb C}
\newcommand{\R}{\mathbb R}
\newcommand{\N}{\mathbb N}
\newcommand{\re}{\operatorname{Re}}

\newcommand{\End}{\operatorname{End}}
\newcommand{\OO}{\mathcal O}
\newcommand{\SL}{\mathrm{SL}}
\newcommand{\SO}{\mathrm{SO}}
\newcommand{\SU}{\mathrm{SU}}
\newcommand{\su}{\mathfrak{su}}
\newcommand{\1}{\mathbf{1}}

\newcommand{\Pc}{\mathcal{P}}
\newcommand{\cM}{\mathcal{M}}

\newcommand{\U}{\mathcal{U}}
\newcommand{\supp}{\operatorname{supp}}
\newcommand{\TV}{\operatorname{TV}}
\newcommand{\op}{\mathrm{op}}
\newcommand{\id}{\operatorname{id}}
\newcommand{\dd}{\,\mathrm d}
\newcommand{\norm}[1]{\left\lVert #1\right\rVert}
\newcommand{\abs}[1]{\left\lvert #1\right\rvert}
\newcommand{\ceil}[1]{\left\lceil #1\right\rceil}

\newcommand{\gf}{\mathfrak{g}}
\newcommand{\af}{\mathfrak{a}}
\newcommand{\kf}{\mathfrak{k}}
\newcommand{\nf}{\mathfrak{n}}
\newcommand{\tf}{\mathfrak{t}}
\newcommand{\zf}{\mathfrak{z}}

\newcommand{\ad}{\operatorname{ad}}

\newcommand{\Ad}{\operatorname{Ad}}
\newcommand{\tr}{\operatorname{tr}}

\title[Lower bounds for matrix coefficients] 
{Lower bounds for matrix coefficients on a real reductive group with applications}

\author{Heiko Gimperlein}
\author{Bernhard Kr\"otz}
\date{}

\begin{document}

\begin{abstract}
We prove lower bounds for matrix coefficients of irreducible Harish--Chandra modules for a real reductive group $G$. The bounds hold on balls of arbitrary radius in $G$ and are explicit in the radius and in the $K$-types. Applications include a Paley--Wiener theorem for Harish--Chandra modules which is sharp up to constants depending only on $G$. This is a quantitative formulation of the Helgason conjecture, and we identify the sharp constants for $SL(2,\mathbb{R})$. We further characterize the joint eigenfunctions of certain growth on the Riemannian symmetric space $G/K$ by their boundary values. Finally, we show that the crown domain of $G/K$ is a Runge domain in the complexification of $G/K$, and we characterize the eigenfunctions which extend holomorphically beyond the crown.
\end{abstract}

\maketitle
\tableofcontents

\section{Introduction}\label{sec:intro}

Upper and lower bounds for matrix coefficients are a fundamental ingredient in harmonic analysis on real reductive groups. Harish--Chandra's estimates for tempered matrix coefficients are at the basis of the theory of the Schwartz space and of the Plancherel formula, see \cite{HC-harmonic-I}. Globalization theorems for Harish--Chandra modules are obtained from lower bounds, as shown in \cite{BK} in their proof of the Casselman--Wallach theorem \cite{C}, \cite[Chapter~11]{W2}. Also the Paley--Wiener theorem for Harish--Chandra modules of \cite{GKKS}, which implies Schmid's theorem on the minimal globalization and the Helgason conjecture, can be viewed as a dual form of a lower bound.

In this article we establish lower bounds on balls of arbitrary radius which are explicit in both the radius and the $K$-types and which are
essentially optimal. This contrasts with earlier results, such as in \cite{BK}, where the radius is required to grow with the $K$-type, and improves exponentially on the estimates in \cite{GKKS}.

Applications include a sharp version of the Paley--Wiener theorem for Harish--Chandra modules, a characterization of the growth of eigenfunctions on Riemannian symmetric spaces, and of their holomorphic extension.

\subsection{Lower bounds for matrix coefficients}
\label{subsec:intro-lower}
Let $G$ be a real reductive algebraic group, $K\subset G$ a maximal
compact subgroup and $G=KAN$ an Iwasawa decomposition, with Lie algebras
$\gf$, $\kf$, $\af$ and $\nf$.
We fix an inner product on $\gf$ which is compatible with the
Cartan--Killing form. The ball
\[
  B_R:=K\exp\bigl(\{X\in\af:\|X\|\leq R\}\bigr)K\qquad(R>0)
\]
of radius $R$ in $G$ consists of elements which move the base point $z_0 = K$ of $G/K$ by a distance at most $R$.

Let $V$ be a Harish--Chandra module for $(\gf,K)$ and $\widetilde V$ its contragredient. For $v\in V$ and $\xi\in\widetilde V$ this article estimates  the matrix coefficient
\[
  m_{v,\xi}(g):=\xi(g\cdot v)\qquad(g\in G),
\]
in terms of the function
\[
  \varkappa(t):=\log\coth\frac t2\qquad(t>0)
\]
for $t$ proportional to $R$. Note that $\varkappa(t)\sim|\log t|$ for $t\to0$ and $\varkappa(t)\sim2e^{-t}$ for $t\to\infty$.

The size of $v$ is measured  by a $G$-continuous norm $p$ on $V$, that is, a norm for which the completion of $(V,p)$ is a Banach
representation of $G$ with $V$ as its space of $K$-finite vectors. We let $V=\bigoplus_{\tau\in\widehat K}V[\tau]$ be the
decomposition of $V$ into $K$-isotypical components, let $|\tau|$ be the norm of an extremal weight of $\tau\in\widehat K$, and put
$V_{\leq L}:=\bigoplus_{|\tau|\leq L}V[\tau]$ for $L\geq0$.\\

Results uniform in $V$ are obtained for a class of Harish--Chandra modules which we call \emph{fine}, see Definition \ref{def:fine-module}.
It contains all irreducible Harish--Chandra modules, their finite direct sums, and all spherical principal series. 

\begin{theorem}\label{thm:intro-lower}
Let $V$ be a fine Harish--Chandra module, let $p$ be a $G$-continuous norm on $V$, and let
$E\subset\widetilde V$ be a finite set which generates $\widetilde V$
as a $\U(\gf)$-module.
Then there exist constants $c_1,c_2>0$, depending only on $G$, and
constants $C>0$ and $N,d\geq0$ such that
\begin{equation}\label{eq:intro-lower}
  \sup_{\substack{g\in B_R\\ \xi\in E}}|m_{v,\xi}(g)|
  \;\geq\;
  C\,(1+L)^{-N}\,e^{-(c_1L+d)\,\varkappa(c_2R)}\,p(v)
\end{equation}
for all $R>0$, all $L\geq0$ and all $v\in V_{\leq L}$. The same lower bound holds for all Harish-Chandra modules $V$ with constants above depending on $V$.
\end{theorem}
This is Theorem \ref{thm lower bound} below. Since $e^{-\varkappa(t)}=\tanh\frac t2$, the exponential factor in \eqref{eq:intro-lower} equals $\bigl(\tanh\frac{c_2R}{2}\bigr)^{c_1L+d}$. 
For a fixed radius $R$ it decays  exponentially in $L$, at a rate which
tends to zero exponentially fast as $R\to\infty$. This is the regime
which is relevant for analytic vectors.
Meanwhile, for $R\geq1+c_2^{-1}\log(1+L)$ it is bounded from below by a
positive constant, so that \eqref{eq:intro-lower} becomes a lower bound
with a polynomial loss in $L$ on balls whose radius grows logarithmically in $L$. Bounds of the latter type are the key ingredient of the proof of the Casselman--Wallach theorem in \cite{BK}. 

The form of \eqref{eq:intro-lower} is dictated by the simplest example.
Let $G=\SU(1,1)$ act on the unit disc $\mathbb D=G/K$, with the metric
normalized to have curvature $-1$ (which differs from the normalization
above by a constant factor).
For $n\in\N$ the harmonic function $z\mapsto z^n$ is the Poisson
integral of the function $e_n(e^{i\theta})=e^{in\theta}$ on the
boundary, and hence a matrix coefficient of a spherical principal
series: $(g\cdot0)^n=m_{e_n,\xi}(g^{-1})$ for $g\in G$, where $\xi$ is
the $K$-fixed vector in the contragredient.
As the points at distance $R$ from the origin are those of absolute
value $\tanh\frac R2$, we obtain
\[
  \sup_{g\in B_R}|m_{e_n,\xi}(g)|
  =\Bigl(\tanh\tfrac R2\Bigr)^{n}
  =e^{-n\varkappa(R)}
  \qquad(R>0,\ n\in\N).
\]
Hence the exponential factor in \eqref{eq:intro-lower} cannot be
improved in general, except for the values of the constants.
Put differently, Theorem \ref{thm:intro-lower} asserts that the matrix
coefficients of an arbitrary fine Harish--Chandra module are bounded
from below in the same way as the powers $z^n$ on the hyperbolic disc.

\subsection{A sharp Paley--Wiener theorem}
\label{subsec:intro-PW}
By duality, lower bounds for matrix coefficients on $B_R$ correspond to the possibility of obtaining vectors by means of test functions which are supported in $B_R$. Let $V^\infty$ be the smooth Fr\'echet globalization of moderate growth
of $V$, let $V^\omega\subset V^\infty$ be the space of analytic vectors, and let
\[
  V^{\min}:=C_c^\infty(G)*V.
\]
Schmid's theorem on the minimal globalization \cite{Sch,KaSch} asserts that
$V^{\min}=V^\omega$. 

Note that both spaces are filtered in a natural way, $V^{\min}=\bigcup_{R>0}V_R^{\min}$ and
$V^\omega=\bigcup_{r>0}V_r^\omega$. Here, for $R>0$ let $C_R^\infty(G)$ be the space of smooth functions on $G$ with support in $B_R$, and
\[
  V_R^{\min}:=C_R^\infty(G)*V .
\]
For $r>0$ let $V_r^\omega$ be the space of all $v\in V^\infty$ for
which the orbit map $K\to V^\infty$, $k\mapsto k\cdot v$, extends
holomorphically to
\[
  K_\C(r):=K\exp(i\kf_r)\subset K_\C,
  \qquad\text{where}\quad \kf_r:=\{X\in\kf:\|X\|<r\}.
\]
Equivalently, we show that a vector $v=\sum_{\tau}v_\tau\in V^\infty$ belongs to $V_r^\omega$ if and only if $\sup_{\tau}e^{r'|\tau|}p(v_\tau)<\infty$ for all $r'<r$.

The Paley--Wiener theorem for Harish--Chandra modules in \cite{GKKS} compares the two filtrations.
Theorem \ref{thm:intro-lower}, in its dual form, gives an optimal answer up
to constants.

\begin{theorem}\label{thm:intro-PW}
There exist constants $c_1,C_1,c_2,C_2>0$, depending only on $G$, such
that the following assertions hold for all $r,R>0$.
\begin{enumerate}[label=(\roman*),ref=(\roman*)]
\item\label{part:thm:intro-PW:1}
For every Harish--Chandra module $V$,
\[
  r<C_1\varkappa(c_1R)
  \quad\Longrightarrow\quad
  V_R^{\min}\subset V_r^\omega .
\]
\item\label{part:thm:intro-PW:2}
For every fine Harish--Chandra module $V$,
\[
  r>C_2\varkappa(c_2R)
  \quad\Longrightarrow\quad
  V_r^\omega\subset V_R^{\min}.
\]
\end{enumerate}
\end{theorem}

Part \ref{part:thm:intro-PW:1}, the geometric inclusion, is essentially
contained in \cite{GKKS}; see
Proposition \ref{prop geometric inclusion}.
Part \ref{part:thm:intro-PW:2}, the analytic inclusion, is
Theorem \ref{thm: sharp PW}. It contains Schmid's theorem and hence, as explained in \cite[Appendix~B]{GKKS}, the
Helgason conjecture. 
Theorem \ref{thm:intro-PW} is sharp in the following sense: if $V$ is
fine and infinite dimensional, then the spaces $V_r^\omega$ are
strictly decreasing in $r$, so that an inclusion
$V_r^\omega\subset V_R^{\min}$ can only hold if
$r\geq C_1\varkappa(c_1R)$, and an inclusion
$V_R^{\min}\subset V_r^\omega$ can only hold if
$r\leq C_2\varkappa(c_2R)$.
Thus the function $\varkappa$ describes the relation between the two
filtrations precisely, up to the constants.  The estimate in part \ref{part:thm:intro-PW:2} gives an exponential (and sharp) improvement of the condition
$cr> (\log R)^2/R^2$ in \cite{GKKS}  and extends it all $R>0$.

Our approach allows to determine the sharp constants for $G=\SL(2,\R)$. Here $K=\SO(2)$, and we write
$v=\sum_{j\in\mathbb Z}v_j$ for the expansion of $v\in V^\infty$ with respect to the characters $k_\theta\mapsto e^{ij\theta}$ of $K$, where
$k_\theta$ is the rotation by the angle $\theta$.

\begin{theorem}\label{thm:intro-sl2}
Let $G=\SL(2,\R)$, let $V$ be a Harish--Chandra module, and let
$\|\cdot\|$ be a $K$-invariant $G$-continuous Hilbert norm on $V$.
Then, for every $R>0$,
\[
  V_R^{\min}
  =\Bigl\{v\in V^\infty:\
    \sup_{j\in\mathbb Z}\,(1+|j|)^N
    \Bigl(\coth\frac{R}{\sqrt8}\Bigr)^{|j|/2}\|v_j\|<\infty
    \ \text{ for all }N\in\N\Bigr\}.
\]
In particular, with
$\Phi(R):=\sqrt2\,\varkappa(R/\sqrt2)
 =\sqrt2\log\coth\frac{R}{\sqrt8}$ one has
\[
  \bigcup_{r>\Phi(R)}V_r^\omega
  \ \subset\ V_R^{\min}\ \subset\
  V_{\Phi(R)}^\omega ,
\]
and both inclusions are proper if $V$ is infinite dimensional.
\end{theorem}

This is Theorem \ref{main theorem SL2} below.  Note that the theorem holds for all Harish--Chandra modules.
While for general $G$ the optimal constants in Theorems \ref{thm:intro-lower} and \ref{thm:intro-PW} remain to be
determined, we address $G=\SO_e(1,n)$ in Remark \ref{rem:SO1n-endpoint}.

\subsection{Growth of eigenfunctions on $G/K$}
\label{subsec:intro-growth}
On $Z=G/K$, with base point $z_0=K$ and $M=Z_K(\af)$. we fix the distance function $d$.
By the Helgason conjecture \cite{6J} every joint eigenfunction $f$ of the algebra of $G$-invariant differential operators on $Z$ is the Poisson transform $f=\Pc_\lambda(v)$ of a unique hyperfunction $v$ on the boundary $K/M$, for suitable spectral parameters $\lambda\in\af_\C^*$.

Let $v=\sum_{\tau\in\widehat K}v_\tau$ be the expansion of $v$ into
$K$-types. It is a classical theme to relate the growth of $f$ to the regularity
of $v$: By theorems of Lewis \cite{L} in real rank one, and Oshima--Sekiguchi \cite{OS} and Wallach \cite{W1},
\cite[Section~11.9]{W2} in general, the function $f$ is of moderate growth, i.e.~$|f(z)|\leq Ce^{a\,d(z,z_0)}$ for some $a,C>0$, if and only if $v$ is a distribution in the sense that the $L^2(K/M)$-norm $\|v_\tau\|_2$ is bounded by $C(1+|\tau|)^N$ for some $C,N>0$.

Theorem \ref{thm:intro-lower} allows the characterization of dual Gevrey classes.

\begin{theorem}\label{thm:intro-growth}
Let $f=\Pc_\lambda(v)$ be a joint eigenfunction on $Z=G/K$ with
boundary value $v=\sum_{\tau\in\widehat K}v_\tau$.
Then the following assertions are equivalent:
\begin{enumerate}[label=(\roman*),ref=(\roman*)]
\item\label{part:thm:intro-growth:1} The function $f$ is of at most double-exponential growth, i.e.\ there
exist constants $a,C>0$ such that $|f(z)|\leq C\exp\bigl(e^{a\,d(z,z_0)}\bigr)$ for all $z\in Z$.
\item\label{part:thm:intro-growth:2} There exist constants $0<q<1$ and $C>0$ such that $\|v_\tau\|_2\leq C\exp\bigl((1+|\tau|)^q\bigr)$ for all $\tau\in\widehat K$.
\end{enumerate}
\end{theorem}

A quantitative formulation of this theorem, which relates $a$ and $q$, is shown in Theorem \ref{thm:se-growth-coefficients}.
Condition \ref{part:thm:intro-growth:2} means that $v$ belongs to the
dual Gevrey globalization of the spherical principal series. Thus the eigenfunctions of at most double-exponential growth lie
between those of moderate growth and general eigenfunctions in the same way
as the dual Gevrey globalization lies between the distribution and the hyperfunction globalizations.
For harmonic functions on the unit disc related results go back to \cite{CK}.

\subsection{Holomorphic extension and the crown domain}
\label{subsec:intro-crown}
Joint eigenfunctions on $Z$ extend holomorphically to a natural domain in the complexification of $Z$. To describe it, we assume that $G$ is a connected real form of a simply connected complex semisimple Lie group $G_\C$. Then $Z_\C=G_\C/K_\C$ is a smooth affine variety which contains $Z$ as a totally real submanifold. The crown domain \cite{AG}  is the $G$-invariant domain
\[
  \Xi:=G\exp(i\Omega)\cdot z_0\subset Z_\C,   \qquad  \Omega:=\bigl\{X\in\af:|\alpha(X)|<\tfrac\pi2      \text{ for all restricted roots }\alpha\bigr\}.
\]
It is Stein \cite{BHH}, \cite{GK}, and every joint eigenfunction on $Z$ extends holomorphically to it \cite{KSt}, \cite{KS}.
\begin{theorem}\label{thm:intro-Runge}
The following assertions hold.
\begin{enumerate}[label=(\roman*),ref=(\roman*)]
\item\label{part:thm:intro-Runge:1}
The crown domain $\Xi$ is a Runge domain in $Z_\C$: every holomorphic
function on $\Xi$ can be approximated, uniformly on compact subsets of
$\Xi$, by regular functions on the affine variety $Z_\C$.
\item\label{part:thm:intro-Runge:2}
For every $r>0$ the fibers of the map
$K_\C(r)\times\Xi\to Z_\C$, $(k,z)\mapsto k\cdot z$, are connected.
\end{enumerate}
\end{theorem}

These are Theorems \ref{thm:main-Runge} and \ref{thm:main-fibers}, and the second assertion follows from the first one.
We conclude that a holomorphic function $f$ on $\Xi$ extends to the larger domain $Z_\C(r):=K_\C(r)\,\Xi$ if and only if the orbit map $K\to\OO(\Xi)$, $k\mapsto f(k^{-1}\cdot\,)$, extends holomorphically to $K_\C(r)$. Combined with the Helgason conjecture we obtain in Theorem \ref{thm:filtered-Poisson}, for all $r>0$, an isomorphism
\[
  \Pc_\lambda:\ V_{\lambda,r}^\omega   \ \xrightarrow{\ \sim\ }\ \bigl\{f\in\Pc_\lambda(V_\lambda^{-\omega}):  f\text{ extends holomorphically to }Z_\C(r)\bigr\},
\]
where $V_\lambda$ is the spherical principal series with the parameter $\lambda$, $V_\lambda^{-\omega}$ is its hyperfunction globalization, and $V_{\lambda,r}^\omega=(V_\lambda)_r^\omega$.

Thus the size of the domain to which an eigenfunction extends holomorphically is governed by the exponential decay of the $K$-types
of its boundary value. In combination with Theorem \ref{thm:intro-PW} this relates holomorphic
extension and convolution: Corollary \ref{cor:Poisson-filtration} shows that if $\lambda\in\af^*$ is real and $\varphi_\lambda$ is the corresponding spherical function, then the functions $\phi*\varphi_\lambda$ with $\phi\in C_R^\infty(G)$ extend holomorphically to $Z_\C(r)$ for $r<C_1\varkappa(c_1R)$. Conversely every joint eigenfunction with spectral parameter $\lambda$ which extends holomorphically to $Z_\C(r)$ for some $r>C_2\varkappa(c_2R)$ is of this form.

\bigskip 
\noindent
{\bf Declaration of AI use.} During the preparation of this article, the authors used various versions of GPT (OpenAI) and Claude (Anthropic) to assist with writing, editing, and proofreading. Beyond this, Appendix C and the proof of Lemma A.3 in its final form emerged from a genuine mathematical dialogue between the authors and Astra 2 (OpenAI). The mathematical ideas and arguments in the remainder of the article originate from the authors. The authors have carefully reviewed the AI-assisted contributions and take full responsibility for the entire manuscript.

\section{Harish--Chandra modules and their globalizations}

We discuss the standard globalizations of Harish-Chandra modules in the context of analytic globalizations. At the end we 
specify the class of fine modules used in the quantitative reductions.

\subsection{Group notation}

We use the same setup and notation as in \cite[Section~2]{GKKS}.
Throughout, $G$ denotes the group of real points of a connected
reductive algebraic group defined over $\R$, and we fix an Iwasawa
decomposition $G=KAN$. The Lie algebras of $G$, $K$, $A$, and $N$
are denoted by the corresponding lowercase German letters
$\gf$, $\kf$, $\af$, and $\nf$.
We write $\Sigma=\Sigma(\gf,\af)\subset\af^*$ for the restricted
root system and $W$ for the corresponding Weyl group.
For each $\alpha\in\Sigma$, we denote the corresponding coroot
by $\alpha^\vee\in\af$, and we write
$\Sigma^+=\Sigma(\af,\nf)$ for the positive system defined by $\nf$.
The Weyl half-sum $\rho\in\af^*$ is defined by
$\rho(X)=\frac12\tr\ad(X)\big|_\nf$ for $X\in\af$.
The dimension of the root space $\gf^\alpha$ corresponding to
$\alpha$ is denoted by $m_\alpha$.

Let $\langle\cdot,\cdot\rangle$ be an inner product on $\gf$
compatible with the Cartan--Killing form $\kappa$.
That is, $\zf(\gf)\perp[\gf,\gf]$ and
\[
  \langle X,Y\rangle=-\kappa(X,\theta(Y))
  \qquad(X,Y\in[\gf,\gf]),
\]
where $\theta:\gf\to\gf$ is the Cartan involution with
fixed-point algebra $\kf$.
Note that $\langle\cdot,\cdot\rangle$ induces a positive definite
Hermitian form on $\gf_\C$ and on its dual $\gf_\C^*$.

\par We let $M=Z_K(\af)$ be the centralizer of $\af$ in $K$. Let $T\subset K$ be a maximal torus and write $\widehat K$ for the unitary dual of $K$. We introduce a natural length function on $\widehat K$ by 
defining $|\tau|\geq 0$ as the norm of an extremal weight $\lambda_\tau \in i\tf^*$ of $\tau$. 

\subsection{Harish--Chandra modules and their smooth moderate-growth completions}
By a $(\gf,K)$-module $V$ we mean a $\gf$-module that is also
a locally finite $K$-module, with compatible actions:
\[
  k\cdot X\cdot v=\Ad(k)X\cdot k\cdot v
  \qquad(k\in K,\ X\in\gf,\ v\in V).
\]

We also require that the differential of the $K$-action
coincide with the restriction of the $\gf$-action to $\kf$.
All modules are complex, and $\U(\gf)$ denotes the complex
universal enveloping algebra $\U(\gf_\C)$.
For $\tau\in\widehat K$, we denote by $V[\tau]$ the corresponding
$K$-isotypical component and call $V$ admissible if $V[\tau]$
is finite dimensional for every $\tau\in\widehat K$.

A Harish--Chandra module is an admissible  $(\gf,K)$-module which is finitely generated as a $\gf$-module. 
By a globalization or completion of $V$ we mean a
$G$-representation on a complete locally convex space $E$
such that the space $E^{K-\mathrm{finite}}$ of $K$-finite
vectors is isomorphic to $V$ as a $(\gf,K)$-module.
If $E$ is a Banach space (respectively, a Fr\'echet space,
a Hilbert space, etc.), we speak of a Banach globalization
(respectively, a Fr\'echet globalization, a Hilbert globalization,
etc.) of $V$.

For a norm $p$ on the complex vector space $V$ we write $V_p$ for the Banach completion 
of the normed space $(V,p)$. Let $V$ be a Harish--Chandra module. We say that $p$ is $G$-continuous if $V_p$ is a Banach globalization of $V$. Such norms exist but are rare and rigid. The Casselman--Wallach theorem asserts that any two $G$-continuous norms 
$p,q$ are polynomially comparable on $K$-types: 
there exists a constant $C>0$ such that 
\begin{equation} \label{pq compare} p|_{V[\tau]}\leq C ( 1 + |\tau|)^C q|_{V[\tau]}\qquad (\tau \in \widehat K), \end{equation} 
see \cite[Theorem~1.1]{BK}.
Equivalently, $V_p^\infty\simeq V_q^\infty$ as Fr\'echet
representations. Consequently, $V$ admits, up to isomorphism,
a unique smooth moderate-growth Fr\'echet globalization $V^\infty$.
We note that

\begin{equation}\label{def V smooth}  V^\infty = \{ v=(v_\tau)_{\tau\in \widehat K} \in \prod_{\tau\in \widehat K} V[\tau]\mid (\forall N>0)\  \sup_{\tau} (1+|\tau|)^N p(v_\tau)<\infty\}\end{equation} 
and emphasize that the right-hand side is independent of $p$ in view of \eqref{pq compare}.

\subsection{Analytic globalizations}

Let $V$ be a Harish--Chandra module.
The space $V^\omega$ of analytic vectors of $V$ is defined
to be the space of analytic vectors in $V^\infty$,
i.e., $V^\omega:=(V^\infty)^\omega$.
Completeness of $V^\omega$ in its analytic-vector topology
is explained in Remark \ref{rem:analytic-completeness} below.
Moreover, $V^\omega=V_p^\omega$, so these are also precisely
the analytic vectors of the Banach globalization $V_p$.

In the following, we provide various standard descriptions of $V^\omega$. 
The first one is in terms of holomorphic extensions. To this end, note that $K_\C=K \exp(i\kf)\subset G_\C$ and define for $r>0$ the $\Ad(K)$-invariant domain 
$\kf_r:=\{X\in \kf\mid \|X\|<r\}\subset\kf$. We then define a $K$-biinvariant domain 
\begin{equation} \label{def K domain} K_\C(r)=K\exp(i\kf_r)\subset K_\C.\end{equation}

For $r>0$ let 
$$
V_{r}^{\omega}
:=\{v\in V^{\infty} \mid K\ni k\mapsto k\cdot v\in V^{\infty} \text{ extends holomorphically to }K_{\C}(r)\}
$$
and we recall from \cite[Lemma~4.1]{GKKS}:
\begin{lemma}\label{lemma K-omega}
For any Harish--Chandra module $V$ every $K$-analytic vector is analytic.  Moreover,
$$
V^\omega
=\varinjlim_{r\to 0} V_r^\omega
$$
as topological vector spaces.
\end{lemma}

The next description of analytic vectors is by exponential decay of $K$-types.
Choose a $G$-continuous norm $p$ on $V$ and retain the
notation $V^\infty$ for the canonical smooth moderate-growth
Fr\'echet globalization.
Following \eqref{def V smooth} we write a vector $v\in V^{\infty}$ as a rapidly converging  sum
 $$
 v
 =\sum_{\tau\in\widehat{K}}v_{\tau}\ ,
 $$
where $v_{\tau}$ is contained in the $K$-isotypical component $V[\tau]$ of $V$. 
For $r>0$ let us define
\begin{align}\notag
V^{\omega}(r)
:&=\{v\in V^{\infty}\mid (\forall 0<r'<r)\  \sum_{\tau\in\widehat{K}}e^{r'|\tau|}p(v_{\tau})<\infty\}\\
 \label{def:V omega r}&=\{v\in V^{\infty}\mid (\forall 0<r'<r)\  \sup_{\tau\in\widehat{K}}e^{r'|\tau|}p(v_{\tau})<\infty\} \end{align}
and note that the equivalence follows from the fact that
the summation is over the semilattice of highest weights
in $i\tf^*$ when $K$ is connected.
We endow $V^{\omega}(r)$ with the Fr{\'e}chet topology induced by the seminorms
$$
v\mapsto \sup_{\tau\in\widehat{K}}e^{r'|\tau|}p(v_{\tau})
\qquad(0<r'<r)\,.
$$
Again, note that $V^\omega(r)$ is independent of the choice of $p$ by \eqref{pq compare}.

We recall \cite[Lemma~4.2]{GKKS}:

\begin{lemma}\label{lemma K-analytic}For every Harish--Chandra module $V$  we have
$$
V^{\omega}_r = V^{\omega}(r) \qquad (r>0)
$$
as topological vector spaces.
\end{lemma}

\begin{remark}
\label{rem:analytic-completeness}
For $s>0$, let
\[
 E_s
 :=
 \left\{
  (v_\tau)\in\prod_{\tau\in\widehat K}V[\tau]\mid
  \|v\|_{E_s}:=\sum_{\tau\in\widehat K}
                e^{s|\tau|}p(v_\tau)<\infty
 \right\}.
\]
These are Banach spaces. If $s>t>0$, the inclusion
$E_s\hookrightarrow E_t$ is compact: truncation to $|\tau|\leq L$
has finite rank, while the norm of the remaining tail is at most
$e^{-(s-t)L}$.
Here we use admissibility and the finiteness of the set of
$K$-types of bounded length.

The coefficient characterization gives continuous inclusions
\[
 E_s\hookrightarrow V_s^\omega,
 \qquad
 V_s^\omega\hookrightarrow E_t\quad(0<t<s).
\]
Indeed, the second inclusion follows directly from the weighted
summability condition in \eqref{def:V omega r}.
Consequently,
\[
 V^\omega
 \simeq \varinjlim_{n\to\infty}E_{1/n}
\]
topologically, by Lemmas \ref{lemma K-omega}
and \ref{lemma K-analytic}.
This is a Silva space, that is, a countable inductive limit of
Banach spaces with compact connecting maps, and is therefore
complete. In particular, $V^\omega$ is a globalization of $V$.
\end{remark}

\subsection{Hyperfunction globalization}

Let $V$ be a Harish--Chandra module, and recall that
$V=\bigoplus_{\tau\in\widehat K}V[\tau]$ is a direct sum
of finite-dimensional $K$-isotypical components.
Accordingly, its algebraic dual is
$V^*=\prod_{\tau\in\widehat K}V[\tau]^*$.
The $K$-finite vectors in $V^*$ form a $(\gf,K)$-module,
denoted by $\widetilde V$.
We note that
$\widetilde V=\bigoplus_{\tau\in\widehat K}V[\tau]^*$
is admissible.
In fact, $\widetilde V$ is a Harish--Chandra module as well,
and we call it the contragredient of $V$.
Note that $\widetilde{\widetilde V}=V$ naturally.

Since any globalization $E$ of $V$ pairs nondegenerately with 
$\widetilde V$, we may and will assume that 

$$ E\subset (\widetilde V)^*=\prod_{\tau\in \widehat K} V[\tau].$$
Accordingly, every $v\in E$ has a formal $K$-type expansion
$v=\sum_{\tau\in\widehat K}v_\tau$.

For a Harish--Chandra module $V$ we now define its hyperfunction globalization by
\[
  V^{-\omega}:=(\widetilde V^\omega)'_b
\]
with its strong dual topology.
By Lemmas \ref{lemma K-omega} and \ref{lemma K-analytic},
we have $V^\omega=\varinjlim V^\omega(r)$.
Thus \eqref{def:V omega r} shows that $V^{-\omega}$
is a Fr\'echet space whose topology is defined by the seminorms

\begin{equation}\label{eq:hyperfunction-weighted-seminorm}
  p_\varepsilon(v)
  :=\sup_{\tau\in\widehat K}
       e^{-\varepsilon|\tau|}p(v_\tau)\qquad (\varepsilon >0, v = \sum_{\tau\in \widehat K} v_\tau).
\end{equation}

For $r>0$, let
$(V^{-\omega})_r^\omega$ consist of the vectors $v\in V^{-\omega}$
whose orbit maps
\[
  K\longrightarrow V^{-\omega},\qquad k\longmapsto k\cdot v,
\]
extend holomorphically to $K_\C(r)$. We give this space the topology
induced by the orbit-map embedding into
$\OO(K_\C(r),V^{-\omega})$, with its compact-open topology.

The following observation, which will be crucial in
Section \ref{sec:filtered-boundary}, shows that the analytic
filtration is unchanged if the orbit maps are initially
allowed to take values in the hyperfunction globalization.
Its proof is analogous to that of \cite[Lemma~4.2]{GKKS}.

\begin{proposition}\label{prop:hyperfunction-analytic-filtration}
For every Harish--Chandra module $V$ and every $r>0$, the natural
inclusion induces a topological isomorphism
\[
  V_r^\omega \xrightarrow{\;\sim\;} (V^{-\omega})_r^\omega.
\]
\end{proposition}

\begin{proof} We may assume that $p=\|\cdot \|$ is a $K$-invariant Hilbert norm. Set $E:=V^{-\omega}$. 
First note that the inclusion
\[
  V_r^\omega\longrightarrow E_r^\omega
\]
is continuous: compose the $V^\infty$-valued holomorphic orbit map
with the continuous inclusion $V^\infty\hookrightarrow E$.

Conversely, let $v\in E_r^\omega$, and denote its holomorphic orbit
map by $F_v:K_\C(r)\to E$. For $0<s<r$, note that $\overline{K_\C(s)}$ 
 is a compact subset of $K_\C(r)$. Let $\mathsf P_\tau$ denote
the continuous $K$-isotypical projection on $E$, and let $\pi_\tau$
denote the holomorphic $K_\C$-action on $V[\tau]$.
Uniqueness of holomorphic continuation gives
\begin{equation}\label{eq:hyperfunction-orbit-component}
  \mathsf P_\tau (F_v(z))=\pi_\tau(z)v_\tau
  \qquad(z\in K_\C(r)).
\end{equation}

Let $d_\tau =\dim\tau$. We claim that
\begin{equation}\label{eq:hyperfunction-component-estimate}
  \|v_\tau\|
  \leq
  \sqrt{d_\tau}\,e^{-(s-\varepsilon)|\tau|}
  \sup_{z\in\overline{K_\C(s)}}p_\varepsilon(F_v(z)).
\end{equation}
To prove this, write the isotypical component orthogonally as
$V[\tau]=U_\tau\otimes M_\tau$, where $U_\tau$ carries the
irreducible representation $\tau$ and $K$ acts trivially on the multiplicity space 
$M_\tau$. Choose a unit extremal-weight vector in $U_\tau$ whose
weight $\mu_\tau$ has norm $|\tau|$. Let $\mathsf P_\tau^+$ be the
orthogonal projection onto its line, tensored with the identity
on $M_\tau$. Schur orthogonality yields
\[
  \int_K
    \|\mathsf P_\tau^+(\pi_\tau(k)v_\tau)\|^2\,\dd k
  =\frac{1}{d_\tau}\|v_\tau\|^2.
\]
Thus some $k\in K$ satisfies
\[
  \|\mathsf P_\tau^+(\pi_\tau(k)v_\tau)\|
  \geq d_\tau^{-1/2}\|v_\tau\|.
\]
If $|\tau|>0$, choose $X\in\tf$ with $\|X\|=s$ and
$\mu_\tau(iX)=s|\tau|$. The operator $\pi_\tau(\exp(iX))$
multiplies this weight component by $e^{s|\tau|}$. Hence
\[
  \|\pi_\tau(\exp(iX)k)v_\tau\|
  \geq e^{s|\tau|}d_\tau^{-1/2}\|v_\tau\|.
\]
Since $\exp(iX)k\in\overline{K_\C(s)}$, equations
\eqref{eq:hyperfunction-weighted-seminorm} and
\eqref{eq:hyperfunction-orbit-component} prove
\eqref{eq:hyperfunction-component-estimate}.
For $|\tau|=0$, the estimate follows directly by evaluating at
the identity.
To prove membership and continuity of the inverse simultaneously,
fix $0<r'<r$ and choose $s,\varepsilon$ with
\[
 0<s<r,\qquad 0<\varepsilon<s-r'.
\]
Polynomial growth of $d_\tau$ implies
\[
 C_{r',s,\varepsilon}
 :=
 \sup_{\tau\in\widehat K}
 \sqrt{d_\tau}\,
 e^{-(s-\varepsilon-r')|\tau|}
 <\infty.
\]
Thus \eqref{eq:hyperfunction-component-estimate} gives
\[
 \sup_\tau e^{r'|\tau|}\|v_\tau\|
 \leq
 C_{r',s,\varepsilon}
 \sup_{z\in\overline{K_\C(s)}}p_\varepsilon(F_v(z)).
\]
The right-hand side is a continuous seminorm on the holomorphic
orbit-map space, because $\overline{K_\C(s)}$ is compact in
$K_\C(r)$.
It follows that $v\in V^\omega(r)=V_r^\omega$ and that the
inverse of the natural inclusion is continuous.
\end{proof}

\subsection{Standard globalizations of a Harish--Chandra module}\label{subsection: standard globalizations}
 describe the standard globalizations and the Gevrey spaces by their compact Fourier coefficients.

Let $V$ be a Harish--Chandra module, and fix a $G$-continuous
norm $p$ on $V$. We have seen that every globalization can
naturally be regarded as a subspace of
$\prod_{\tau\in\widehat K}V[\tau]$.
The analytic globalization $V^\omega$, smooth globalization
$V^\infty$, Banach globalization $V_p$, distribution
globalization $V^{-\infty}=(\widetilde V^\infty)'$, and
hyperfunction globalization $V^{-\omega}$ satisfy the inclusions
\begin{equation*}  V^\omega\subset V^\infty \subset V_p \subset V^{-\infty}\subset V^{-\omega}.\end{equation*} 
The four canonical globalizations
$V^\omega$, $V^\infty$, $V^{-\infty}$, and $V^{-\omega}$
can be characterized by growth conditions on the formal Fourier
expansions $v=\sum_{\tau\in\widehat K}v_\tau$.
We make no such coefficient characterization here for the
chosen Banach globalization $V_p$. Set 
$$ \langle \tau\rangle:=1 +|\tau| \qquad (\tau\in \widehat K).$$
The corresponding characterizing conditions, in the same order, are:
\begin{enumerate} 
\item $(\exists r>0)\,  \sup_\tau  e^{r |\tau|} p(v_\tau)<\infty.$
\item $(\forall N>0)\,  \sup_\tau  \langle \tau\rangle  ^N p(v_\tau)<\infty.$
\item $(\exists N>0)\,  \sup_\tau \langle \tau\rangle^{-N} p(v_\tau)<\infty.$
\item $(\forall \varepsilon >0)\,  \sup_\tau e^{-\varepsilon |\tau|} p(v_\tau)<\infty.$
\end{enumerate}
Except for $V_p$, all these globalizations are canonical,
i.e., independent of $p$.
We add two more canonical globalizations to this list:
the Gevrey globalization $V^{\rm gev}$ and the dual Gevrey
globalization $V^{-{\rm gev}}$; see \cite{GW}.
They lie between the analytic and smooth globalizations,
and between the distribution and hyperfunction
globalizations, respectively:
$$V^\omega\subset V^{\rm gev} \subset V^\infty \qquad \hbox{and}\qquad V^{-\infty}\subset V^{-\rm gev}\subset  V^{-\omega}$$
and can be characterized via the following growth conditions:
\begin{itemize}
\item $(\forall 0<q<1)\,  \sup_\tau  e^{|\tau|^q} p(v_\tau)<\infty$ for $V^{\rm gev}$.
\item $(\exists 0<q<1)\,  \sup_\tau  e^{-|\tau|^q} p(v_\tau)<\infty$ for $V^{-\rm gev}$.
\end{itemize}

\subsection{Fine Harish--Chandra modules}
\label{subsec:fine-modules}

We specify the class for which the principal-series reductions
give group-uniform radius constants.
Write $V_\lambda$ for the spherical principal-series
Harish--Chandra module with parameter $\lambda\in\af_\C^*$,
in the convention
\[
 V_\lambda^\infty
 =
 \{f\in C^\infty(G):
     f(gman)=a^{-i\lambda-\rho}f(g)\},
\]
with $G$ acting by left translation.

\begin{definition}\label{def:fine-module}
A Harish--Chandra module $V$ is called \emph{fine} if each of
$V$ and $\widetilde V$ is a quotient of a finite direct sum
\[
 \bigoplus_{j=1}^{k}(V_{\lambda_j}\otimes F_j),
\]
where each $F_j$ is a finite-dimensional $G$-module and
\[
 \operatorname{Re}(i\lambda_j)(\alpha^\vee)\geq0
 \qquad(\alpha\in\Sigma^+).
\]
The presentations for $V$ and $\widetilde V$ may be different.
\end{definition}

Every semisimple Harish--Chandra module is fine: 
\cite[Lemma~4.4]{GKKS} gives the required presentation for
each irreducible summand, and the same applies to its
contragredient.
The definition is invariant under taking contragredients
and finite direct sums.
It imposes no semisimplicity requirement on the module itself.

It remains an open question whether the quantitative conclusions extend to arbitrary Harish--Chandra modules. The restriction to fine modules arises from the principal-series reductions used here to preserve the group-uniform radius constants.

\section{Statements of main theorems}

We state the all-radius lower bounds and the comparison of support and analytic filtrations for spherical principal series and fine modules.

\subsection{Lower bounds for matrix coefficients} Let $V$ be a Harish--Chandra module, $\tilde V$ its contragredient and $p$ a fixed $G$-continuous norm on $V$.
Recall that 
$\widetilde{\widetilde V}=V$ naturally and thus $\widetilde V$ embeds naturally in the dual space $V_p'$ of any Banach globalization  $V_p$ of $V$.

For $v\in V\subset V^\omega\subset V_p$ and $\xi \in \widetilde V\subset V_p'$  we form the matrix coefficient 
$$m_{v,\xi}(g):= \xi(g\cdot v) \qquad (g\in G)$$ 
and note that this is an analytic function on $G$.
Our goal is to obtain lower bounds for matrix coefficients
on balls. More precisely, for $R\geq0$, define the
$K$-biinvariant closed ball $B_R=KA_RK$, where
$A_R=\exp(\af_R)$ and
\[
  \af_R:=\{X\in\af:\|X\|\leq R\}.
\]
We denote by $C_R^\infty(G)$ the space of test functions
on $G$ whose support is contained in $B_R$.
For a fixed $\xi\in\widetilde V$, we seek a lower bound for
$\sup_{g\in B_R}|m_{v,\xi}(g)|$.
We define a strictly decreasing function 
$$\varkappa: (0,\infty)\to (0,\infty), \ \ t\mapsto \log \coth \tfrac t2$$
and record its boundary behavior 
$$ \varkappa(t)\sim |\log t| \quad (t\downarrow 0) \qquad \hbox{and} \qquad \varkappa(t)\sim 2 e^{-t}\quad  (t\to \infty).$$

For $L\geq0$, put
\[
  V_{\leq L}
  :=\bigoplus_{\substack{\tau\in\widehat K\\|\tau|\leq L}}V[\tau].
\]
For a principal series we use the notation
$(V_\lambda)_{\leq L}$.
We prove the following theorem. 

\begin{theorem}\label{thm lower bound}
Let $V$ be a fine Harish--Chandra module, let
$E\subset\widetilde V$ be a finite set generating $\widetilde V$
as a $\U(\gf)$-module, and let $p$ be a $G$-continuous norm on $V$.
There are constants $c_1,c_2>0$, depending only on $G$, and
constants $d=d_{V,E}\geq0$, $N\geq0$, and $C>0$ such that
\begin{equation}\label{low bound}
  \sup_{\substack{g\in B_R\\ \xi\in E}}
  |m_{v,\xi}(g)|
  \geq
  C(1+L)^{-N}
  \exp\!\left(
    -(c_1L+d)\varkappa(c_2R)
  \right)p(v)
\end{equation}
for every $R>0$, $L\geq0$, and $v\in V_{\leq L}$.
The constants $d,N,C$ may depend on the fixed representation
data; $N$ and $C$ may also depend on $p$.
\end{theorem}

\begin{remark}
We briefly discuss the behavior for small  and for large radii. The exponential factor in \eqref{low bound} is exactly
\[
  \left(\tanh\tfrac{c_2R}{2}\right)^{c_1L+d}.
\]
Consequently, after changing the constants, the estimate implies
\[
  \sup_{\substack{g\in B_R\\ \xi\in E}}
  |m_{v,\xi}(g)|
  \geq
  C(1+L)^{-N}
  (c_GR)^{c_1L+d}p(v),
  \qquad 0<R\leq1,
\]
where $c_G>0$ depends only on $G$.
For $R\geq1$, the term involving $d$ can be absorbed into $C$,
and the estimate has the same form as the previous
large-radius exponential lower bound.

The offset $d$ cannot in general be omitted: a $K$-fixed
vector may have a matrix coefficient, against the chosen
generators, which vanishes to positive order along $K$.
\end{remark}


The proof is first carried out for spherical principal series.
For a fine module $V$, a presentation of $\widetilde V$ as in
Definition \ref{def:fine-module} realizes $V$ as a submodule
of the contragredient of a finite direct sum of spherical
principal series tensored with finite-dimensional modules.
The lower bound therefore passes to $V$ by finite direct sums,
finite-dimensional tensoring, and restriction to a submodule.
Polynomial comparison of $G$-continuous norms on $K$-types
allows the prescribed norm $p$ to be used.
These reductions require the presentation of $\widetilde V$
only; the separate spherical statement below is proved
directly.

For an all-radius statement, changing the generating set
requires additional bookkeeping. Expressing one finite
collection of generators in terms of another uses differential
operators of fixed order. Interior elliptic estimates on
balls of radius comparable to $\min(R,1)$ then introduce a
fixed power of $R^{-1}$ for $R\leq1$. This loss is recorded
by the offset $d_{V,E}$, rather than hidden in a constant.
The details are given at the end of Section~6.

We therefore first establish the following spherical statement.

For the spherical case, let $\widetilde V=V_\lambda$ be a spherical principal series with parameter $\lambda\in \af_\C^*$ satisfying the Kostant condition 
\begin{equation} \label{Kos} \re (i \lambda)(\alpha^\vee)\geq 0 \qquad (\alpha\in \Sigma^+).\end{equation}
In particular, $\widetilde V$ is cyclic. 

For convenience, we recall that 
$$V_\lambda^\infty=\{ f \in C^\infty (G)\mid f(gman) = a^{-i\lambda - \rho} f(g), \ g\in G, man\in MAN\}. $$
The left regular representation of $G$ on $V_\lambda^\infty$ is denoted by $\pi_\lambda$. If the context is clear, we often abbreviate $\pi_\lambda(g)v$ as $g\cdot v$.

We note that the bilinear pairing 
$$V_\lambda^\infty\times V_{-\lambda}^\infty\to \C, \quad (f_1, f_2)\mapsto\langle f_1, f_2\rangle:=\int_K f_1(k) f_2(k)\, dk $$
is $G$-invariant, i.e. $\langle f_1, f_2\rangle=\langle \pi_\lambda(g)f_1, \pi_{-\lambda}(g)f_2\rangle$ for all $g\in G$, and nondegenerate. Thus $\widetilde V_{\lambda}=V_{-\lambda}$ naturally. 

Restriction to $K$, followed by passage to $K/M$, gives
the $K$-equivariant identification
$V_\lambda^\infty=C^\infty(K/M)$.
For all parameters $\lambda$, we take as a $G$-continuous
norm the $L^2$-norm $p=\|\cdot\|_2$ on $K/M$.
The $K$-finite vectors $V_\lambda\subset V_\lambda^\infty$
will be identified with the polynomial functions,
i.e., the $K$-finite functions, $\C[K/M]$ on $K/M$.
The constant function $v_{K,\lambda}=\1_{K/M}$ is $K$-fixed.
It is cyclic under the Kostant condition \eqref{Kos}.
Let $\widehat K_M$ denote the set of $M$-spherical
$K$-types.

\begin{theorem}\label{thm lower bound spherical}
Let $\lambda_0\in\af_\C^*$ satisfy the Kostant condition
\eqref{Kos}. There are constants $c_1,c_2>0$ and $N\geq0$,
depending only on $G$, and constants
$d_{\lambda_0}\geq0$ and $C_{\lambda_0}>0$, depending on
$\lambda_0$, such that
\begin{equation*}
  \sup_{g\in B_R}|m_{v,v_{K,\lambda_0}}(g)|
  \geq
  C_{\lambda_0}(1+L)^{-N}
  \exp\!\left(
    -(c_1L+d_{\lambda_0})\varkappa(c_2R)
  \right)\|v\|_2
\end{equation*}
for every $R>0$, $L\geq0$, and
$v\in(V_{-\lambda_0})_{\leq L}$.
\end{theorem}

\begin{remark}
For the structural quantities in \eqref{eq:q-AG}, one may take
\[
  c_2=\frac1{4a_\gf},
  \qquad
  N=4a_\gf(\|\rho\|+1).
\]
The coefficient $c_1$ is a group-dependent multiple of $4qm$.
The multiple comes from the bounded-ratio estimate for the
fixed-width support collar in the proof.
In contrast, the spherical analytic inclusion permits
$C_2=4qm$ with the same radius constant $c_2$.
\end{remark}

\subsection{Sharp Paley--Wiener theorem for Harish--Chandra modules}
Let $V$ be a Harish--Chandra module. Schmid's minimal globalization is defined by $V^{\rm min}:= C_c^\infty(G)*V \subset V^\omega$ 
and Schmid's minimal globalization theorem asserts that $V^{\rm min} = V^\omega$. The space $V^{\rm min}$ is naturally filtered by the support of the 
test functions: for $R>0$ let 
$$V_R^{\rm min}:=C_R^\infty(G)*V $$
and note that $V^{\rm min} = \bigcup_{R>0} V_R^{\rm min}$. In \cite{GKKS} we determined a quantitative comparison of the two filtrations $V_R^{\rm min} $ and 
$V_r^\omega$ implying in particular a quantitative version of Schmid's theorem. The easier part is what was termed the geometric inclusion in 
\cite{GKKS}. We recall from \cite[Proof of Prop.~3.1 and Prop.~5.1]{GKKS}
\begin{proposition}\label{prop geometric inclusion}
Let $V$ be a Harish--Chandra module.
Then there exist constants $c_1,C_1>0$, depending only on $G$,
such that for all $r,R>0$ with
$r < C_1 \varkappa (c_1 R)$ one has 
\begin{equation} \label{eq: geo incl} V_R^{\rm min} \subset V_r^\omega.\end{equation} 
\end{proposition}

We now show that the system of inclusions
\eqref{eq: geo incl} is essentially sharp, up to changes
in the constants.
We prove the following theorem.

\begin{theorem}\label{thm: sharp PW}
Let $V$ be a fine Harish--Chandra module.
Then there exist constants $c_2,C_2>0$, depending only on $G$,
such that for all $r,R>0$ with
$r > C_2 \varkappa(c_2 R) $ one has 
\begin{equation*}  V_r^\omega\subset V_R^{\rm min}. \end{equation*} 
\end{theorem}
Using the reduction techniques of \cite{GKKS}, we reduce
Theorem \ref{thm: sharp PW} to spherical principal series.
It suffices to establish the following theorem.

\begin{theorem}\label{thm: sharp PW spherical}
Let $\lambda_0\in\af_\C^*$ satisfy the Kostant condition
\eqref{Kos}, and let $V=V_{\lambda_0}$ be the corresponding
spherical principal-series module.
Then there exist constants $c_2,C_2>0$, depending only on $G$,
such that for all $r,R>0$ with
$r > C_2 \varkappa(c_2 R) $ one has 
\begin{equation*}  V_r^\omega\subset C_R^\infty(G)*v_{K,\lambda_0}.\end{equation*} 
\end{theorem}

\section{Rank-one intertwiners for spherical principal series}\label{sec:inputs}

The next two sections concern intertwining operators for
spherical principal series $V_\lambda$, $\lambda\in\af_\C^*$. We restrict intertwining operators to $K$-types $\tau\in \widehat K_M$ and ask for pole-cancelling polynomials depending on $\tau$. Since intertwining operators factor as rank one intertwiners, it suffices to treat this case. We first recall the compact picture and then identify the pole polynomials for the rank-one intertwiners.

The compact picture of $V_\lambda$ on $K/M$ is particularly useful because
it provides common models for the standard globalizations
$V_\lambda^\omega\subset V_\lambda^\infty
\subset V_\lambda^{-\infty}\subset V_\lambda^{-\omega}$,
namely,
$$C^\omega(K/M)\subset C^\infty (K/M)\subset C^{-\infty} (K/M)\subset C^{-\omega}(K/M).$$
Thus the spaces $V_\lambda^\bullet$ have a common model
as $K$-modules, although the $G$-action depends on $\lambda$.
We write $V$ and $V^\bullet$ instead of $V_\lambda$ and
$V_\lambda^\bullet$ when the dependence on $\lambda$
is understood.
For all $V_\lambda$, we choose the common $G$-continuous
norm $p=\|\cdot\|_2$, the $L^2$-norm on $K/M$.

For $\tau\in\widehat K_M$, choose a model space $U_\tau$
for $\tau$ and define the multiplicity space
$\cM_\tau:=(U_\tau^*)^M$.
The Peter--Weyl theorem for $L^2(K/M)$ then gives
$$V[\tau]=U_\tau \otimes \cM_\tau.$$

Let $\lambda\in \af_\C^*$. For $\alpha\in\Sigma^+$ define
\begin{equation*}
  z_\alpha(\lambda)
  :=\lambda\!\left(\frac{\alpha^\vee}{\gamma_\alpha}\right),
\end{equation*}
where $\gamma_\alpha\in\{2,4\}$ is the normalization from
\cite[(10.4)]{GKKS}. Recall that $\gamma_\alpha$ is constant on Weyl orbits. Attached to $\alpha$ is the reflection $s_\alpha$.

For $\tau\in\widehat K_M$, choose the integer
\begin{equation*}
  N_\tau:=m\bigl(\ceil{\abs\tau}+1\bigr),
\end{equation*}
where $m$ is chosen uniformly as in \cite[Section~10.2]{GKKS}.  This
harmless enlargement of $|\tau|$ makes $N_\tau$ positive and integral for every $\tau$.  The pole
polynomial in \cite[Lemma~10.3]{GKKS} divides the polynomial below.  Define
\begin{equation*}
  E_{N_\tau}(w)
  :=\Gamma_{1,N_\tau+1}(w)^2
    \Gamma_{\frac12,N_\tau+\frac12}(w)^2,
\end{equation*}
where we set
\begin{equation} \label{def: pole polynomial}
  \Gamma_{a,a+M}(w)
  :=\prod_{j=0}^{M-1}\left(1+\frac{w}{a+j}\right).
\end{equation} 
For an element $w\in W$ we write 
$$J_{w,\lambda}: V_\lambda^\infty =V^\infty \to V_{w \lambda}^\infty =V^\infty$$ for the normalized intertwining operator
and note that the assignment 
$$\af_\C^*\ni \lambda \mapsto J_{w,\lambda} \in \End(V^\infty)$$ 
is meromorphic. 

\medskip
\noindent\textbf{Convention at singular parameters.}
Identities involving intertwiners $J_{w,\lambda}$ are first
identities of meromorphic functions and are then continued across all
removable singularities.  This convention applies in particular to the
covariance identities below.
\medskip 

We write $J_{w,\lambda}[\tau]\in\End(V[\tau])$ for the
restriction to the finite-dimensional isotypical space
$V[\tau]=U_\tau\otimes\cM_\tau$.
By $K$-equivariance it acts as the identity on $U_\tau$ tensored
with an operator on the multiplicity space $\cM_\tau$.
We record the formal block-diagonal decomposition 
$$ J_{w,\lambda} = \bigoplus_{\tau\in \widehat K} J_{w,\lambda}[\tau]$$
leaving aside matters of convergence. 
For a simple root $\alpha$, the operator $J_{s_\alpha,\lambda}$
depends only on $z=z_\alpha(\lambda)$.
Accordingly, we abbreviate it as $J_{s_\alpha,z}$.
We recall from \cite{GKKS}:
\begin{proposition}\label{prop:rank-one-input}
For every simple root $\alpha$ and every $\tau\in\widehat K_M$:
\begin{enumerate}[label=(\roman*),ref=(\roman*)]
\item\label{part:prop:rank-one-input:1}
$z\mapsto E_{N_\tau}(iz)J_{s_\alpha,z}[\tau]$
is an operator-valued polynomial;
\item\label{part:prop:rank-one-input:2} for every $x\in\R$,
$
  \norm{J_{s_\alpha,x}[\tau]}_{\op}=1.
$
\end{enumerate}
\end{proposition}

\begin{proof}
By \cite[Lemma~10.3(i)]{GKKS}, the original pole-cancelling polynomial
divides $E_{N_\tau}$; hence $E_{N_\tau}(iz)J_{s_\alpha,z}[\tau]$ is
polynomial.  For (ii), use the orthonormal basis in which the rank-one
operator is diagonal, as in
\cite[(10.4)]{GKKS}.  Each diagonal entry is a quotient of Gamma
polynomials evaluated at $-ix$ and $ix$.  Since those polynomials have real
coefficients, the numerator is the complex conjugate of the denominator.
Thus every diagonal entry has modulus one.
\end{proof}

We also use the reduced-word factorization.  If
$w=s_1\cdots s_\ell$ is reduced, let $w_j=s_{j+1}\cdots s_\ell$ and let
$\alpha_j$ be the simple root attached to $s_j$.  Then
\begin{equation}\label{eq:reduced-factorization}
  J_{w,\lambda}
  =J_{s_1,w_1\lambda}\circ\cdots\circ J_{s_\ell,\lambda},
\end{equation}
and the roots
\begin{equation}\label{eq:beta-j}
  \beta_j:=w_j^{-1}\alpha_j
\end{equation}
are distinct and positive; see \cite[Section~10.1]{GKKS}.

\section{Higher-rank multipliers and interpolation families}\label{sec:higher-rank}
We now combine the rank-one multipliers into holomorphic
interpolation families.
Their exponential type controls support on $G/K$, while their
dependence on the compact frequency determines the lower bound
and the analytic radius.

\begin{remark}
If $[\gf,\gf]$ is compact, every Harish--Chandra module is
finite dimensional. Indeed, the compact derived algebra preserves
the finite-dimensional $K$-span of a finite set of generators,
whereas the center commutes with $K$ and creates no new $K$-types.
Finite generation therefore gives only finitely many $K$-types,
and admissibility gives finite dimensionality.

In this case $V_r^\omega=V$ for every $r>0$.
A smooth approximate identity of sufficiently small support acts
invertibly on $V$, so $V_R^{\min}=V$ for every $R>0$.
The lower bound follows from finite Taylor jets: if $E$ generates
$\widetilde V$, finitely many derivatives at the identity of the
coefficients $m_{v,\xi}$, $\xi\in E$, separate $V$.
Taylor's formula and finite dimensionality consequently give
\[
 \sup_{\substack{g\in B_R\\ \xi\in E}}|m_{v,\xi}(g)|
 \geq C R^d p(v),\qquad 0<R\leq R_0,
\]
for some $C>0$ and integer $d\geq0$.
For $R\geq R_0$, use monotonicity of the supremum.
After adjusting the constants, this has the form of
\eqref{low bound}. Thus the assertions involving no explicit root
constants hold also in this case.

In the quantitative root-system formulas below, including
$a_\gf^{-1}$ and $\max_{\alpha\in\Sigma}\|\alpha\|$, we henceforth
assume $\Sigma\neq\varnothing$. If $\Sigma=\varnothing$, the boundary
space $K/M$ is a point, the joint eigenfunctions have at most
exponential growth, and the qualitative growth characterization
reduces to a finite-dimensional assertion.
\end{remark}

Under the standing assumption $\Sigma\neq\varnothing$,
the quantities 
\begin{equation}\label{eq:q-AG}
q:=\abs{\Sigma^+},
  \qquad
  a_\gf:=
  \max_{\substack{\eta\in\af^*\\\|\eta\|=1}}
  \sum_{\alpha\in\Sigma^+}
  \left|\eta\!\left(\frac{\alpha^\vee}{\gamma_\alpha}\right)\right|
\end{equation}
are positive.

Here $a_\gf$ is the optimal Euclidean bound for the support
function arising from the product of rank-one multipliers.
In particular,
\[
  a_\gf
  =\left\|
      \sum_{\alpha\in\Sigma^+}
      \frac{\alpha^\vee}{\gamma_\alpha}
    \right\|
  \leq
  \sum_{\alpha\in\Sigma^+}
  \left\|\frac{\alpha^\vee}{\gamma_\alpha}\right\|.
\]
Indeed, the sum of absolute values in \eqref{eq:q-AG} is
$W$-invariant.
On the dominant chamber it is pairing with the displayed sum
of coroots.
This sum is dominant: reflection in a simple root permutes
the positive roots not proportional to that root, and
$\gamma_\alpha$ is constant on Weyl orbits.
The maximum on the unit sphere is therefore the norm of this sum. 

Fix $\lambda_0\in\mathfrak a_\C^*$ satisfying the Kostant condition \eqref{Kos}, i.e. 
$$
  \mathrm{Re}\,\bigl(i\lambda_0(\alpha^\vee)\bigr)\geq0
  \qquad(\alpha\in\Sigma^+).
$$
For \(\alpha\in\Sigma^+\), let
\[
  z_{\alpha,0}:=z_\alpha(\lambda_0).
\]
Then \(\mathrm{Re}(iz_{\alpha,0})\geq0\).
In Appendices \ref{app:one-variable} and \ref{app:universal},
we define constants $\ell_z\in\N_0$ and $C_z>0$ depending
only on $z\in\C$.

Put
\begin{equation*}
  \ell_{\lambda_0}
  :=
  \sum_{\alpha\in\Sigma^+}\ell_{2z_{\alpha,0}},
  \qquad
  C_{\lambda_0}
  :=
  \prod_{\alpha\in\Sigma^+}C_{z_{\alpha,0}}.
\end{equation*}
Note that both quantities depend on \(\lambda_0\). Let $S>0$. Recall from \eqref{eq:B-def} the definition of the entire functions
$\zeta\mapsto B_{N,S,z}(\zeta)$.
For \(\tau\in\widehat K_M\), define
\begin{equation}\label{eq:mathcal-B}
  \mathcal B_{\tau,S}(\lambda)
  :=\prod_{\alpha\in\Sigma^+}
  B_{N_\tau,S,z_{\alpha,0}}\bigl(z_\alpha(\lambda)\bigr).
\end{equation}
It satisfies $\mathcal B_{\tau,S}(\lambda_0)=1$. We recall the auxiliary function
$$\varkappa(t)=\log\coth(t/2) \qquad (t>0)$$
and its long-range behavior $\varkappa(t)\sim 2e^{-t}$.
 
From Proposition \ref{prop:rank-one-estimate} in rank one we obtain the following multiplier estimate in higher rank:
\begin{theorem}\label{thm:higher-rank}
For \(S>0\) and \(\lambda_0\) as above, we have for all $\tau \in \widehat K_M$
\begin{equation*}
\begin{split}
  \norm{\mathcal B_{\tau,S}(\lambda)
        J_{w,\lambda}[\tau]}_{\op}
  \leq{}&
  C_{\lambda_0}
  \exp\!\left(
    (4qN_\tau+2\ell_{\lambda_0})
    \varkappa\!\left(\tfrac S4\right)
  \right)\\
  &{}\times
  e^{a_\gf S\norm{\mathrm{Im}\,\lambda}}.
\end{split}
\end{equation*}
In particular, the constant \(C_{\lambda_0}\) is independent of
\(S,\tau,w\), and \(\lambda\).
Moreover,
\[
  \lambda\longmapsto
  \mathcal B_{\tau,S}(\lambda)J_{w,\lambda}[\tau]
\]
is holomorphic on $\mathfrak a_\C^*$.
\end{theorem}

\begin{proof}
Choose a reduced expression $w=s_1\cdots s_\ell$ and use
\eqref{eq:reduced-factorization}-\eqref{eq:beta-j}.  Weyl invariance of
$\gamma_\alpha$ gives
\begin{equation*}
  z_{\beta_j}(\lambda)=z_{\alpha_j}(w_j\lambda).
\end{equation*}
Thus the factor of \eqref{eq:mathcal-B} indexed by $\beta_j$ can be paired
with the rank-one factor $J_{s_j,w_j\lambda}[\tau]$.

Proposition \ref{prop:rank-one-input} and
Proposition \ref{prop:rank-one-estimate}, applied with $N=N_\tau$,
show that every paired factor is
holomorphic and has norm bounded by
\[
  C_{z_{\beta_j,0}}
  \exp\!\left(
    (4N_\tau+2\ell_{2z_{\beta_j,0}})
    \varkappa(\tfrac{S}{4})
  \right)
  e^{S\abs{\mathrm{Im}\,z_{\beta_j}(\lambda)}}.
\]
The roots $\beta_j$ are distinct.  For every positive root not among them,
use the scalar estimate for the unpaired factor $B$.  As the scalar factors
commute with operators, submultiplicativity gives
\[
  C_{\lambda_0}
  \exp\!\left(
    (4qN_\tau+2\ell_{\lambda_0})\varkappa(\tfrac{S}{4})
  \right)
  e^{S\sum_{\alpha\in\Sigma^+}
       \abs{\mathrm{Im}\,z_\alpha(\lambda)}}.
\]
Finally,
\[
  \sum_{\alpha\in\Sigma^+}\abs{\mathrm{Im}\, z_\alpha(\lambda)}
  \leq a_\gf\norm{\mathrm{Im}\,\lambda}.
\]
This proves both holomorphy and the claimed estimate.
\end{proof}

\subsection{Construction of Paley--Wiener functions for $G/K$}
We now use Theorem \ref{thm:higher-rank} to construct a decisive family of Paley--Wiener functions.

For \(S>0\), set
\begin{align}
  \delta_G(S)
  &:=
  4qm\log\coth\tfrac S8,
  \label{eq:delta-general}\\
  \delta_{\lambda_0}(S)
  &:=
  (8qm+2\ell_{\lambda_0})
  \log\coth\tfrac S8.
  \label{eq:D-lambda-zero}
\end{align}
The first quantity is the coefficient of \(\abs\tau\); the second records
the remaining \(S\)-dependence coming from the fixed enlargement of the
pole polynomial and from the uniform coefficient thresholds.

Let $W_{\lambda_0}$ be the stabilizer of $\lambda_0$.  Choose a polynomial
$p_{\lambda_0}$ on $\mathfrak a_\C^*$ such that
\begin{equation*}
  p_{\lambda_0}(\lambda_0)=\frac1{\abs{W_{\lambda_0}}},
  \qquad
  p_{\lambda_0}(w\lambda_0)=0
  \quad(w\notin W_{\lambda_0}).
\end{equation*}
For each $\tau\in\widehat K_M$, define
\begin{equation}\label{eq:Ftau}
  F_{\tau,S}(\lambda)
  :=\sum_{w\in W}
  \mathcal B_{\tau,S}(w^{-1}\lambda)
  p_{\lambda_0}(w^{-1}\lambda)
  J_{w,w^{-1}\lambda}[\tau].
\end{equation}
We show that the functions $F_{\tau,S}$ form a family
of Paley--Wiener functions.
\begin{proposition}\label{prop:F-properties}
The functions $F_{\tau,S}$ are holomorphic and satisfy
\begin{align}
  F_{\tau,S}(\lambda_0)&=\id,\label{eq:F-normalization}\\
  F_{\tau,S}(w\lambda)&=J_{w,\lambda}[\tau]F_{\tau,S}(\lambda)
  \qquad(w\in W).\label{eq:F-covariance}
\end{align}
If $d=\deg p_{\lambda_0}$, then
\begin{equation}\label{eq:F-growth}
\begin{split}
  \norm{F_{\tau,S}(\lambda)}_{\op}
  \leq{}&
  C_{\lambda_0}(1+\norm\lambda)^d
  e^{\delta_{\lambda_0}(S)}
  e^{\delta_G(S)\abs\tau}
  e^{a_\gf S\norm{\mathrm{Im}\,\lambda}}.
\end{split}
\end{equation}
Here and in the sequel, \(C_{\lambda_0}\) denotes a positive constant
depending only on \(\lambda_0\) and \(G\). It need not be the product
\(\prod_{\alpha\in\Sigma^+}C_{z_{\alpha,0}}\) used in
Theorem \ref{thm:higher-rank}, and its value may change from one
occurrence to the next. In particular, \(C_{\lambda_0}\) is
independent of \(S\) and \(\tau\). The quantities
\(\delta_G(S)\) and \(\delta_{\lambda_0}(S)\) are given by
\eqref{eq:delta-general} and \eqref{eq:D-lambda-zero}.
\end{proposition}

\begin{proof}
Holomorphy follows from Theorem \ref{thm:higher-rank}, applied at
$w^{-1}\lambda$.  At $\lambda_0$, the interpolation polynomial kills all
terms outside $W_{\lambda_0}$.  For $w\in W_{\lambda_0}$,
$\mathcal B_{\tau,S}(\lambda_0)=1$ and $J_{w,\lambda_0}[\tau]=\id$.
The latter follows because the normalized intertwiner fixes the spherical
vector, which is cyclic under the Kostant condition.  This proves
\eqref{eq:F-normalization}.

Equation \eqref{eq:F-covariance} is the Weyl-averaging identity:
reindex the finite sum in \eqref{eq:Ftau} and use the cocycle relation for
normalized intertwiners.  Finally, Theorem \ref{thm:higher-rank},
$W$-invariance of the norm, and the polynomial growth of
$p_{\lambda_0}$ give
\[
  \norm{F_{\tau,S}(\lambda)}_{\op}
  \leq
  C_{\lambda_0}(1+\norm\lambda)^d
  \exp\!\left(
    (4qN_\tau+2\ell_{\lambda_0})\varkappa(\tfrac{S}{4})
  \right)
  e^{a_\gf S\norm{\mathrm{Im}\,\lambda}}.
\]
Since
\[
  N_\tau
  =
  m(\ceil{\abs\tau}+1)
  \leq
  m(\abs\tau+2),
\]
we have
\[
  (4qN_\tau+2\ell_{\lambda_0})\varkappa(\tfrac{S}{4})
  \leq
  \delta_G(S)\abs\tau+\delta_{\lambda_0}(S).
\]
This proves \eqref{eq:F-growth} without introducing an
\(S\)-dependent constant.
\end{proof}

\section{Proofs of the main theorems}
\label{sec:analytic-conclusion}

We first prove the analytic Paley--Wiener inclusion using the interpolation families. Small-support smoothing then gives the spherical lower bound, and the final subsection treats changes of generators and the passage to fine modules.

\subsection{The sharp Paley--Wiener inclusion}

Following \cite{GKKS}, Proposition \ref{prop:F-properties}
gives the following quantitative inclusion.

\begin{theorem}\label{thm:quantitative}
Let $\lambda_0\in\af_\C^*$ satisfy \eqref{Kos}.
If $S>0$ and $\delta_G(S)<r$, then, for every
$\varepsilon>0$, there is a continuous inclusion
\[
  V_{\lambda_0}^{\omega}(r)
  \hookrightarrow
  C_{a_\gf S+\varepsilon}^{\infty}(G)*v_{K,\lambda_0}.
\]
\end{theorem}

\begin{proof}
Choose $r'$ with $\delta_G(S)<r'<r$.
In the notation of \cite[Proposition~7.2]{GKKS},
Proposition \ref{prop:F-properties} verifies the required
conditions with
\[
  j=0,\qquad
  \ell=\deg p_{\lambda_0},\qquad
  R_{\mathrm{PW}}=a_\gf S.
\]
Indeed, the $K$-type dependence is bounded by
$e^{r'|\tau|}$. The factor $e^{\delta_{\lambda_0}(S)}$
is finite for each fixed $S>0$ and affects the continuity
constant, not the admissible radius.
The cited proposition gives the conclusion.
\end{proof}

\begin{proof}[Proof of Theorem \ref{thm: sharp PW spherical}]
Set
\[
  C_2:=4qm,\qquad c_2:=\frac1{4a_\gf}.
\]
Suppose $r,R>0$ and $r>C_2\varkappa(c_2R)$.
By continuity, we can choose $S<R/a_\gf$ sufficiently close
to $R/a_\gf$ that
\[
  \delta_G(S)=4qm\,\varkappa(S/4)<r.
\]
Choose $0<\varepsilon<R-a_\gf S$.
Theorem \ref{thm:quantitative} and
Lemma \ref{lemma K-analytic} give
\[
  V_{\lambda_0,r}^\omega
  \subset C_{a_\gf S+\varepsilon}^\infty(G)*v_{K,\lambda_0}
  \subset C_R^\infty(G)*v_{K,\lambda_0}.
\]
\end{proof}

\begin{proof}[Proof of Theorem \ref{thm: sharp PW}]
Choose a presentation
\[
 Q:=\bigoplus_{j=1}^{k}(V_{\lambda_j}\otimes F_j)
 \twoheadrightarrow V
\]
as in Definition \ref{def:fine-module}.
Theorem \ref{thm: sharp PW spherical} applies to each spherical
factor with constants depending only on $G$.
Finite-dimensional tensoring and finite direct sums preserve
the admissible radii, by \cite[Lemma~4.3]{GKKS} and its proof.
Fixed polynomial factors on $K$-types are absorbed using the
strict inequality between the analytic radii.

For completeness, analytic stages lift through the quotient:
use a $K$-invariant Hilbert globalization of $Q$ and its
quotient norm on $V$, and lift each $K$-isotypical component
orthogonally. The exponential coefficient conditions are
preserved. Polynomial comparison permits replacement of this
quotient norm by any chosen globalization norm.
Support of convolutions descends through the quotient because
the quotient map commutes with convolution.
Thus the inclusion for $Q$ gives the asserted inclusion for $V$.

If an arbitrarily small support enlargement is needed,
first apply the spherical result at $R'<R$ sufficiently close
to $R$. The strict inequality
$r>C_2\varkappa(c_2R)$ and continuity of $\varkappa$ allow
this choice.
Only the presentation of $V$ is used in this proof.
\end{proof}

\subsection{Small-support smoothing}

The following observation makes the dependence on small
support explicit. All Fourier transforms in this subsection
are spherical Fourier transforms.

\begin{lemma}\label{lem:small-support-smoothing}
Fix $\lambda_0$.
There are $\varepsilon_0\in(0,1]$ and a family
$\theta_\varepsilon\in
C_\varepsilon^\infty(G)^{K\times K}$,
$0<\varepsilon\leq\varepsilon_0$, satisfying
\[
  \widehat\theta_\varepsilon(\lambda_0)=1,
\]
with the following property: For the polynomial degree appearing in
\eqref{eq:F-growth}, there are an integer
$M_{\lambda_0}\geq0$ and a constant $C_{\lambda_0}>0$
such that, if $u$ has $K$-type $\tau^\vee$ and
$\phi_u$ is the inverse Fourier transform of
\[
  \af_\C^*\ni \lambda  \mapsto \widehat\theta_\varepsilon(\lambda)F_{\tau^\vee,S}(\lambda)(u)\in V_\lambda[\tau^\vee]=C^\infty(K/M)[\tau^\vee],
\]
then
\begin{equation}\label{eq:phi-bound}
  \|\phi_u\|_2
  \leq
  C_{\lambda_0}\varepsilon^{-M_{\lambda_0}}
  e^{\delta_{\lambda_0}(S)}
  e^{\delta_G(S)|\tau|}\|u\|_2 .
\end{equation}
Moreover, $\phi_u$ is smooth, is supported in
$B_{a_\gf S+\varepsilon}$, and
\begin{equation}\label{eq:convolve u}
  \phi_u*v_{K,\lambda_0}=u.
\end{equation}

For $u\in(V_{\lambda_0})_{\leq L}$, define
$\phi_u:=\sum_{|\tau|\leq L}\phi_{u_\tau}$ by the same construction.
Then the support and interpolation assertions remain valid, and
\[
  \|\phi_u\|_2
  \leq
  C_{\lambda_0}\varepsilon^{-M_{\lambda_0}}
  e^{\delta_{\lambda_0}(S)}
  e^{\delta_G(S)L}\|u\|_2.
\]
\end{lemma}

\begin{proof}
Take a nonnegative smooth approximate identity on $G/K$,
supported in the metric ball of radius $\varepsilon$,
and average over $K$. Regard the result as a
$K$-biinvariant function on $G$.
Its spherical transform at $\lambda_0$ tends to $1$
as $\varepsilon\downarrow0$.
After restricting to $0<\varepsilon\leq\varepsilon_0$,
division by this value gives
$\widehat\theta_\varepsilon(\lambda_0)=1$ with a
uniformly bounded normalization factor.

In local coordinates, derivatives of every fixed order
of this approximate identity have norms bounded by a
fixed power of $\varepsilon^{-1}$.
Integration by parts with invariant differential operators
therefore gives, for each fixed order of decay $k\geq0$,
a bound of the form
\[
  |\widehat\theta_\varepsilon(\lambda)|
  \leq
  C_{\lambda_0,k}\varepsilon^{-M_k}
  (1+\|\lambda\|)^{-k},
  \qquad \lambda\in\af^*.
\]
Choose $k$ large enough to absorb the polynomial factor
in \eqref{eq:F-growth} and the polynomial growth of the
spherical Plancherel density.
Plancherel's theorem and \eqref{eq:F-growth} then give
\eqref{eq:phi-bound}. The estimate is uniform in the
$K$-type: the operator norm bound in
\eqref{eq:F-growth} is used before integration.

The covariance identity and the
Helgason--Paley--Wiener theorem give smoothness and support
in $B_{a_\gf S+\varepsilon}$.
Finally,
$F_{\tau^\vee,S}(\lambda_0)=\id$ and
$\widehat\theta_\varepsilon(\lambda_0)=1$ give the
interpolation identity, exactly as in the proof of
\cite[Proposition~7.2]{GKKS}.

For the cutoff assertion, choose the kernels linearly and
$K$-equivariantly in each isotypical component, as in the
Helgason Fourier construction above.
The kernels associated with inequivalent $K$-types belong
to orthogonal left $K$-isotypical subspaces of $L^2(G/K)$.
Consequently,
\[
  \|\phi_u\|_2^2
  =\sum_{|\tau|\leq L}\|\phi_{u_\tau}\|_2^2
  \leq
  C_{\lambda_0}^2\varepsilon^{-2M_{\lambda_0}}
  e^{2\delta_{\lambda_0}(S)}
  e^{2\delta_G(S)L}
  \sum_{|\tau|\leq L}\|u_\tau\|_2^2.
\]
Orthogonality in the compact picture gives the asserted estimate.
The sum is finite, so support, smoothness, and interpolation
follow by summation.
\end{proof}

\subsection{The spherical lower bound for all radii}

\begin{proof}[Proof of Theorem \ref{thm lower bound spherical}]
Put
\[
  b_\gf:=\frac1{4a_\gf},\qquad a:=\|\rho\|+1.
\]
For $R>0$, choose
\[
  \varepsilon:=\min(R/2,\varepsilon_0,1/2),
  \qquad S:=\frac{R-\varepsilon}{a_\gf}.
\]
Then $a_\gf S+\varepsilon=R$.
There is a constant $C_G\geq1$, depending only on $G$, such that
\[
  \varkappa\bigl(b_\gf(R-\varepsilon)\bigr)
  \leq C_G\varkappa(b_\gf R)
  \qquad(R>0).
\]
For $R\leq1$, this follows from $R-\varepsilon\geq R/2$
and boundedness of
$\varkappa(b_\gf R/2)/\varkappa(b_\gf R)$ on $(0,1]$.
For $R\geq1$, use $R-\varepsilon\geq R-1/2$ and
$\varkappa(t)\sim2e^{-t}$.
The bound is independent of $\lambda_0$ and $\varepsilon_0$.

We may assume $v\neq0$.
Choose $u\in(V_{\lambda_0})_{\leq L}$ with
\[
  \|u\|_2=\|v\|_2,\qquad
  \langle v,u\rangle=\|v\|_2^2.
\]
The cutoff version of Lemma \ref{lem:small-support-smoothing}
gives a function $\phi_u$ supported in $B_R$ with
$\phi_u*v_{K,\lambda_0}=u$ and
\[
  \|\phi_u\|_2
  \leq C_{\lambda_0}\varepsilon^{-M_{\lambda_0}}
  e^{\delta_{\lambda_0}(S)}
  e^{\delta_G(S)L}\|u\|_2.
\]
Pairing the interpolation identity with $v$, and using
Cauchy--Schwarz, gives
\[
  \|v\|_2^2
  \leq |B_R|^{1/2}\|\phi_u\|_2
  \sup_{g\in B_R}|m_{v,v_{K,\lambda_0}}(g)|.
\]
We have $|B_R|^{1/2}\leq C_Ge^{aR}$ and
\[
  \varepsilon^{-M_{\lambda_0}}
  \leq C_{\lambda_0}
       e^{M_{\lambda_0}\varkappa(b_\gf R)}.
\]
For the latter bound, use
$\varepsilon\geq c_{\lambda_0}R$ and
$\varkappa(b_\gf R)=\log(1/R)+O_G(1)$ when $R\leq1$;
the left side is bounded when $R\geq1$.

Thus, with
\[
  c_1:=4qmC_G,\qquad
  d_{\lambda_0}:=
  C_G(8qm+2\ell_{\lambda_0})+M_{\lambda_0},
\]
we obtain
\begin{equation}\label{eq:preliminary-all-radius}
  \|v\|_2
  \leq C_{\lambda_0}e^{aR}
  \exp\!\left(
    (c_1L+d_{\lambda_0})\varkappa(b_\gf R)
  \right)
  \sup_{g\in B_R}|m_{v,v_{K,\lambda_0}}(g)|.
\end{equation}

To replace the volume factor by a polynomial, set
\[
  T(L):=1+b_\gf^{-1}\log(1+L),
  \qquad N:=a/b_\gf.
\]
If $R\leq T(L)$, then $e^{aR}\leq e^a(1+L)^N$,
and \eqref{eq:preliminary-all-radius} gives the assertion.
If $R>T(L)$, apply that estimate at radius $T(L)$.
Since
\[
  \varkappa(b_\gf T(L))
  \leq C_Ge^{-b_\gf T(L)}
  =C_Ge^{-b_\gf}(1+L)^{-1},
\]
the quantity
$(c_1L+d_{\lambda_0})\varkappa(b_\gf T(L))$
is bounded independently of $L$.
Monotonicity of the supremum therefore gives
\[
  \sup_{g\in B_R}|m_{v,v_{K,\lambda_0}}(g)|
  \geq C_{\lambda_0}(1+L)^{-N}\|v\|_2,
\]
which is stronger than required.
Consequently we may take
\[
  c_2=b_\gf=\frac1{4a_\gf},
  \qquad N=4a_\gf(\|\rho\|+1).
\]
\end{proof}

\subsection{Changing generators and passing to general modules}

We spell out why the small-radius loss introduced by changing
generators has the form allowed in
Theorem \ref{thm lower bound}.

\begin{lemma}\label{lem:change-generators-small-radius}
Let $E$ generate $\widetilde V$, and let
$H\subset\widetilde V$ be any fixed finite set.
There are constants $C>0$ and $M\geq0$ such that
\[
  \sup_{\substack{g\in B_{R-h}\\ \eta\in H}}
  |m_{v,\eta}(g)|
  \leq
  C h^{-M}
  \sup_{\substack{g\in B_R\\ \xi\in E}}
  |m_{v,\xi}(g)|,
  \qquad
  h:=\min(R/2,1/2),
\]
for every $R>0$ and $v\in V$.
\end{lemma}

\begin{proof}
Express every $\eta\in H$ as a finite sum
\[
  \eta=\sum_{\xi\in E}u_{\eta,\xi}\xi,
  \qquad u_{\eta,\xi}\in\U(\gf).
\]
The corresponding matrix coefficients are obtained from
$m_{v,\xi}$ by differential operators of fixed order
acting through left multiplication on the argument.

We recall why interior estimates can be applied uniformly
in $v$.
The vectors in $E$ are $K$-finite, and the center
$\mathcal Z(\gf)$ acts locally finitely on the
Harish--Chandra module $\widetilde V$.
With compatible signs, a linear combination of the
$\gf$-Casimir and twice the $\kf$-Casimir gives an elliptic
sum of squares. Use its realization by right-invariant
differential operators, so that it acts on the testing
vector in the coefficient.
On the space generated from $E$ by $K$ and the center,
the relevant central and compact-Casimir actions have
finite-dimensional joint spectral data.
It follows that a fixed polynomial in this elliptic
operator annihilates every $m_{v,\xi}$, $\xi\in E$.
The polynomial is independent of $v$.

Interior elliptic estimates for this fixed elliptic
equation bound the required derivatives at $g$ by
\[
  C h^{-M}
  \sup_{x\in U_hg}|m_{v,\xi}(x)|,
\]
where $U_h$ is a sufficiently small metric neighborhood
of the identity contained in $B_h$.
Right translations make the constants independent of $g$.
Since
\[
  U_hB_{R-h}\subset B_R,
\]
the asserted inequality follows.
\end{proof}

\begin{proof}[Proof of Theorem \ref{thm lower bound}]
By Definition \ref{def:fine-module}, choose a presentation of
$\widetilde V$ by a finite direct sum of modules
$V_{\lambda_j}\otimes F_j$ with Kostant parameters.
Taking contragredients embeds $V$ into the corresponding
finite direct sum of $V_{-\lambda_j}\otimes\widetilde F_j$.
We apply the spherical lower bound to these ambient modules
and then restrict to $V$.
First consider a single $K$-type. Start with Theorem \ref{thm lower bound spherical}
and apply the reductions of \cite[Section~4]{GKKS}:
finite direct sums, tensoring with finite-dimensional
representations, and passage to submodules.
We record the dependence relevant to the present estimate.

Finite direct sums are handled by taking maxima of the
finitely many offsets and polynomial exponents.
For a fixed finite-dimensional tensor factor $F$, the
$K$-types of $V\otimes F$ lie in fixed-width windows:
\[
  \bigl||\sigma|-|\tau|\bigr|\leq C_F.
\]
Thus replacement of $|\sigma|$ by $|\tau|$ changes only
the offset in the $\varkappa$-exponent.
The finite-dimensional matrix-coefficient estimates on a
fixed small ball contribute fixed constants.
On large balls they may contribute an exponential in
$R$; the logarithmic radius truncation used in the
spherical proof converts this into a polynomial in
$1+|\tau|$.
The resulting polynomial exponent is allowed to depend
on the fixed module.

Passage to a submodule is compatible with the pairing:
the contragredient map is surjective, so the images of
a finite generating set are generators of the
contragredient submodule.
The restricted globalization norm is
$G$-continuous, and comparison with the prescribed norm
$p$ introduces only a polynomial factor on $K$-types.

These reductions first give the assertion for a suitable
finite generating set $H$.
Apply Lemma \ref{lem:change-generators-small-radius}
to pass from $H$ to the prescribed set $E$.
The interior collar does not require a loss in the radius rate.
For $h=\min(R/2,1/2)$ there is $C_G\geq1$ such that
\[
  \varkappa(b_\gf(R-h))\leq C_G\varkappa(b_\gf R)
  \qquad(R>0).
\]
For $R\leq1$, compare $R-h$ with $R/2$;
for $R\geq1$, compare it with $R-1/2$.
The logarithmic and exponential asymptotics of $\varkappa$
give a bound on the respective ratios.
Also,
\[
  h^M\geq C e^{-M\varkappa(b_\gf R)}.
\]
Thus the generator change is absorbed by increasing the
existing coefficient $c_1$ and offset $d$, while retaining
the same group-dependent radius constant $b_\gf$.

The polynomial losses from norm comparison, and hence
the dependence on $p$, are absorbed into $N$ by
\eqref{pq compare}.
This proves the single-type version of \eqref{low bound}, with $c_1,c_2$ depending
only on $G$ and with the stated dependence of the
remaining constants.

Finally, we pass from one $K$-type to the spectral cutoff.
For the continuous isotypical projection $\mathsf P_\tau$,
right $K$-invariance of $B_R$ gives
\[
  \sup_{\substack{g\in B_R\\\xi\in E}}
  |m_{\mathsf P_\tau v,\xi}(g)|
  \leq
  \dim(\tau)
  \sup_{\substack{g\in B_R\\\xi\in E}}
  |m_{v,\xi}(g)|.
\]
Here we use
$\mathsf P_\tau v=\dim(\tau)\int_K
\overline{\chi_\tau(k)}\,k\cdot v\,dk$
and $\|\chi_\tau\|_{L^1(K)}\leq1$.
For $v\in V_{\leq L}$, sum the single-type estimates and use
$p(v)\leq\sum_{|\tau|\leq L}p(v_\tau)$.
Since
\[
  \sum_{|\tau|\leq L}\dim(\tau)\leq C_G(1+L)^{C_G},
\]
the additional loss is polynomial.
Increasing the existing exponent $N$ proves the stated
cutoff estimate without changing $c_1,c_2$, or $d$.
\end{proof}

\section{Superexponential growth of eigenfunctions on Riemannian symmetric spaces}
\label{sec:superexponential-growth}

Let $Z=G/K$ be the Riemannian symmetric space attached to $G$. We write ${\mathbb D}(Z)\simeq S(\af_\C)^W$ for the commutative 
algebra of $G$-invariant differential operators.
The characters of $\mathbb D(Z)$ are parametrized by
Weyl-group orbits $W\cdot\lambda=[\lambda]$,
$\lambda\in\af_\C^*$.
In each Weyl-group orbit $[\lambda]$, we can and will choose
a representative $\lambda$ such that $-\lambda$ satisfies
the Kostant condition \eqref{Kos}.
Recall the nondegenerate $G$-equivariant pairing
$V_\lambda^\infty\times V_{-\lambda}^\infty\to \C$,
which is given by integration over $K$.
We write $V_\lambda^{-\omega}$ for the hyperfunction
completion of $V_\lambda$, that is,
$V_\lambda^{-\omega}=(V_{-\lambda}^\omega)'$ as $G$-modules.
In the compact picture
$V_\lambda^\infty=C^\infty(K/M)\subset L^2(K/M)$,
which is independent of $\lambda$, we have
$$V_\lambda^{-\omega}=\{ v=\sum_{\tau \in \widehat K_M}  v_\tau \mid (\forall \varepsilon >0) \, \sup_{\tau} e^{- \varepsilon|\tau|} \|v_\tau\|_2<\infty\}=C^{-\omega}(K/M).$$

\par Write $C^\infty(Z)_{[\lambda]}$ for the $\mathbb D(Z)$-eigenspace attached to $[\lambda]$ and recall that the Poisson transform 

 \begin{equation}\label{eq:se-poisson-convention} \Pc_\lambda:  V_\lambda^{-\omega}\to C^\infty(Z)_{[i\lambda]}, \ \ v\mapsto \left(gK\mapsto
 \bigl\langle \pi_\lambda(g^{-1})v,
                     v_{K,-\lambda}\bigr\rangle\right)
\end{equation}
is a $G$-equivariant isomorphism, see \cite[Theorem~B.1]{GKKS}.

We sometimes use the abbreviation
\[
  f_v:=\Pc_\lambda(v)
  \qquad(v\in V_\lambda^{-\omega}).
\]
Let $z_0=K\in Z$ be the standard base point and let $d(\cdot, \cdot)$ be the left-invariant Riemannian metric on $Z$ induced from the inner product on $\kf^\perp \subset \gf$. 
Note that 
$$B_R\cdot z_0 =B_R/K=\{ z\in Z\mid d(z,z_0)\leq R\}.$$
In the sequel, we write $d(z):=d(z,z_0)$.
We say that a function $f\in C^\infty(Z)$ is of at most double-exponential growth provided that there exists a constant $a>0$ such that 
$$\sup_{z\in Z} |f(z)| e^{-e^{a d(z)}}<\infty.$$ 

Our goal is now to apply the lower bound for spherical matrix coefficients to
characterize joint eigenfunctions $f_v$ of finite double-exponential growth via a growth condition on the $K$-types of  $v=\sum v_\tau$.

For $f\in C^\infty(Z)$ and $R>0$, it is useful to introduce the quantity
\begin{equation*}
  M_f(R):=\sup_{d(z)\leq R}|f(z)|.
\end{equation*}

For the arguments in this section, we use the
large-radius consequence of
Theorem \ref{thm lower bound spherical}.
The proof in Section~6 permits the choice
\begin{equation*}
  b_\gf:=\frac1{4a_\gf}.
\end{equation*}
Indeed, for any fixed $R_0>0$,
\[
  \varkappa(b_\gf R)\leq C_{G,R_0}e^{-b_\gf R}
  \qquad(R\geq R_0).
\]
The parameter-dependent offset in the lower bound
contributes only a bounded factor on this range.
Consequently, there are $b_G>0$ and
$C_{\lambda,R_0}>0$ such that the observability estimates
below have exponential cost
$b_Ge^{-b_\gf R}|\tau|$.
We also set
\begin{equation*}
  c_\gf:=\max_{\alpha\in\Sigma}\|\alpha\|.
\end{equation*}
Throughout this section, set 
\[
  \langle\tau\rangle:=1+|\tau|
  \qquad(\tau\in\widehat K).
\]
Our goal in this section is to characterize eigenfunctions
of at most double-exponential growth through their boundary
Fourier coefficients.

\begin{theorem}
\label{thm:se-growth-coefficients} Let $\lambda\in \af_\C^*$ be such that $-\lambda$ satisfies the Kostant condition \eqref{Kos} and let 
$f=f_v=\Pc_\lambda (v)\in C^\infty(Z)_{[i\lambda]}$ for $v\in V_\lambda^{-\omega}$. Then the following assertions hold: 

\begin{enumerate}[label=(\roman*),ref=(\roman*)]
\item\label{part:thm:se-growth-coefficients:1}
If, for some $a>0$ and constants $C_0,C_1>0$,
$$
  M_f(R)\leq C_0\exp(C_1e^{aR})
  \qquad(R\geq0),$$
then there are constants $C_0',C_1'>0$ such that
$$
  \|v_\tau\|_2
  \leq
  C_0'\exp\left(
    C_1' \langle \tau \rangle^{\frac{a}{a+b_\gf}}
  \right)
  \qquad(\tau\in\widehat K_M).
$$
\item\label{part:thm:se-growth-coefficients:2}
If, for some $0<q<1$ and constants $C_0,C_1>0$,
$$
  \|v_\tau\|_2
  \leq C_0\exp(C_1 \langle \tau \rangle^q)
  \qquad(\tau\in\widehat K_M),
$$
then there are constants $C_0',C_1'>0$ such that
$$  M_f(R)
  \leq
  C_0'\exp\left(
    C_1'e^{c_\gf R\frac{q}{1-q}}
  \right)
  \qquad(R\geq0).
$$

\end{enumerate}
In both parts one can take $C_0'=C\,C_0$, where $C>0$ and $C_1'>0$
depend only on $G$, $\lambda$ and $(a,C_1)$ in
\ref{part:thm:se-growth-coefficients:1}, respectively on $G$, $\lambda$
and $(q,C_1)$ in \ref{part:thm:se-growth-coefficients:2}.
\end{theorem}

\begin{remark} (a) The two quantitative implications need not have matching
exponents: the lower estimate uses $b_\gf$, whereas the upper
estimate uses $c_\gf$. Nevertheless, the resulting characterization
of the union of these growth classes is exact. 

(b) Recall from Subsection \ref{subsection: standard globalizations}
the dual Gevrey globalization $V_\lambda^{-{\rm gev}}$
of $V_\lambda$.
Then the theorem says that the space of eigenfunctions
of at most double-exponential growth, equipped with its
natural inductive-limit topology, is isomorphic to
$V_\lambda^{-{\rm gev}}$.
More explicitly, take the inductive limits of the weighted normed spaces defined by
\[
 \|f\|_{a,b}=\sup_{R\geq0}e^{-be^{aR}}M_f(R),\qquad
 \|v\|_{q,c}=\sup_{\tau}e^{-c\langle\tau\rangle^q}\|v_\tau\|_2,
\]
where $a,b,c>0$ and $0<q<1$. By the dependence of the constants recorded at the end of Theorem \ref{thm:se-growth-coefficients}, the estimates of the theorem bound each fixed step continuously in a suitable step on the other side. Thus the Poisson transform and its inverse are continuous for these inductive-limit topologies. 
\par \noindent(c) Weighted function spaces on a homogeneous space $G/H$ which model double exponential growth are studied systematically in \cite{GK26}.
\end{remark}

\subsection{Ball observability and the lower estimate}

Let $E$ be a complete topological vector space carrying
a representation of $K$.
For each $\tau\in\widehat K$, there is a projection
$\mathsf P_\tau:E\to E[\tau]$
onto the corresponding isotypical component.
Writing $d_\tau=\dim\tau$ and denoting the character of
$\tau$ by $\chi_\tau$, this projection is given by
\[
  \mathsf P_\tau(v)
  =
  d_\tau\int_K
  \overline{\chi_\tau(k)}\, k\cdot v \dd k \qquad (v\in E),
\]
where $\dd k$ is normalized Haar measure on $K$.

\begin{proposition}
\label{prop:se-ball-observability}
There are constants $b>0$, $D\geq0$, $R_0>0$, and $C_\lambda>0$
such that
\begin{equation*}
  \|v_\tau\|_2
  \leq
  C_\lambda \langle \tau \rangle^D
  \exp\left(
    b e^{-b_\gf R}\langle \tau \rangle
  \right)
  M_{f_v}(R)
\end{equation*}
for every $R\geq R_0$ and $\tau\in\widehat K_M$.
\end{proposition}

\begin{proof}
Put $f_\tau=\Pc_\lambda (v_\tau)$. The vector $v_\tau$ belongs to
the Harish--Chandra module $V_\lambda$. Apply
Theorem \ref{thm lower bound spherical} with parameter
$\lambda_0=-\lambda$ and vector $v_\tau\in V_{-\lambda_0}$.
The convention \eqref{eq:se-poisson-convention} and
$B_R^{-1}=B_R$ give
\begin{equation}\label{eq:se-observability-component}
  \|v_\tau\|_2
  \leq
  C_\lambda \langle \tau \rangle^N
  \exp\left(
    b e^{-b_\gf R}\langle \tau \rangle
  \right)
  M_{f_\tau}(R).
\end{equation}
We have harmlessly replaced $|\tau|$ by $\langle \tau \rangle$ in the
exponential.

For $R\geq R_0$, use
$\varkappa(b_\gf R)\leq C_{G,R_0}e^{-b_\gf R}$.
The term
$d_{-\lambda}\varkappa(b_\gf R)$ is bounded uniformly
on this range and is absorbed into $C_\lambda$.
Thus the new offset changes the constant, but not the
rate $b_\gf$ in \eqref{eq:se-observability-component}.

By $K$-equivariance of the Poisson transform,
$f_\tau=\mathsf P_\tau(f)$. Explicitly,
\[
  \mathsf P_\tau (f)(x)
  =
  d_\tau\int_K
  \overline{\chi_\tau(k)}f(k^{-1}x)\dd k.
\]
Since the metric ball centered at $z_0$ is $K$-invariant,
\[
  M_{f_\tau}(R)
  \leq
  d_\tau\|\chi_\tau\|_{L^1(K)}M_f(R)
  \leq d_\tau M_f(R).
\]
The last inequality follows from
$\|\chi_\tau\|_{L^2(K)}=1$ and the normalization of Haar measure.
Absorbing the polynomial bound for $d_\tau$ (Weyl dimension formula) into
\eqref{eq:se-observability-component} proves the assertion.
\end{proof}

\begin{proof}[Proof of Theorem \ref{thm:se-growth-coefficients}(i)]
Assume first that $v_\tau\neq0$. Proposition
\ref{prop:se-ball-observability} and the assumption on the growth of $f_v$
 imply
\[
  \log\|v_\tau\|_2
  \leq
  C+D\log \langle \tau \rangle
  +C_1e^{aR}
  +b \langle \tau \rangle e^{-b_\gf R}.
\]
For sufficiently large $\langle \tau \rangle$, choose
\[
  R=\frac{\log \langle \tau \rangle}{a+b_\gf}\geq R_0.
\]
Then
\[
  e^{aR}
  =
  \langle \tau \rangle^{a/(a+b_\gf)},
  \qquad
  \langle \tau \rangle e^{-b_\gf R}
  =
  \langle \tau \rangle^{a/(a+b_\gf)}.
\]
The term $D\log \langle \tau \rangle$ is absorbed into the same power.
For the remaining finitely many $K$-types, apply
Proposition \ref{prop:se-ball-observability} with $R=R_0$ and use
$M_f(R_0)\leq C_0\exp(C_1e^{aR_0})$.
The assertion is automatic when $v_\tau=0$.

In the displayed bound for $\log\|v_\tau\|_2$, the constant is
$C=\log(C_\lambda C_0)$ with $C_\lambda$ as in
Proposition \ref{prop:se-ball-observability}.
Hence $C_1'$ depends only on $G$, $\lambda$, $a$ and $C_1$, and
$C_0'$ can be taken to be $C_0$ times a constant depending only on
the same data.
\end{proof}

\subsection{A quantitative upper estimate for the Poisson kernel}

We first record an analytic-vector estimate for translates of
the spherical vector. All Hilbert norms in the next lemma are
the compact-picture $L^2(K/M)$-norms.
Recall the $K$-biinvariant domains $K_\C(r)$ from \eqref{def K domain}.

\begin{lemma}
\label{lem:se-translated-spherical}
Fix a principal-series parameter $\nu\in\af_\C^*$, and put
\[
  u_g:=\pi_\nu(g)v_{K,\nu} \qquad (g\in G).
\]
There are constants $c,C,b>0$ and $D\geq0$ such that
\begin{equation*}
  \|\mathsf P_\tau (u_g)\|_2
  \leq
  C \langle \tau \rangle^D e^{bR}
  \exp\left(
    -c e^{-c_\gf R}\langle \tau \rangle
  \right)
\end{equation*}
for all $R\geq0$, $g\in B_R$, and
$\tau\in\widehat K_M$.
\end{lemma}

\begin{proof}
The spherical vector $v_{K,\nu}$ is $G$-analytic by
Lemma \ref{lemma K-omega}. Thus its orbit map $g\mapsto \pi_\nu(g)v_{K,\nu}$ in the Banach
globalization $L^2(K/M)$ has a holomorphic extension to a fixed
complex neighborhood of the identity. In particular, for some
$\epsilon>0$, the values
\[
  \pi_\nu(\exp X)v_{K,\nu},
  \qquad
  X\in\gf_\C,\quad \|X\|\leq\epsilon,
\]
are defined by this extension and are uniformly bounded, after
shrinking $\epsilon$ if necessary. Here $\nu$ is fixed, and $\epsilon$ is allowed to depend on $\nu$.
No uniformity in the principal-series parameter is needed.

The compact-picture principal series satisfies an operator
bound
\begin{equation*}
  \|\pi_\nu(g)\|_{\op}\leq Ce^{bR}
  \qquad(g\in B_R).
\end{equation*}
This follows, for example, directly from the compact-picture
action and its Jacobian; it is also the usual exponential
operator growth bound in this Banach globalization.

For $g\in B_R$, the Cartan decomposition and compatibility of
the norm with the Cartan involution give
\begin{equation}\label{eq:se-adjoint-growth}
  \|\Ad(g^{\pm1})\|_{\op}\leq e^{c_\gf R}.
\end{equation}
Indeed, the $K$-factors act isometrically, and the eigenvalues
of $\Ad(\exp H)$ are $1$ and $e^{\alpha(H)}$.

Analytic continuation of the real orbit identity yields,
locally at the identity, for $Y\in \kf$ 
\begin{equation*}
  \pi_\nu(\exp(iY))u_g
  =
  \pi_\nu(g)
  \pi_\nu\bigl(
    \exp(i\Ad(g^{-1})Y)
  \bigr)v_{K,\nu}.
\end{equation*}
Choose $c_0>0$ sufficiently small. By
\eqref{eq:se-adjoint-growth}, the right-hand side is defined
and bounded by $Ce^{bR}$ whenever
\[
  \|Y\|\leq 2c_0e^{-c_\gf R}.
\]
The left $K$-action is unitary. Consequently the $K$-orbit map
of $u_g$ extends holomorphically to a neighborhood of
$\overline{K_\C(s_R)}$, where
\[
  s_R:=c_0e^{-c_\gf R},
\]
and satisfies
\begin{equation}\label{eq:se-tube-bound}
  \sup_{z\in \overline{K_\C(s_R)}}
  \|\pi_\nu(z)u_g\|_2
  \leq Ce^{bR}.
\end{equation}
The extensions used here agree on overlaps by uniqueness of
analytic continuation from the real orbit map.

We claim the elementary highest-weight estimate
\begin{equation}\label{eq:se-highest-weight}
  \|\mathsf P_\tau (u)\|_2
  \leq
  \sqrt{d_\tau}\,e^{-s|\tau|}
  \sup_{z\in \overline{K_\C(s)}}
  \|\pi_\nu(z)u\|_2,
\end{equation}
valid whenever the $K$-orbit map of $u$ is holomorphic on a
neighborhood of $\overline{K_\C(s)}$.

This is the estimate \eqref{eq:hyperfunction-component-estimate} in the
proof of Proposition \ref{prop:hyperfunction-analytic-filtration}, with
the norm of $L^2(K/M)$ in place of the seminorm $p_\varepsilon$; we
repeat the short argument.
Let $p_\tau^+$ be the orthogonal projection
onto a highest-weight line in the representation space of
$\tau$, acting on the representation factor of the isotypical
component. Schur orthogonality gives
\[
  \int_K
  \|p_\tau^+\pi_\nu(k)\mathsf P_\tau (u)\|_2^2\dd k
  =
  \frac{1}{d_\tau}\|\mathsf P_\tau (u)\|_2^2.
\]
Hence some $K$-translate has highest-weight component of norm
at least $d_\tau^{-1/2}\|\mathsf P_\tau (u)\|_2$. An imaginary
torus element of norm $s$, with sign aligned with the highest
weight, amplifies this component by $e^{s|\tau|}$.
This proves \eqref{eq:se-highest-weight}. The same argument
applies in the presence of multiplicities, since the
multiplicity factor is unaffected by the $K$-action.

Apply \eqref{eq:se-highest-weight} with $s=s_R$ and use
\eqref{eq:se-tube-bound}. Polynomial growth of $d_\tau$ gives
\[
  \|\mathsf P_\tau (u_g)\|_2
  \leq
  C \langle \tau \rangle^D e^{bR}
  e^{-c_0e^{-c_\gf R}|\tau|}.
\]
Replacing $|\tau|$ by $\langle \tau \rangle$ only changes the fixed constant,
since $e^{-c_\gf R}\leq1$. This proves the lemma.
\end{proof}

We conclude an upper estimate:
\begin{corollary}
\label{cor:se-poisson-upper}
For a fixed $\lambda$, there are constants $c,C,b>0$ and
$D\geq0$ such that
\begin{equation*}
  M_{f_\tau}(R)
  \leq
  C \langle \tau \rangle^D e^{bR}
  \exp\left(
    -c e^{-c_\gf R}\langle \tau \rangle
  \right)\|v_\tau\|_2
\end{equation*}
for all $R\geq0$ and all boundary $K$-finite vectors $v_\tau$
of type $\tau$.

This estimate does not require the cyclicity assumption
\eqref{Kos}.
\end{corollary}

\begin{proof}
By invariance of the bilinear pairing,
\[ f_\tau (gK)
  =
  \bigl\langle
    v_\tau,\pi_{-\lambda}(g)v_{K,-\lambda}
  \bigr\rangle.
\]
Only the component of type $\tau^\vee$ in the second argument
contributes. The bilinear $L^2$ pairing satisfies the
Cauchy--Schwarz inequality, and $|\tau^\vee|=|\tau|$. Apply
Lemma \ref{lem:se-translated-spherical} with $\nu=-\lambda$
and take the supremum over $g\in B_R$.
\end{proof}

\subsection{Summation and the upper growth bound}

\begin{proof}[Proof of Theorem \ref{thm:se-growth-coefficients}(ii)]
Assume the coefficient bound in
Theorem \ref{thm:se-growth-coefficients}(ii), and put $A:=C_1$.
Set
\[
  \delta_R:=ce^{-c_\gf R},
\]
where $c>0$ is the constant in
Corollary \ref{cor:se-poisson-upper}.
That corollary gives
\[
  M_{f_\tau}(R)
  \leq
  Ce^{bR}\langle\tau\rangle^D
  \exp\left(
    A\langle\tau\rangle^q-\delta_R\langle\tau\rangle
  \right).
\]
For each fixed $R$, the right-hand side is summable over
$\widehat K_M$: since $q<1$, the negative linear term
dominates the positive term of order $\langle\tau\rangle^q$,
and the number of $K$-types of bounded length grows at
most polynomially.
Thus $\sum_\tau f_\tau$ converges absolutely and uniformly
on every fixed metric ball, and its sum is
$f=\Pc_\lambda(v)$.
The triangle inequality now gives
\begin{equation}\label{eq:se-sum}
\begin{split}
  M_f(R)
  &\leq
  \sum_{\tau\in\widehat K_M}M_{f_\tau}(R)\\
  &\leq
  Ce^{bR}
  \sum_{\tau\in\widehat K_M}
  \langle\tau\rangle^D
  \exp\left(
    A\langle\tau\rangle^q-\delta_R\langle\tau\rangle
  \right).
\end{split}
\end{equation}

For $\delta>0$ and $x\geq0$, elementary maximization gives
\begin{equation*}
  Ax^q-\delta x
  \leq
  C_{A,q}\delta^{-q/(1-q)}-\frac{\delta x}{2}.
\end{equation*}
The number of $K$-types of bounded length is polynomially
bounded. It follows that, for $0<\delta\leq c$, there are
$J,C>0$ such that
\[
  \sum_{\tau\in\widehat K_M}
  \langle \tau \rangle^D e^{-\delta \langle \tau \rangle/2}
  \leq C(1+\delta^{-J}).
\]
Consequently,
\[
  \sum_{\tau\in\widehat K_M}
  \langle \tau \rangle^D
  \exp(A \langle \tau \rangle^q-\delta \langle \tau \rangle)
  \leq
  C(1+\delta^{-J})
  \exp\left(
    C'\delta^{-q/(1-q)}
  \right).
\]
Substituting $\delta=\delta_R$ into
\eqref{eq:se-sum} yields
\[
  M_f(R)
  \leq
  Ce^{b'R}
  \exp\left(
    C'e^{c_\gf Rq/(1-q)}
  \right).
\]
The factor $e^{b'R}$ is absorbed by enlarging the constants
in the double exponential. This proves
the conclusion of Theorem \ref{thm:se-growth-coefficients}(ii).

The constant $C$ in the last estimate is $C_0$ times a factor
depending only on $G$, $\lambda$, $q$ and $A=C_1$, and $b'$ and $C'$
depend only on the same data. This gives the asserted dependence of
$C_0'$ and $C_1'$.
\end{proof}

\subsection{Growth orders}

The preceding conclusions can be expressed independently of
the constants in the defining bounds. Define
\begin{equation*}
  \mathbf a(f)
  :=
  \limsup_{R\to\infty}
  \frac{\log\log(e+M_f(R))}{R}
\end{equation*}
and
\begin{equation*}
  \mathbf q(v)
  :=
  \limsup_{\substack{\tau\in\widehat K_M\\\langle \tau \rangle\to\infty}}
  \frac{\log\log(e+\|v_\tau\|_2)}
       {\log \langle \tau \rangle}.
\end{equation*}
These quantities take values in $[0,\infty]$.
If only finitely many coefficients are nonzero, the second
quantity is zero.

We conclude a comparison of growth orders:
\begin{corollary}
\label{cor:se-orders}
Assume that $-\lambda$ satisfies \eqref{Kos}, and let $f=f_v=\Pc_\lambda(v)$.
\begin{enumerate}[label=(\roman*),ref=(\roman*)]
\item If $\mathbf a(f)<\infty$, then
\begin{equation*}
  \mathbf q(v)
  \leq
  \frac{\mathbf a(f)}
       {\mathbf a(f)+b_\gf}.
\end{equation*}
\item If $\mathbf q(v)<1$, then
\begin{equation*}
  \mathbf a(f)
  \leq
  c_\gf\frac{\mathbf q(v)}
             {1-\mathbf  q(v)}.
\end{equation*}
\end{enumerate} 
In particular,
\begin{equation*}
  \mathbf a(f)<\infty
  \quad\Longleftrightarrow\quad
  \mathbf q(v)<1.
\end{equation*}
\end{corollary}

\begin{proof}
For every $a>\mathbf a(f)$ with $a>0$, the definition of
$\mathbf a(f)$ implies the growth bound assumed in
Theorem \ref{thm:se-growth-coefficients}(i), after adjusting
the constants on a bounded interval of radii. Apply
Theorem \ref{thm:se-growth-coefficients}(i) and let
$a\downarrow\mathbf a(f)$.

Similarly, for every
$\mathbf q(v)<q<1$ with $q>0$, the definition of
$\mathbf q(v)$ implies the coefficient bound assumed in
Theorem \ref{thm:se-growth-coefficients}(ii), after adjusting
the constants to account for finitely many coefficients. Apply
Theorem \ref{thm:se-growth-coefficients}(ii) and let
$q\downarrow\mathbf q(v)$.
These arguments also cover either order being zero.
\end{proof}

\section{Applications to the Poisson transform}
\label{sec:filtered-boundary}

Throughout this section we impose the complexification
hypotheses of Appendix \ref{Appendix Runge}:
$G_\C$ is simply connected and semisimple, $G$ is its connected
real form, and $K$ is connected.
The statements below are made in this setting; no passage
through disconnected groups or additional central factors is
implicit.

This section clarifies the implications of Theorem \ref{thm: sharp PW} for the mapping properties of the Poisson transform.  Schmid's approach shows, as detailed in \cite[Appendix~B]{GKKS}, that Theorem \ref{thm: sharp PW} implies the Helgason conjecture. Here, we discuss quantitative refinements of this result. 

Let $Z=G/K$, and let $\Xi\subset Z_\C$ be its crown domain
(see Appendix \ref{Appendix Runge}).
It is known that $\Xi$ is Stein, see \cite[Th. 6]{BHH} or \cite[Th. 1.3]{GK}.
In Theorem \ref{thm:main-Runge}, we establish the additional
result that $\Xi$ is Runge in $Z_\C$.
The relevance of $\Xi$ is that all joint eigenfunctions
on $Z$ extend holomorphically to $\Xi$.
More precisely, the restriction map
\begin{equation} \label{restriction crown} \OO(\Xi)_{[i\lambda]} \to C^\infty(Z)_{[i\lambda]}\end{equation} 
is a $G$-equivariant topological isomorphism when
$\OO(\Xi)$ is equipped with the Fr\'echet topology of
uniform convergence on compact subsets.
This follows from the holomorphic extension theorem for
Harish--Chandra modules; see, for example, \cite{KSt}
or \cite{KS}.

For $r>0$, we now define a $K$-invariant enlargement of
$\Xi$ by
\begin{equation*}
  Z_\C(r):=K_\C(r)\Xi.
\end{equation*}
We equip $\OO(Z_\C(r))$ with its compact-open
Fr\'echet topology.
We consider the continuous $K$-action 
$$ K\times \OO(\Xi)\to \OO(\Xi), \qquad (k,f)\mapsto k\cdot f; \ (k\cdot f)(z)=f(k^{-1}\cdot z).$$
The following lemma removes a technical obstacle
encountered in \cite[Appendix~B]{GKKS}.
\begin{lemma}\label{lemma:crown extension} Let $r>0$ and $f\in \OO(\Xi)$. Then the following are equivalent: 
\begin{enumerate}[label=(\roman*),ref=(\roman*)]
\item\label{part:lemma:crown extension:1} $f$ extends to a holomorphic function on $Z_\C(r)$. 
\item\label{part:lemma:crown extension:2} The orbit map $K\to \OO(\Xi), k \mapsto k\cdot f$ extends holomorphically to $K_\C(r)$. 
\end{enumerate} 
\end{lemma}
\begin{proof}
Suppose first that $\widetilde f\in\OO(Z_\C(r))$ extends $f$.
Since $K_\C(r)$ is stable under inversion, the formula
\[
  a\longmapsto
  \bigl(z\longmapsto \widetilde f(a^{-1}\cdot z)\bigr)
\]
defines a holomorphic map from $K_\C(r)$ to $\OO(\Xi)$
extending the $K$-orbit map of $f$.

Conversely, suppose that the orbit map extends to a holomorphic map
\[
  \Phi:K_\C(r)\longrightarrow\OO(\Xi).
\]
Consider the holomorphic submersion
\[
  p:K_\C(r)\times\Xi\longrightarrow Z_\C(r),
  \qquad p(a,z)=a\cdot z,
\]
and the jointly holomorphic function
\[
  F(a,z):=\Phi(a^{-1})(z).
\]
For $g\in K$, the orbit-map identity, initially on $K$ and
then by holomorphic continuation, gives
\[
  F(ag^{-1},g\cdot z)=F(a,z).
\]

We claim that $dF$ vanishes on $\ker dp$.
At $(a,z)$, this vertical tangent space consists of the vectors
\[
  \left.\frac{d}{dt}\right|_{t=0}
  \bigl(a\exp(-tX),\exp(tX)\cdot z\bigr),
  \qquad X\in\kf_\C.
\]
For $X\in\kf$, the derivative of $F$ in this direction
vanishes by the preceding diagonal $K$-invariance.
Since $F$ is holomorphic, its differential is complex linear.
As $\kf_\C$ is the complex span of $\kf$, the derivative
therefore vanishes for every $X\in\kf_\C$.

Thus $F$ is locally constant on every fiber of $p$.
By Theorem \ref{thm:main-fibers}, these fibers are connected,
so $F$ is constant on each fiber.
Consequently, there is a unique function
$\widetilde f:Z_\C(r)\to\C$ such that
\[
  F=\widetilde f\circ p.
\]
Local holomorphic sections of the submersion $p$ show that
$\widetilde f$ is holomorphic.
Finally,
\[
  \widetilde f(z)=F(e,z)=f(z)
  \qquad(z\in\Xi),
\]
so $\widetilde f$ is the desired extension.
\end{proof}

Assume that the spherical vector $v_{K,-\lambda}$ is
$\U(\mathfrak g)$-cyclic.  Then the established Helgason conjecture 
gives a topological $G$-isomorphism
\begin{equation*}
  \Pc_\lambda:V_\lambda^{-\omega}
  \xrightarrow{\;\sim\;} C^\infty(Z)_{[i\lambda]},
\end{equation*}
see \cite{6J} or \cite[Theorem~B.1]{GKKS}.
We use \eqref{restriction crown} to view the Poisson transform henceforth as an isomorphism 
\begin{equation*}
  \Pc_\lambda:V_\lambda^{-\omega}
  \xrightarrow{\;\sim\;} \OO(\Xi)_{[i\lambda]}.
\end{equation*}

Recall that $V_\lambda^{-\omega}=C^{-\omega}(K/M)$
and write
\[
  v=\sum_{\tau\in\widehat K_M}v_\tau,
  \qquad v_\tau\in V_\lambda[\tau],
\]
for the Peter--Weyl expansion of a boundary hyperfunction.
Writing $V_{\lambda,r}^\omega:=(V_\lambda)_r^\omega$,
we recall from \eqref{def:V omega r} that

$$V_{\lambda,r}^\omega=\left\{
  v\in C^{-\omega}(K/M)\mid 
  \sup_{\tau\in\widehat K_M}
  e^{s\abs\tau}\norm{v_\tau}_2<\infty
  \text{ for every }0<s<r
  \right\}. $$
  
For $r>0$, we will further consider the space 
$  \bigl(V_\lambda^{-\omega}\bigr)_r^\omega$, 
which consists of all $f\in C^{-\omega}(K/M)$ for which
the $K$-orbit map
\[
  K\rightarrow C^{-\omega}(K/M),
  \qquad k\mapsto k\cdot f,
\]
extends holomorphically to
$K_\C(r)$, with values in $C^{-\omega}(K/M)$.  We endow $\bigl(V_\lambda^{-\omega}\bigr)_r^\omega$ with the induced topology from
$\mathcal O(K_\C(r),C^{-\omega}(K/M))$. 

Specializing Proposition \ref{prop:hyperfunction-analytic-filtration}
to $V=V_\lambda$ gives the following result.
\begin{proposition}
\label{prop:B-analytic-vectors}
For every $r>0$, 
$\bigl(V_\lambda^{-\omega}\bigr)_r^\omega$  is topologically isomorphic to $V_{\lambda,r}^\omega$.
\end{proposition}
Combining this with Lemma \ref{lemma:crown extension},
we obtain the following theorem.
\begin{theorem}\label{thm:filtered-Poisson}
For every $r>0$, the Poisson transform restricts to a topological
isomorphism
\begin{equation*}
  \Pc_\lambda: V_{\lambda,r}^\omega
  \xrightarrow{\;\sim\;}
  \mathcal O\bigl(Z_\C(r)\bigr)_{[i\lambda]}.
\end{equation*}
In particular, if $v \in V_{\lambda,r}^\omega$, then $\Pc_\lambda(v)$ extends
holomorphically from $Z$ to $Z_\C(r)$.
\end{theorem}

\begin{proof}
The Poisson isomorphism
\[
 \Pc_\lambda:V_\lambda^{-\omega}
 \xrightarrow{\sim}\OO(\Xi)_{[i\lambda]}
\]
is $K$-equivariant. It therefore induces a topological
isomorphism of the corresponding holomorphic $K$-orbit-map spaces.
Proposition \ref{prop:B-analytic-vectors} identifies its source
with $V_{\lambda,r}^\omega$.

By Lemma \ref{lemma:crown extension}, restriction gives a bijection
from $\OO(Z_\C(r))_{[i\lambda]}$ onto the holomorphic orbit-map
stage of $\OO(\Xi)_{[i\lambda]}$.
The descended extension is still a joint eigenfunction:
for every invariant differential operator $D$, the identity
$(D-\chi_{[i\lambda]}(D))f=0$ holds on $\Xi$, and hence everywhere
on the connected domain $Z_\C(r)$ by holomorphic continuation.

The map from an extended function to its orbit map is continuous.
Indeed, for compact sets $A\subset K_\C(r)$ and $C\subset\Xi$,
\[
 \{a^{-1}\cdot z:a\in A,\ z\in C\}
\]
is a compact subset of $Z_\C(r)$, and
\[
 \sup_{\substack{a\in A\\z\in C}}
 |\widetilde f(a^{-1}\cdot z)|
\]
is bounded by the corresponding compact-open seminorm of
$\widetilde f$.
Composing with the continuous inverse of the Poisson isomorphism
on the orbit-map stages gives a continuous bijection
\[
 \OO(Z_\C(r))_{[i\lambda]}\longrightarrow V_{\lambda,r}^\omega.
\]
Both spaces are Fr\'echet. The open mapping theorem proves that
its inverse is continuous.
\end{proof}

Theorem \ref{thm:filtered-Poisson} is qualitative. It relies on the Helgason
conjecture and the identifications of the analytic stages, but not on the quantitative
bounds of this article.  These quantitative bounds enter in the following comparison theorem between support and holomorphic extension. We recall the structural constants $c_1,c_2, C_1, C_2>0$ from Proposition \ref{prop geometric inclusion} and Theorem \ref{thm: sharp PW}.

Theorem \ref{thm: sharp PW} applies to every spherical principal
series by the following lemma. The lemma and its proof do not use the
standing hypotheses of this section.

\begin{lemma}\label{lem:spherical-fine}
Let $\lambda\in\af_\C^*$. There are a parameter
$\lambda'\in\af_\C^*$ satisfying the Kostant condition \eqref{Kos}
and a finite-dimensional $G$-module $F$ such that $V_\lambda$ is a
quotient of $V_{\lambda'}\otimes F$.
In particular, every spherical principal series $V_\lambda$ is fine.
\end{lemma}

\begin{proof}
The last assertion follows from the first, applied to $\lambda$ and
to $-\lambda$, because $\widetilde V_\lambda=V_{-\lambda}$.

Let $d=\dim\nf$, fix a basis $X_1,\ldots,X_d$ of $\nf$, and consider
the finite-dimensional $G$-module and the vector
\[
 F_0:=\textstyle\bigwedge^d\gf_\C\otimes\bigwedge^d\gf_\C,
 \qquad
 y_0:=(X_1\wedge\cdots\wedge X_d)\otimes(X_1\wedge\cdots\wedge X_d)
 \in F_0,
\]
where $G$ acts through the adjoint representation.
The group $MAN$ normalizes $\nf$. For $m\in M$, $a\in A$ and $n\in N$
we have $\det\Ad(m)|_\nf\in\{\pm1\}$, because $M$ is compact,
$\det\Ad(a)|_\nf=a^{2\rho}$, by the definition of $\rho$, and
$\det\Ad(n)|_\nf=1$, because $\Ad(n)$ is unipotent. Hence
\[
 man\cdot y_0=a^{4\rho}y_0
 \qquad(m\in M,\ a\in A,\ n\in N).
\]
Since $\rho(\alpha^\vee)>0$ for every $\alpha\in\Sigma^+$, we can
choose $j\in\N_0$ such that the parameter $\lambda'\in\af_\C^*$
defined by
\[
 i\lambda'=i\lambda+4j\rho
\]
satisfies \eqref{Kos}. Put $F_1:=F_0^{\otimes j}$ and
$y:=y_0^{\otimes j}\in F_1$, with $F_1=\C$ and $y=1$ if $j=0$.
Then $man\cdot y=a^{4j\rho}y$ for $m\in M$, $a\in A$ and $n\in N$.
Let $F:=F_1^*$ be the contragredient $G$-module.

For $f\in V_{\lambda'}^\infty$ and $\xi\in F$, define
\[
 \Theta(f\otimes\xi)(g):=f(g)\,\xi(g\cdot y)\qquad(g\in G).
\]
Then
\[
 \Theta(f\otimes\xi)(gman)
 =a^{-i\lambda'-\rho}a^{4j\rho}\,\Theta(f\otimes\xi)(g)
 =a^{-i\lambda-\rho}\,\Theta(f\otimes\xi)(g),
\]
so that $\Theta(f\otimes\xi)\in V_\lambda^\infty$. Moreover, for
$h\in G$,
\[
 \Theta\bigl(\pi_{\lambda'}(h)f\otimes h\cdot\xi\bigr)(g)
 =f(h^{-1}g)\,\xi(h^{-1}g\cdot y)
 =\bigl(\pi_\lambda(h)\Theta(f\otimes\xi)\bigr)(g).
\]
Thus $\Theta$ extends linearly to a $G$-equivariant map
$V_{\lambda'}^\infty\otimes F\to V_\lambda^\infty$, which restricts to
a homomorphism of $(\gf,K)$-modules
$\Theta:V_{\lambda'}\otimes F\to V_\lambda$.

It remains to show that $\Theta$ is surjective. Fix a $K$-invariant
Hermitian inner product on $F_1$ and an orthonormal basis
$(x_i)_{i\in I}$ of $F_1$, and let $(\xi_i)_{i\in I}$ be the dual
basis of $F$. The functions
\[
 c_i(k):=\xi_i(k\cdot y)\qquad(k\in K)
\]
are $K$-finite and right $M$-invariant, because $M$ fixes $y$, and
\[
 \sum_{i\in I}|c_i(k)|^2=\|k\cdot y\|^2=\|y\|^2\qquad(k\in K).
\]
Let $\psi\in V_\lambda$. Restriction to $K$ identifies
$V_{\lambda'}$ with the space of $K$-finite right $M$-invariant
functions on $K$. Hence there are $f_i\in V_{\lambda'}$ with
\[
 f_i|_K=\|y\|^{-2}\,\psi|_K\,\overline{c_i}\qquad(i\in I).
\]
Then $\Theta\bigl(\sum_{i\in I}f_i\otimes\xi_i\bigr)$ and $\psi$ are
elements of $V_\lambda^\infty$ which agree on $K$. They are therefore
equal, because $G=KAN$.
\end{proof}

\begin{corollary}
\label{cor:Poisson-filtration}
Assume that $v_{K,-\lambda}$ is $\U(\gf)$-cyclic.
Then the following assertions hold for $r,R>0$.

\medskip
\noindent
(a)
\begin{enumerate}[label=(\roman*),ref=(\roman*)]
\item\label{part:cor:Poisson-filtration:1}
If $r<C_1\varkappa(c_1R)$, then
\[
 \Pc_\lambda(V_{\lambda,R}^{\min})
 \hookrightarrow
 \OO(Z_\C(r))_{[i\lambda]}.
\]
\item\label{part:cor:Poisson-filtration:2}
If $r>C_2\varkappa(c_2R)$, then
\[
 \OO(Z_\C(r))_{[i\lambda]}
 \hookrightarrow
 \Pc_\lambda(V_{\lambda,R}^{\min}).
\]
\end{enumerate}

\medskip
\noindent
(b) If $v_{K,\lambda}$ is also $\U(\gf)$-cyclic, then
\begin{equation}\label{eq:M-convolution-spherical}
 \Pc_\lambda(V_{\lambda,R}^{\min})
 =C_R^\infty(G)*\varphi_\lambda,
\end{equation}
where $\varphi_\lambda$ is the Harish--Chandra spherical function.
\end{corollary}

\begin{proof}
By Theorem \ref{thm:filtered-Poisson}, the Poisson transform
identifies $V_{\lambda,r}^\omega$ with
$\OO(Z_\C(r))_{[i\lambda]}$.
Part~(a)(i) therefore follows from
Proposition \ref{prop geometric inclusion}.

For part~(a)(ii), recall from Lemma \ref{lem:spherical-fine} that
$V_\lambda$ is fine. Theorem \ref{thm: sharp PW} therefore gives
\[
 V_{\lambda,r}^\omega
 \subset V_{\lambda,R}^{\min}.
\]
Transporting the inclusion by the filtered Poisson
isomorphism proves the assertion.

For (b), cyclicity of $v_{K,\lambda}$ gives
\[
 V_{\lambda,R}^{\min}=C_R^\infty(G)*v_{K,\lambda}.
\]
Indeed, if $v=d\pi(u)v_{K,\lambda}$, then
\[
 \pi(\phi)v
 =\pi(\phi)d\pi(u)v_{K,\lambda}
 =\pi(R_{\check u}\phi)v_{K,\lambda},
\]
and right differentiation does not enlarge supports.
Since $\Pc_\lambda$ is continuous and $G$-equivariant, it
commutes with convolution by a test function.
Using $\Pc_\lambda(v_{K,\lambda})=\varphi_\lambda$ gives
\eqref{eq:M-convolution-spherical}.
\end{proof}

\section{The explicit case \texorpdfstring{$G=SL(2,\R)$}{G=\SL(2,R)}}
\label{sec:sl2}

We now specialize the general construction to $\SL(2,\R)$.
The exact rank-one denominator makes the analytic and geometric
boundary functions coincide.
We then strengthen the comparison by identifying the support
space at the critical exponential weight, including arbitrary
nonsplit extensions.
This is possible because the exact denominator of the
rank-one intertwiner is particularly simple: it consists
of a single half-integer Gamma lattice.
The doubled polynomial used in the general proof is
therefore unnecessary, and the resulting bound matches
the one obtained for the geometric inclusion in
Proposition \ref{prop geometric inclusion}.

For $R>0$ we define the boundary function 

\begin{equation*}
  \Phi(R)
  :=\sqrt2\log\coth\!\left(\frac{R}{\sqrt8}\right).
\end{equation*}
For a Harish--Chandra module $V$, write
\[
 V_j=\{v\in V:k_\theta v=e^{ij\theta}v\},
 \qquad j\in\mathbb Z.
\]
Thus the length of this $K$-type is $|j|/\sqrt8$.
Choose a $K$-invariant Hilbert globalization norm $\|\cdot\|$ and set
\[
 h_R:=\tanh(R/\sqrt8),\qquad
 s_R^*:=\frac12\log(1/h_R)=\frac{\Phi(R)}{\sqrt8}.
\]
Define the Fr\'echet space
\begin{equation}\label{eq:sl2-critical-space}
 \mathcal E_R(V)
 :=
 \left\{
  (v_j)\in\prod_{j\in\mathbb Z}V_j:
  \sup_{j\in\mathbb Z}
  (1+|j|)^N e^{s_R^*|j|}\|v_j\|<\infty
  \quad\text{for every }N\geq0
 \right\}.
\end{equation}
The displayed seminorms define its topology.
Polynomial comparison of globalization norms shows that this
space and its topology do not depend on the chosen Hilbert norm.
Its elements are analytic vectors.

Our goal is to prove the following sharp Paley--Wiener theorem for $\SL(2,\R)$: 
\begin{theorem}\label{main theorem SL2}
Let $V$ be any Harish--Chandra module for $G=\SL(2,\R)$.
For every $R>0$ there is a topological equality
\begin{equation}\label{eq:sl2-endpoint}
 V_R^{\min}=\mathcal E_R(V).
\end{equation}
Consequently,
\begin{equation}\label{eq:sl2-sandwich}
 \bigcup_{r>\Phi(R)}V_r^\omega
 \ \hookrightarrow\
 V_R^{\min}
 \ \hookrightarrow\
 V_{\Phi(R)}^\omega
 =
 \bigcap_{0<r<\Phi(R)}V_r^\omega .
\end{equation}
If $V$ is infinite dimensional, both displayed inclusions are strict.
\end{theorem}

\begin{remark} Note that the boundary function is self-inverse:
\begin{equation*}
  \Phi(\Phi(R))=R,
\end{equation*}
and satisfies
\begin{equation*}
  \Phi(R)
  =2\sqrt2\,e^{-R/\sqrt2}+O\!\left(e^{-3R/\sqrt2}\right)
  \qquad(R\to\infty).
\end{equation*}
\end{remark}

As in Appendix~A.1 of \cite{GKKS}, it is convenient to use
the isomorphic group $\SU(1,1)$.
In \cite{GKKS}, we called the first inclusion in
\eqref{eq:sl2-sandwich} the \emph{analytic inclusion}
and the second the \emph{geometric inclusion}.
The geometric inclusion is the easier one.
Because there was a misprint at the end of its proof
in \cite{GKKS}, we first review that argument.

\subsection{Geometric inclusion}

Let $\gf=\su(1,1)$, and choose $\af=\R H$ and $\kf=\R U$, where
\begin{equation*}
  H:=\begin{pmatrix}0&1\\1&0\end{pmatrix}
  \qquad\hbox{and}\qquad
  U:=\begin{pmatrix}i&0\\0&-i\end{pmatrix}.
\end{equation*}

We parametrize elements of $A$ and $K$ by 
\[
  a_t:=\exp(tH)
  =\begin{pmatrix}\cosh t&\sinh t\\\sinh t&\cosh t\end{pmatrix}\in A,
  \qquad
  k_\theta:=\exp(\theta U)
  =\begin{pmatrix}e^{i\theta}&0\\0&e^{-i\theta}\end{pmatrix}\in K.
\]
The Killing form is $\kappa(X,Y)=4\operatorname{tr}(XY)$.  For the
Cartan--Killing norm we thus get
\begin{equation}\label{eq:sl2-norms}
  \norm H=\norm U=\sqrt8.
\end{equation}
Consequently,
\begin{equation*}
  A_R=\{a_t:\abs t\leq R/\sqrt8\},
  \qquad
  \mathfrak k_r=\{\theta U:\abs\theta<r/\sqrt8\}.
\end{equation*}
If $\alpha$ is the positive restricted root, then
\begin{equation}\label{eq:sl2-root-data}
  \alpha(H)=2,
  \qquad
  \alpha^\vee=H,
  \qquad
  \rho=\frac\alpha2,
  \qquad
  \norm\rho=\frac1{\sqrt8}.
\end{equation}

We use the bounded realization of $Z=G/K$ as the unit disc $\mathbb D\subset \C$ and recall from 
Appendix~A.1 of \cite{GKKS} that the crown domain for $Z=G/K=\mathbb D$ is naturally identified with 
$$
  \Xi=\mathbb D\times\mathbb D.
$$
Then $z_0\in Z\subset \Xi$ corresponds to the origin $(0,0)$ and thus
\begin{equation}\label{eq:sl2-crown-action}
  k_{i\theta}a_t\cdot z_0
  =\bigl(e^{2\theta}\tanh t,e^{-2\theta}\tanh t\bigr).
\end{equation}
Write $T_R=R/\sqrt8$.  The point in
\eqref{eq:sl2-crown-action} belongs to $\Xi$ for every
$\abs t\leq T_R$ precisely when
$
  e^{2\abs\theta}\tanh T_R<1$.
Thus
\begin{equation*}
  \abs\theta<\beta_R,
  \qquad
  \beta_R:=\frac12\log\coth T_R.
\end{equation*}

By \cite[Proposition~5.1]{GKKS}, we obtain the exact geometric sufficient
condition:   
\begin{equation*}
 r<\Phi(R)\ \ \ \text{implies} \ \ \   V_R^{\min}\hookrightarrow V_r^\omega,
\end{equation*}
which yields the upper inclusion in
\eqref{eq:sl2-sandwich} in the cases covered by that reduction.
The geometric endpoint lemma below proves the required inclusion
directly for arbitrary finite-length modules, without using a
reduction to irreducibles.

\subsection{Analytic inclusion}

Here $K\simeq \SO(2)$ and $M=\{\pm I\}$.  The $M$-spherical $K$-types are
\begin{equation*}
  \tau_n(k_\theta)=e^{2in\theta},
  \qquad n\in\mathbb Z.
\end{equation*}
Let $N=\abs n$ and recall from \eqref{eq:sl2-norms} that
\begin{equation}\label{eq:tau-norm}
  \abs{\tau_n}=\frac{2N}{\sqrt8}=\frac{N}{\sqrt2}.
\end{equation}
Parametrize $\lambda$ as 
\begin{equation}\label{eq:sl2-spectral}
  \lambda=u\rho,
  \qquad u\in\C.
\end{equation}
The Kostant condition is $\mathrm{Re}\,(iu_0)\geq0$.  Remark~6.2 of \cite{GKKS}
gives the normalized Kostant polynomial
\begin{equation*}
  Q_N(u)
  :=\prod_{j=1}^N\left(1+\frac{iu}{2j-1}\right)
  =\Gamma_{\frac12,N+\frac12}\!\left(\frac{iu}{2}\right),
\end{equation*}
with $Q_0\equiv1$, and the normalized intertwiner
\begin{equation*}
  J_N(u)=\frac{Q_N(-u)}{Q_N(u)}.
\end{equation*}
As usual, we extend this identity of meromorphic functions to the removable singularities. 
Thus
\begin{equation}\label{eq:sl2-unitary}
  \abs{J_N(x)}=1\quad(x\in\R),
  \qquad
  J_N(u)J_N(-u)=1,
\end{equation}
and the poles are
\begin{equation}\label{eq:sl2-poles}
  u=i(2j-1),
  \qquad 1\leq j\leq N.
\end{equation}


Fix $s>0$ and a Kostant parameter $u_0$.  Define the specialized multiplier
\begin{equation*}
  \mathcal H_{N,s,u_0}(u)
  :=H_{\frac12,N,2s,\,u_0/2}\!\left(\frac u2\right),
\end{equation*}
with $\mathcal H_{0,s,u_0}\equiv1$.  The interval parameter is $2s$ before
the substitution $u\mapsto u/2$, so the final type in $u$ is $s$. 

We note the following properties of the multiplier:
\begin{proposition}\label{prop:sl2-multiplier}
For every $N\in\N_0$,
\begin{align*}
  \mathcal H_{N,s,u_0}(u_0)&=1,\\
  \mathcal H_{N,s,u_0}\bigl(i(2j-1)\bigr)&=0
  \qquad(1\leq j\leq N).
\end{align*}
The quotient
\begin{equation}\label{eq:sl2-H-quotient}
  \frac{\mathcal H_{N,s,u_0}(u)}{Q_N(u)}
\end{equation}
is the Fourier--Laplace transform of a compactly supported distribution in
$[-s,s]$.  If $N\geq1$, this distribution is represented by an
$L^1$-function; if $N=0$, the quotient is $1$ and the distribution is
$\delta_0$.  Moreover,
\begin{equation}\label{eq:sl2-H-real}
  \sup_{x\in\R}\abs{\mathcal H_{N,s,u_0}(x)}
  \leq C_{s,u_0}(1+N)^{1/2}
  e^{N\log\coth s}.
\end{equation}
\end{proposition}

\begin{proof}
For $N=0$ we have $Q_0\equiv\mathcal H_{0,s,u_0}\equiv1$, so the quotient
is the transform of $\delta_0$, the zero condition is empty, and the
estimate follows after enlarging $C_{s,u_0}$ if necessary.

Assume $N\geq1$.  The zeros of $H_{1/2,N,2s,u_0/2}$ occur at
$\zeta=i(j+1/2)$ for $0\leq j<N$.  Under $u=2\zeta$, these are exactly
\eqref{eq:sl2-poles}.  Theorem \ref{thm:coupled-kernel} gives a quotient
kernel supported in $[-2s,2s]$ in the $\zeta$-variable.  Substituting
$\zeta=u/2$ rescales the support to $[-s,s]$.  Finally,
Proposition \ref{prop:H-properties}, with $a=1/2$ and $t=2s$, gives the
factor $(1+N)^{1/2}$ and
$ \varkappa(2s)=\log\coth s$.
\end{proof}

\begin{corollary}\label{cor:sl2-entire}
The functions $\mathcal H_{N,s,u_0}(u)$ and $\mathcal H_{N,s,u_0}(u)J_N(u)$ 
are entire of exponential type at most $s$, and
\begin{equation}\label{eq:sl2-entire-bound}
\abs{\mathcal H_{N,s,u_0}(u)}
   +\abs{\mathcal H_{N,s,u_0}(u)J_N(u)}
  \leq C_{s,u_0}(1+N)^{1/2}
  e^{N\log\coth s}e^{s\abs{\mathrm{Im}\, u}}.
\end{equation}
\end{corollary}

\begin{proof}
The quotient in \eqref{eq:sl2-H-quotient} is entire of type at most $s$,
and
\[
  \mathcal H_{N,s,u_0}(u)J_N(u)
  =\frac{\mathcal H_{N,s,u_0}(u)}{Q_N(u)}Q_N(-u).
\]
Multiplication by $Q_N(-u)$ does not change exponential type.  On the real
axis, use \eqref{eq:sl2-unitary} and \eqref{eq:sl2-H-real}; then apply
Lemma \ref{lem:bernstein}.  The argument for $\mathcal H$ itself is the
same.
\end{proof}


The Weyl group is $W=\{1,w\}$ with $w(u)=-u$.  Define
\begin{equation*}
  p_{u_0}(u):=
  \begin{cases}
    \dfrac{u+u_0}{2u_0},&u_0\neq0,\\[6pt]
    \dfrac12,&u_0=0.
  \end{cases}
\end{equation*}
Define
\begin{equation}\label{eq:sl2-F}
  F_{n,s,u_0}(u)
  :=\mathcal H_{N,s,u_0}(u)p_{u_0}(u) +\mathcal H_{N,s,u_0}(-u)p_{u_0}(-u)J_N(-u),
  \qquad N=\abs n.
\end{equation}
We now show that this is a Paley--Wiener function.
\begin{proposition}
\label{prop:sl2-F}
For every $n\in\mathbb Z$, the function $F_{n,s,u_0}$ is entire,
\begin{align}
  F_{n,s,u_0}(u_0)&=1,\label{eq:sl2-F-normalization}\\
  F_{n,s,u_0}(-u)&=J_N(u)F_{n,s,u_0}(u), \notag
\end{align}
and
\begin{equation}\label{eq:sl2-F-growth}
  \abs{F_{n,s,u_0}(u)}
  \leq C_{s,u_0}(1+N)^{1/2}(1+\abs u)
  e^{N\log\coth s}e^{s\abs{\mathrm{Im}\, u}}.
\end{equation}
\end{proposition}

\begin{proof}
Entirety follows from Corollary \ref{cor:sl2-entire}.  If $u_0\neq0$, the
second summand in \eqref{eq:sl2-F} vanishes at $u_0$ and the first equals
one.  If $u_0=0$, each summand equals $1/2$.  This proves
\eqref{eq:sl2-F-normalization}.  The covariance identity follows meromorphically from
$J_N(u)J_N(-u)=1$ and then extends across the removable singularities.
Finally,
\[
  \abs{p_{u_0}(u)}+\abs{p_{u_0}(-u)}
  \leq C_{u_0}(1+\abs u),
\]
and \eqref{eq:sl2-F-growth} follows from
\eqref{eq:sl2-entire-bound}.
\end{proof}

The two exponential factors translate directly into the conventions of
\cite[Proposition~7.2]{GKKS}.  By \eqref{eq:tau-norm},
\begin{equation}\label{eq:sl2-K-cost}
  N\log\coth s
  =\sqrt2 \abs{\tau_n}\log\coth s.
\end{equation}
By \eqref{eq:sl2-root-data} and \eqref{eq:sl2-spectral},
\begin{equation}\label{eq:sl2-PW-cost}
  s\abs{\mathrm{Im}\, u}
  =\sqrt8\,s\norm{\mathrm{Im}\,(u\rho)}.
\end{equation}
Thus the $K$-type coefficient and support radius associated with $s$ are
\begin{equation*}
  \delta(s)=\sqrt2\log\coth s,
  \qquad
  R_{\mathrm{PW}}(s)=\sqrt8\,s.
\end{equation*}
We obtain the following analytic inclusion.
\begin{proposition}
\label{prop:sl2-analytic-s}
If
\begin{equation}\label{eq:sl2-aux-condition}
  \sqrt2\log\coth s<r,
\end{equation}
then, for every $\varepsilon>0$,
\begin{equation*}
  V_{u_0\rho}^\omega(r)
  \hookrightarrow
  C_{\sqrt8s+\varepsilon}^\infty(G)*v_{K,u_0\rho}.
\end{equation*}
\end{proposition}

\begin{proof}
Choose $r'$ strictly between the left-hand side of
\eqref{eq:sl2-aux-condition} and $r$.  Proposition \ref{prop:sl2-F},
combined with \eqref{eq:sl2-K-cost}-\eqref{eq:sl2-PW-cost}, verifies the
three conditions of \cite[Proposition~7.2]{GKKS} with
\[
  j=1,
  \qquad
  \ell=1,
  \qquad
  R_{\mathrm{PW}}=\sqrt8\,s.
\]
Indeed, $(1+N)^{1/2}\leq C(1+\abs{\tau_n})$, and
$e^{\delta(s)\abs{\tau_n}}\leq e^{r'\abs{\tau_n}}$.  The factor
$1+\abs u$ gives $\ell=1$.
\end{proof}

Once $\varepsilon$ is eliminated, we obtain the same function $
  \Phi(R)=\sqrt2\log\coth\!\left(\frac{R}{\sqrt8}\right)
$ as for the geometric inclusion.
The following proposition completes the strict analytic comparison
for fine modules. The full endpoint theorem is proved in
Subsection \ref{subsec:sl2-endpoint-proof}. 
\begin{proposition}
\label{thm:sl2-analytic}
For every fine Harish--Chandra module $V$ of $\SL(2,\R)$,
\begin{equation*}
  r>\Phi(R)
  \quad\Rightarrow\quad
  V_r^\omega\hookrightarrow V_R^{\min}.
\end{equation*}
\end{proposition}

\begin{proof}
First consider a spherical principal series with Kostant parameter
$u_0\rho$.  Since $s\mapsto\sqrt2\log\coth s$ is continuous and strictly
decreasing, $r>\Phi(R)$ allows a choice of $s<R/\sqrt8$ such that
\[
  \sqrt2\log\coth s<r.
\]
Choose $\varepsilon>0$ with $\sqrt8s+\varepsilon<R$ and apply
Proposition \ref{prop:sl2-analytic-s}.  The spherical vector is cyclic, so
\[
  C_{\sqrt8s+\varepsilon}^\infty(G)*v_{K,u_0\rho}
  =\bigl(V_{u_0\rho}\bigr)^{\min}_{\sqrt8s+\varepsilon}.
\]
Monotonicity of the minimal filtration then gives
\[
  \bigl(V_{u_0\rho}\bigr)^{\min}_{\sqrt8s+\varepsilon}
  \hookrightarrow
  \bigl(V_{u_0\rho}\bigr)^{\min}_R.
\]
For a fine module, use its presentation from
Definition \ref{def:fine-module}.
Finite-dimensional tensoring, finite direct sums, and passage
to a quotient preserve the strict radius condition, exactly
as in the proof of Theorem \ref{thm: sharp PW}.
This proves the assertion. 
\end{proof}

\subsection{The critical exponential weight and arbitrary extensions}
\label{subsec:sl2-endpoint-proof}

We now prove the stronger endpoint estimate \eqref{eq:sl2-endpoint}.
All constants in this subsection may depend on the fixed radius $R$.
In particular, the argument does not assert uniform all-radius
constants at the exact rank-one rate.

\begin{lemma}
\label{lem:sl2-geometric-endpoint}
Let $V$ be any Harish--Chandra module of $\SL(2,\R)$.
For every $R>0$,
\[
 V_R^{\min}\subset\mathcal E_R(V)
\]
continuously, where $V_R^{\min}$ has its quotient topology.
\end{lemma}

\begin{proof}
Use the full Casselman embedding theorem to embed $V$ into
a principal series induced from a finite-dimensional module $U$
of a minimal parabolic; see \cite[Theorem~4.4]{BK}.
The inducing $A$-action is allowed to have Jordan blocks.
The infinitesimal $N$-action is nilpotent, since it raises
generalized $A$-weights in the finite-dimensional space $U$.
Use the compact-picture Hilbert norm and restrict it to $V$.

Put $T=R/\sqrt8$ and $s^*=s_R^*$.
For a fixed $K$-finite section $w$, we first claim
\begin{equation}\label{eq:sl2-endpoint-translate}
 \|\mathsf P_j\pi(g)w\|
 \leq C_{w,R}(1+|j|)^{M_{w,R}}e^{-s^*|j|}
 \qquad(g\in B_R).
\end{equation}
The compact factors in the Cartan decomposition only rotate $w$
in a fixed finite-dimensional space or shift the compact variable.
It therefore suffices to consider
$a_t=\operatorname{diag}(e^t,e^{-t})$, $|t|\leq T$.

For the complex Iwasawa decomposition of $a_t^{\pm1}k_\theta$,
write $(x,y)^t,(x',y')^t$ for its columns and set $D=x^2+y^2$.
The compact factor is determined by $(x,y)^t/\sqrt D$,
the diagonal coordinate is $\sqrt D$, and the unipotent
coordinate is $(xx'+yy')/D$.
Up to the sign of $t$,
\[
 D=\cosh^2t
   (1+\tanh t\,e^{2i\theta})
   (1+\tanh t\,e^{-2i\theta}).
\]
Since $\tanh T=e^{-2s^*}$, on
$|\operatorname{Im}\theta|\leq s^*-\delta$ each of the last
two factors has modulus at least $1-e^{-2\delta}$ and positive
real part. Here $0<\delta<\min(1,s^*)$.
Consequently $D^{-1}=O_R(\delta^{-2})$.
The logarithm continued from the real axis has bounded imaginary
part and real part $O_R(1+|\log\delta|)$.

The section $w$ is a finite Laurent polynomial in the compact
variable. The inducing diagonal action is a matrix exponential
in $\log\sqrt D$, including its Jordan terms, and the unipotent
action is polynomial. Thus its continuation is bounded by
$C_{w,R}\delta^{-M}$ on the smaller strip, uniformly in $g\in B_R$.
Contour shifting in the compact Fourier integral and the choice
$\delta=(1+|j|)^{-1}$ for large $|j|$ prove
\eqref{eq:sl2-endpoint-translate}; finitely many remaining weights
are absorbed into the constant.

Now let $f\in C_R^\infty(G)$.
Left compact differentiation of $f$, followed by integration by
parts, multiplies the weight-$j$ component of $\pi(f)w$ by
$(ij)^k$, up to the harmless sign convention.
Applying \eqref{eq:sl2-endpoint-translate} to these derivatives
for arbitrarily large $k$ gives
\[
 \sup_j(1+|j|)^N e^{s^*|j|}
       \|\mathsf P_j\pi(f)w\|<\infty
 \qquad(N\geq0).
\]
Each such seminorm is bounded by finitely many test-function
seminorms of $f$. Using finitely many $K$-finite generators of
$V$ proves the assertion and its continuity.
\end{proof}

\begin{lemma}
\label{lem:sl2-spherical-endpoint}
For a spherical principal series $V_{u_0\rho}$ with Kostant
parameter,
\[
 \mathcal E_R(V_{u_0\rho})
 \subset C_R^\infty(G)*v_{K,u_0\rho}.
\]
\end{lemma}

\begin{proof}
Put $\beta=(1+iu_0)/2$, so $\operatorname{Re}\beta\geq1/2$,
and write $h=h_R$.
In the disk model the translate of the spherical vector is the
$\beta$-th power of the Poisson kernel.
After removal of the angular phase, its Fourier coefficient of
order $m\geq0$ is
\[
 A_m(s)
 =
 (1-s^2)^\beta s^m\frac{(\beta)_m}{m!}
 \sum_{\ell\geq0}
 \frac{(m+\beta)_\ell(\beta)_\ell}
      {(m+1)_\ell\,\ell!}\,s^{2\ell},
 \qquad 0\leq s\leq h.
\]
The coefficient computation in Appendix \ref{app:one-variable}
gives, uniformly on this whole interval,
\begin{equation}\label{eq:sl2-uniform-radial-asymptotic}
 A_m(s)
 =
 s^m m^{\beta-1}
 \left(\frac1{\Gamma(\beta)}+o(1)\right)
 \qquad(m\to\infty).
\end{equation}
At $s=0$, interpret the quotient by $s^m$ continuously.
For completeness, the uniformity follows because the ratios
of rising factorials have a fixed polynomial majorant in
$\ell$, uniformly in $m$, and $h^{2\ell}$ is summable against
every polynomial. Dominated convergence is therefore uniform
for $0\leq s\leq h$.

Choose a fixed nonnegative smooth bump supported in $(1/2,1)$.
Rescale it in $(m+2)(1-s/h)$ and normalize the resulting
$\chi_m$ to have integral one for the invariant radial measure
$d\nu(s)$.
For large $m$, its support lies in an annulus approaching $s=h$,
on which $s^m\geq c h^m$.
Every fixed derivative of $\chi_m$ grows at most polynomially
in $m$. Equation~\eqref{eq:sl2-uniform-radial-asymptotic} gives
\[
 J_m:=\int A_m(s)\chi_m(s)\,d\nu(s),
 \qquad
 |J_m|\geq c_{\beta,R}m^{\operatorname{Re}\beta-1}h^m
\]
for all sufficiently large $m$: the leading complex phase is
constant across the annulus, and the relative error is uniform.
For each of the finitely many remaining indices, choose a
normalized bump in an interval where $A_m$ is nonzero and
varies by less than half its value at the midpoint.
Such an interval exists because $(\beta)_m\neq0$.

A vector in $\mathcal E_R(V_{u_0\rho})$ has compact coefficients
$c_n=h^{|n|}b_n$, with $(b_n)$ rapidly decreasing.
Choose the angular signs in accordance with the compact-picture
Fourier convention. The corresponding series of test functions
on the disk has radial coefficients
\[
 \frac{c_n}{J_{|n|}}\chi_{|n|}(s).
\]
These coefficients, and every fixed radial or angular derivative,
are rapidly decreasing in $|n|$ after the polynomial derivative
losses have been included.
The series consequently defines a smooth function supported
in $s\leq h$, flat at the outer boundary.
It vanishes near the disk center, apart from finitely many
bumps which can also be chosen away from the center.
Its Poisson-kernel moments are exactly the prescribed $c_n$.
Lifting to a right $K$-invariant function on $G$ proves the form as a  convolution.
\end{proof}

\begin{proof}[Proof of Theorem \ref{main theorem SL2}]
We first pass synthesis from spherical principal series to
irreducible modules. If $F$ is finite dimensional, its finitely
many compact weights give
\[
 \mathcal E_R(V\otimes F)=\mathcal E_R(V)\otimes F.
\]
Moreover,
\[
 (V\otimes F)_R^{\min}=V_R^{\min}\otimes F.
\]
Indeed, in a basis of $F$, multiplication of test functions by
matrix entries of the representation of $G$ on $F$ gives one
inclusion; multiplication by entries of its inverse gives the
other. Neither operation changes support.

For a quotient $V\to W$, take a Hilbert globalization of $V$
and its quotient by the closure of the kernel.
Orthogonal lifts in each compact weight preserve the quotient
norm, so
\[
 \mathcal E_R(V)\longrightarrow\mathcal E_R(W)
\]
is onto. Polynomial comparison allows replacement of the
resulting quotient norm by any chosen globalization norm on $W$.
The spherical quotient presentation of an irreducible module
in \cite[Lemmas~4.3--4.4]{GKKS}, together with
Lemma \ref{lem:sl2-spherical-endpoint}, therefore proves
$\mathcal E_R(W)\subset W_R^{\min}$ for irreducible $W$.

We now use induction on length.
Consider an exact sequence
\[
 0\longrightarrow U_1\longrightarrow V
 \xrightarrow{q}W\longrightarrow0
\]
with $W$ irreducible, and let $x\in\mathcal E_R(V)$.
The image $q(x)$ belongs to $\mathcal E_R(W)=W_R^{\min}$.
Express it as a finite sum
\[
 q(x)=\sum_{\ell=1}^k\pi_W(f_\ell)w_\ell,
 \qquad f_\ell\in C_R^\infty(G),\quad w_\ell\in W.
\]
Lift the finitely many $K$-finite seeds $w_\ell$ to $V$ and
form the corresponding $y\in V_R^{\min}$.
Lemma \ref{lem:sl2-geometric-endpoint} gives
$y\in\mathcal E_R(V)$.
Thus $x-y$ belongs to $\mathcal E_R(U_1)$, using the restricted
Hilbert globalization norm and the exactness of the canonical
globalizations.
By induction it belongs to $(U_1)_R^{\min}$.
This proves $\mathcal E_R(V)\subset V_R^{\min}$.
The reverse inclusion is
Lemma \ref{lem:sl2-geometric-endpoint}.

For the topology, choose finitely many $\mathcal U(\gf_\C)$-generators $v_1,\ldots,v_m$ of $V$. With $R(X)f(g)=\frac{d}{dt}|_{t=0}f(g\exp(tX))$, right invariance of Haar measure gives
\[
\pi(f)d\pi(X)v=-\pi(R(X)f)v.
\]
Iteration preserves support, hence
\[
 C_R^\infty(G)*V=\sum_{i=1}^m C_R^\infty(G)*v_i.
\]
The convolution map from the finite direct sum of
$C_R^\infty(G)$ onto $\mathcal E_R(V)$ is continuous by the
geometric endpoint lemma. Its kernel is closed, for example
by continuity into $V^\infty$.
The induced continuous bijection from its Fr\'echet quotient
to $\mathcal E_R(V)$ is a topological isomorphism by the
open mapping theorem.

The inclusions in \eqref{eq:sl2-sandwich} follow directly from
the coefficient descriptions. If $V$ is infinite dimensional,
admissibility supplies occupied weights $j_k$ with
$|j_k|\to\infty$. Choose unit vectors in these weight spaces.
The coefficients
\[
 e^{-s_R^*|j_k|-\sqrt{|j_k|}}
 \quad\text{and}\quad
 e^{-s_R^*|j_k|}
\]
respectively witness strictness of the first and second
inclusions, with all other coefficients set equal to zero.
\end{proof}

\begin{remark}[Real hyperbolic spaces]
\label{rem:SO1n-endpoint}
 The geometric boundary function has a real-hyperbolic counterpart. Let
\[
 G=\SO_e(1,n),\qquad K=\SO(n),\qquad n\geq2,
 \qquad c_n=\sqrt{2(n-1)}.
\]
Use the Cartan--Killing normalization of this article and put
\[
 h_{n,R}=\tanh\!\left(\frac{R}{2c_n}\right),\qquad
 \Phi_n(R)=c_n\log\coth\!\left(\frac{R}{2c_n}\right).
\]
For a Harish--Chandra module $V$, define
\[
 \mathcal E_{n,R}(V)
 =
 \left\{
  (v_\tau)\in\prod_{\tau\in\widehat K}V[\tau]:
  \sup_{\tau\in\widehat K}
  (1+|\tau|)^N e^{\Phi_n(R)|\tau|}\|v_\tau\|<\infty
  \text{ for every }N\geq0
 \right\},
\]
using any $K$-invariant Hilbert globalization norm.
The natural candidate for the endpoint equality is
\[
 V_R^{\min}=\mathcal E_{n,R}(V)
\]
with equality of the natural Fr\'echet topologies. This would give
\[
 \bigcup_{r>\Phi_n(R)}V_r^\omega
 \ \hookrightarrow\
 V_R^{\min}
 \ \hookrightarrow\
 V_{\Phi_n(R)}^\omega.
\]
Both inclusions would then be strict for infinite-dimensional $V$, by the same coefficient argument as above.

We record the geometric normalization.
In the notation of \cite[Proposition~A.2]{GKKS}, write
$T_\beta=\operatorname{diag}(0,\beta_1U,\ldots,\beta_\ell U)$,
with the harmless extra zero block when needed.
Then
\[
 \|T_\beta\|^2=c_n^2\sum_{j=1}^{\ell}\beta_j^2,
 \qquad
 |\sinh\beta_1|<\frac1{\sinh(R/c_n)}
\]
is the exact chamber condition for the imaginary compact
translate of $B_Rz_0$ to remain in the crown.
The identity
\[
 \operatorname{arsinh}\!\left(\frac1{\sinh t}\right)
 =\log\coth(t/2)
\]
therefore gives the critical Euclidean tube radius
$\Phi_n(R)$.
Thus the radius in the stated comparison agrees with the
geometric boundary computed in \cite[Proposition~A.2]{GKKS}.
The additional endpoint argument needed to establish this equality is not pursued here.

For $n=2$, the covering
$\SL(2,\R)\to\SO_e(1,2)$ preserves the Lie-algebra Killing form,
and
\[
 \Phi_2(R)
 =\sqrt2\log\coth(R/\sqrt8)
 =\Phi(R).
\]
Thus the normalization agrees exactly with the preceding
section. For every $n\geq2$,
\[
 \Phi_n(\Phi_n(R))=R,\qquad
 \Phi_n(R)\sim2c_n e^{-R/c_n}\quad(R\to\infty).
\]
\end{remark}

\appendix

\section{A compactly supported one-variable multiplier}
\label{app:one-variable}

From a technical point of view, this appendix constitutes the core of the article.  Its purpose is to construct a tailored one-variable kernel used
in the rank-one multiplier argument. More precisely, for parameters 
\[
  a\in\left\{\frac12,1\right\},\qquad
  M\in \N,\qquad t>0,
\]
and a normalization point \(\zeta_0\in \C\) satisfying
\(\mathrm{Re}(i\zeta_0)\geq0\), we shall construct a function
\[
  k_{a,M,t,\zeta_0}\in L^1(\R),
  \qquad
  \supp k_{a,M,t,\zeta_0}\subset[-t,t],
\]
whose Fourier--Laplace transform is a quotient
\[
  \frac{H_{a,M,t,\zeta_0}(\zeta)}
       {\Gamma_{a,a+M}(i\zeta)},
\]
where \(\Gamma_{a,a+M}\) is the pole polynomial defined in \eqref{def: pole polynomial} and 
\(H=H_{a,M,t,\zeta_0}\) is an
entire numerator, normalized by \(H(\zeta_0)=1\), whose zeros cancel the
zeros of \(\zeta\mapsto \Gamma_{a,a+M}(i\zeta)\). 
The estimates below distinguish the two pole lattices.
For $a=1$, we obtain the uniform bound
\[
  \norm{k_{1,M,t,\zeta_0}}_{L^1}
  \leq c\,e^{(M+\ell)\varkappa(t)}
  \qquad(M\in\N,\ t>0),
\]
where $c>0$ and $\ell\geq0$ depend only on $\zeta_0$.
Here $\varkappa(t)=\log\coth(t/2)$ satisfies
$\varkappa(t)\sim2e^{-t}$ as $t\to\infty$.
For $a=\frac12$, the estimate is uniform in $M$ for
each fixed $t$, but its constant may depend on $t$.
This fixed-radius estimate suffices for the sharp
Paley--Wiener inclusion in Section \ref{sec:sl2};
it does not assert an all-radius lower bound with
uniform constants at the exact rank-one rate.

Our construction has two ingredients:
a compactly supported measure producing \(H\), and a beta density
producing \(1/\Gamma_{a,a+M}\).  Their convolution initially has one-sided
support, but the prescribed zeros of \(H\) cancel its entire right-hand
tail.  The precise statement is Theorem \ref{thm:coupled-kernel} below.

\subsection{Construction of the numerator function $H$}

Let $a,t>0$ and let $\zeta_0\in\C$ satisfy
\begin{equation*}
  \mathrm{Re}\,(i\zeta_0)\geq0.
\end{equation*}
For $\theta\in\R$ set 
\begin{equation*}
  v_t(\theta):=\cosh t+\sinh t\cos\theta,
  \qquad
  \eta_t:=\tanh\frac t2,
  \qquad
  \varkappa(t):=\log\coth\frac t2.
\end{equation*}
Then
\begin{equation}\label{eq:v-range}
  e^{-t}\leq v_t(\theta)\leq e^t,
  \qquad
  \log v_t(\theta)\in[-t,t].
\end{equation}
For $n\geq1$, define an entire function on $\C$ by 
\begin{equation}\label{eq:an-def}
  \phi_{a,n,t}(\zeta)
  :=\frac1\pi\int_0^\pi
  v_t(\theta)^{-a-i\zeta}\cos(n\theta)\dd\theta \qquad (\zeta\in \C).
\end{equation}

\begin{remark}
The definition in \eqref{eq:an-def} is modeled on the compact
picture of the spherical principal series of $G=\SL(2,\R)$.
We use the parameter convention of Section~3:
\[
  V_\lambda^\infty
  =
  \{f\in C^\infty(G):
    f(gman)=a^{-i\lambda-\rho}f(g)\},
\]
with $G$ acting by left translation.

Let $K=\SO(2)$, $M=\{\pm I\}$, and
\[
  H_0=\begin{pmatrix}1&0\\0&-1\end{pmatrix}\in \af,
  \qquad
  a_t=\exp\!\left(\frac t2H_0\right)
      =\begin{pmatrix}e^{t/2}&0\\0&e^{-t/2}\end{pmatrix}\in A.
\]
Thus $\rho(H_0)=1$.
Writing $k_\varphi\in K$ for rotation through the angle
$\varphi$, we use $\theta=2\varphi$ as the angular coordinate
on $K/M$ and set
\[
  e_n(k_\varphi M)=e^{2in\varphi}=e^{in\theta}
  \qquad(n\in\mathbb Z).
\]
In particular, $e_0=v_{K,\lambda}$ is the spherical vector
in the compact picture.

For $\beta=a+i\zeta$, define
\[
  \lambda_\beta:=-i(2\beta-1)\rho
  =\bigl(2\zeta-i(2a-1)\bigr)\rho.
\]
Then
\[
  \frac{(i\lambda_\beta+\rho)(H_0)}{2}=\beta.
\]
The compact-picture action therefore gives the exact identity
\[
  \bigl(\pi_{\lambda_\beta}(a_t^{-1})e_0\bigr)(k_\varphi M)
  =
  \bigl(e^t\cos^2\varphi+e^{-t}\sin^2\varphi\bigr)^{-\beta}
  =
  v_t(\theta)^{-\beta}.
\]

Using the bilinear pairing
$V_{\lambda_\beta}^\infty\times
 V_{-\lambda_\beta}^\infty\to\C$
from Section~3, normalized by Haar probability measure on $K$,
we obtain
\begin{align*}
  \bigl\langle
    \pi_{\lambda_\beta}(a_t^{-1})e_0,e_{-n}
  \bigr\rangle
  &=
  \frac1{2\pi}\int_0^{2\pi}
    v_t(\theta)^{-\beta}e^{-in\theta}\,\dd\theta\\
  &=
  \frac1\pi\int_0^\pi
    v_t(\theta)^{-\beta}\cos(n\theta)\,\dd\theta\\
  &=\phi_{a,n,t}(\zeta).
\end{align*}
Here $e_{-n}$ is regarded as a vector in
$V_{-\lambda_\beta}$.
The second equality follows from the symmetry
$v_t(2\pi-\theta)=v_t(\theta)$.
Thus, in the matrix-coefficient notation of Section~3,
\[
  \phi_{a,n,t}(\zeta)
  =
  m_{e_0,e_{-n}}(a_t^{-1}),
\]
where the representation is $\pi_{\lambda_\beta}$.

For $a=\frac12$, the parameter is $\lambda_\beta=2\zeta\rho$;
in particular, real $\zeta$ corresponds to the unitary
principal series.
For $a=1$, the parameter is
$\lambda_\beta=(2\zeta-i)\rho$.
We retain both values of $a$ because they correspond to
the half-integer and integer pole lattices used below.
\end{remark}

\begin{lemma}
\label{lem:coefficient}
Let $\beta=a+i\zeta_0$.
\begin{enumerate}[label=(\roman*),ref=(\roman*)]
\item\label{part:lem:coefficient:1} For fixed $t>0$ one has 
the asymptotics 

\begin{equation}
  \phi_{a,n,t}(\zeta_0)
  =\frac{1}{\Gamma(\beta)}
   (-\eta_t)^n n^{\beta-1}\bigl(1+o(1)\bigr)
  \qquad(n\to\infty).
\end{equation}
\item\label{part:lem:coefficient:2} 
For \(a=\frac12\), there is a constant
\(c_{\frac12,\zeta_0}>0\), independent of \(t\), such that, for every
\(t>0\), there is an integer
\(\ell_{\frac12,\zeta_0}(t)\geq1\) satisfying the lower bound
\begin{equation}
  \abs{\phi_{\frac12,n,t}(\zeta_0)}
  \geq c_{\frac12,\zeta_0}\eta_t^n(1+n)^{-1/2}
  \qquad
  \bigl(n\geq\ell_{\frac12,\zeta_0}(t)\bigr).
\end{equation}
One may take
\begin{equation}
  c_{\frac12,\zeta_0}
  :=\frac{1}{2\abs{\Gamma(\frac12+i\zeta_0)}}.
\end{equation}
\end{enumerate}
\end{lemma}

\begin{proof}
The elementary factorization
\begin{equation*}
  v_t(\theta)
  =A_t(1+\eta_t e^{i\theta})(1+\eta_t e^{-i\theta}),
  \qquad A_t:=\cosh^2\tfrac t2,
\end{equation*}
has $A_t(1-\eta_t^2)=1$.  Expanding both factors by the binomial series and
extracting the $n$th cosine coefficient gives
\begin{equation}\label{eq:coefficient-series}
\begin{split}
  \phi_{a,n,t}(\zeta_0)
  ={}&A_t^{-\beta}(-\eta_t)^n\frac{(\beta)_n}{n!}S_n,\\
  S_n:={}&\sum_{j=0}^\infty
  \frac{(\beta+n)_j(\beta)_j}{(n+1)_j\,j!}\eta_t^{2j}.
\end{split}
\end{equation}
For each fixed $j$, note that
$(\beta+n)_j/(n+1)_j\to1$.  Also, for fixed $\beta$ there is a
constant $C_\beta>0$ with
\[
  \abs{\frac{(\beta)_j}{j!}}
  \leq C_\beta(1+j)^{\mathrm{Re}\,\beta-1}
  \qquad(j\geq0)
\]
and
\[
  \abs{\frac{(\beta+n)_j}{(n+1)_j}}
  \leq C_\beta(1+j)^{\abs{\beta-1}}
  \qquad(j\geq0,\ n\geq1).
\]
These estimates follow directly from the standard estimates for ratios of gamma functions on a
fixed right half-plane.  Since $0<\eta_t<1$, they give a summable
majorant for the series in \eqref{eq:coefficient-series}, and dominated
convergence yields
\[
  S_n\rightarrow
  \sum_{j=0}^\infty\frac{(\beta)_j}{j!}\eta_t^{2j}
  =(1-\eta_t^2)^{-\beta}.
\]
Combined with $A_t(1-\eta_t^2)=1$ and
\[
  \frac{(\beta)_n}{n!}
  =\frac{n^{\beta-1}}{\Gamma(\beta)}(1+o(1)),
\]
this proves Lemma \ref{lem:coefficient}\ref*{part:lem:coefficient:1}.  As
\(\mathrm{Re}\,\beta>0\), the number \(\Gamma(\beta)\) is finite and
nonzero.

Now let \(a=\frac12\).  For each fixed \(t>0\), choose
\(\ell_{\frac12,\zeta_0}(t)\) so large that the absolute value of the
relative error in Lemma \ref{lem:coefficient}\ref*{part:lem:coefficient:1} is at most \(1/2\)
whenever \(n\geq\ell_{\frac12,\zeta_0}(t)\).  Since
\(\mathrm{Re}\,\beta\geq\frac12\),
\[
  n^{\mathrm{Re}\,\beta-1}
  \geq (1+n)^{-1/2}
  \qquad(n\geq1).
\]
The choice in Lemma \ref{lem:coefficient}\ref*{part:lem:coefficient:2} gives
Lemma \ref{lem:coefficient}\ref*{part:lem:coefficient:2}.  The constant
\(c_{\frac12,\zeta_0}\) is independent of \(t\), whereas the threshold
obtained by this argument may depend on \(t\).
\end{proof}

The case \(a=1\) admits the following stronger, uniform estimate.  It is
the point at which the integer lattice differs essentially from the
half-integer lattice.

\begin{lemma}[Uniform integer-lattice estimate]
\label{lem:uniform-a-one}
Let \(\zeta_0\in\C\) satisfy
\(\mathrm{Re}(i\zeta_0)\geq0\).  There are constants
\[
  c_{\zeta_0}>0,
  \qquad
  \ell_{\zeta_0}\in\N_0,
\]
both independent of \(t\), such that
\begin{equation}\label{eq:coefficient-lower-one}
  \abs{\phi_{1,n,t}(\zeta_0)}
  \geq c_{\zeta_0}\eta_t^n
  \qquad
  (t>0,\ n\geq\ell_{\zeta_0}).
\end{equation}
\end{lemma}
\begin{remark} For \(\zeta_0=0\), one may take $c_0=1$ and  $\ell_0=0$,
because $\phi_{1,n,t}(0)=(-\eta_t)^n$.
\end{remark}

\begin{proof}
Put
\[
  q:=i\zeta_0,\qquad
  \alpha:=\mathrm{Re}\,q\geq0,\qquad
  x:=\sinh^2\frac t2.
\]
All complex powers of positive real numbers below are defined
using the real logarithm.
Pfaff's transformation applied to
\eqref{eq:coefficient-series} gives
\begin{equation}\label{eq:coefficient-hypergeometric-one}
  \phi_{1,n,t}(\zeta_0)
  =(-\eta_t)^n F_{n,q}(x),
\end{equation}
where
\begin{equation*}
  F_{n,q}(x)
  :=\frac{(1+q)_n}{n!}
    {}_2F_1(-q,q+1;n+1;-x).
\end{equation*}
It suffices to bound $F_{n,q}$ away from zero on
$[0,\infty)$, uniformly for all sufficiently large $n$.

For $y>0$, define
\begin{equation}\label{eq:G-q-def}
  G_q(y)
  :=\frac1{\Gamma(1+q)^2}
    \int_0^\infty
    \sigma^q e^{-\sigma}(1+y\sigma)^q\dd\sigma.
\end{equation}
We first prove the weighted uniform limit
\begin{equation}\label{eq:uniform-Laplace-limit}
  \sup_{y>0}
  \frac{\abs{n^{-q}F_{n,q}(ny)-G_q(y)}}
       {1+y^\alpha}
  \longrightarrow0
  \qquad(n\to\infty).
\end{equation}
For $n>\alpha$, Euler's integral formula gives
\begin{equation*}
\begin{split}
  F_{n,q}(x)
  ={}&
  \frac{\Gamma(n+1+q)}
       {\Gamma(1+q)^2\Gamma(n-q)}
  \\
  &{}\times
  \int_0^1
  s^q(1-s)^{n-q-1}(1+xs)^q\dd s.
\end{split}
\end{equation*}
Set
\[
  L_n(\sigma)
  :=\mathbf1_{(0,n)}(\sigma)
    \left(1-\frac{\sigma}{n}\right)^{n-q-1},
  \qquad
  d_n:=
  \frac{\Gamma(n+1+q)}
       {\Gamma(n-q)n^{1+2q}}.
\]
Substituting $s=\sigma/n$ and $x=ny$ yields
\[
  n^{-q}F_{n,q}(ny)
  =\frac{d_n}{\Gamma(1+q)^2}
    \int_0^\infty
    \sigma^q L_n(\sigma)(1+y\sigma)^q\dd\sigma.
\]
The gamma-ratio asymptotic gives $d_n\to1$.
Moreover, $L_n(\sigma)\to e^{-\sigma}$ pointwise for
$\sigma>0$, and, for $n\geq2(\alpha+1)$,
\[
  |L_n(\sigma)|\leq e^{-\sigma/2}
  \qquad(\sigma>0).
\]
Indeed, on $(0,n)$ this follows from
$n-\alpha-1\geq n/2$ and $\log(1-u)\leq-u$.

For $\sigma,y>0$, we also have
\[
  \frac{|(1+y\sigma)^q|}{1+y^\alpha}
  =\frac{(1+y\sigma)^\alpha}{1+y^\alpha}
  \leq C_\alpha(1+\sigma)^\alpha.
\]
Consequently, dominated convergence gives
\[
  \int_0^\infty
  \sigma^\alpha(1+\sigma)^\alpha
  |L_n(\sigma)-e^{-\sigma}|\dd\sigma
  \longrightarrow0.
\]
Together with $d_n\to1$, this proves
\eqref{eq:uniform-Laplace-limit}.

We next show that $G_q$ has no zeros on $(0,\infty)$.
The integral representation of the confluent hypergeometric
function $U$ and its identity with the modified Bessel
function give
\begin{equation*}
  G_q(y)
  =
  \frac{1}{\sqrt\pi\,\Gamma(1+q)}
  y^{-1/2}e^{1/(2y)}
  K_{q+\frac12}\left(\frac1{2y}\right).
\end{equation*}
Put $\nu=q+\frac12$, so $\mathrm{Re}\,\nu\geq\frac12$,
and set
\[
  w(r):=r^{1/2}K_\nu(r).
\]
Then
\[
  w''(r)
  =
  \left(1+\frac{\nu^2-\frac14}{r^2}\right)w(r).
\]
If $w(r_0)=0$ for some $r_0>0$, multiplication by
$\overline w$ and integration over $[r_0,\infty)$ give,
on taking imaginary parts,
\[
  \mathrm{Im}(\nu^2)
  \int_{r_0}^\infty\frac{|w(r)|^2}{r^2}\dd r=0.
\]
Here the boundary term at $r_0$ vanishes by assumption,
and the term at infinity vanishes by the exponential
decay of $K_\nu$ and its derivative.
If $\mathrm{Im}\,\nu\neq0$, then
$\mathrm{Im}(\nu^2)=2\mathrm{Re}\,\nu\,\mathrm{Im}\,\nu
\neq0$, which is impossible.
If $\nu$ is real, the positive integral representation
of $K_\nu$ gives $K_\nu(r)>0$ for $r>0$.
Thus $G_q(y)\neq0$ for every $y>0$.

Finally, dominated convergence in \eqref{eq:G-q-def}
gives
\begin{equation*}
  G_q(y)\longrightarrow\frac1{\Gamma(1+q)}
  \quad(y\downarrow0),
  \qquad
  y^{-q}G_q(y)\longrightarrow
  \frac{\Gamma(1+2q)}{\Gamma(1+q)^2}
  \quad(y\to\infty).
\end{equation*}
Both limiting constants are nonzero.
Since $|y^q|=y^\alpha$, zero-freeness, continuity, and
these endpoint limits imply
\begin{equation*}
  m_q:=
  \inf_{y>0}
  \frac{|G_q(y)|}{1+y^\alpha}>0.
\end{equation*}
By \eqref{eq:uniform-Laplace-limit}, for all sufficiently
large $n$,
\begin{equation*}
  |F_{n,q}(ny)-n^qG_q(y)|
  \leq\frac12 n^\alpha|G_q(y)|
  \qquad(y>0).
\end{equation*}
It follows that
\[
  |F_{n,q}(ny)|
  \geq\frac12n^\alpha|G_q(y)|
  \geq\frac{m_q}{2}
  \qquad(y>0).
\]
The same lower bound holds at $y=0$ by continuity.
Hence there are $c_q>0$ and $\ell_q\in\N$ such that
\begin{equation*}
  |F_{n,q}(x)|\geq c_q
  \qquad(x\geq0,\ n\geq\ell_q).
\end{equation*}
Taking $c_{\zeta_0}=c_q$ and
$\ell_{\zeta_0}=\ell_q$ in
\eqref{eq:coefficient-hypergeometric-one} proves
\eqref{eq:coefficient-lower-one}.

If $q=0$, then $F_{n,0}(x)=1$ identically, so
\[
  \phi_{1,n,t}(0)=(-\eta_t)^n.
\]
Thus one may take $c_0=1$ and $\ell_0=0$ in this case.
\end{proof}

For \(M\geq1\), define
\begin{equation*}
  \ell_{a,\zeta_0}(t)
  :=
  \begin{cases}
    \ell_{\frac12,\zeta_0}(t),&a=\frac12,\\
    \ell_{\zeta_0},&a=1,
  \end{cases}
  \qquad
  n:=M+\ell_{a,\zeta_0}(t),
\end{equation*}
and define
\begin{equation*}
  H_{a,M,t,\zeta_0}(\zeta)
  :=\frac{\phi_{a,n,t}(\zeta)}
  {\phi_{a,n,t}(\zeta_0)}.
\end{equation*}
The denominator is nonzero by
Lemma \ref{lem:coefficient}\ref*{part:lem:coefficient:2} when \(a=\frac12\), and by
\eqref{eq:coefficient-lower-one} when \(a=1\).  For \(M=0\),
set \(H_{a,0,t,\zeta_0}\equiv1\).  This is for bookkeeping: the
beta function construction in the next section uses this only when
\(M\geq1\).

For the remainder of this section and in
Section \ref{sec:beta-kernel}, we assume
\begin{equation*}
  a\in\left\{\frac12,1\right\}.
\end{equation*}
These are the only two values needed below.

For the half-integer lattice, put
\begin{equation*}
  C_{\frac12,\zeta_0}(t)
  :=
  c_{\frac12,\zeta_0}^{-1}
  \eta_t^{-\ell_{\frac12,\zeta_0}(t)}
  \bigl(1+\ell_{\frac12,\zeta_0}(t)\bigr)^{1/2}.
\end{equation*}
For the integer lattice, the constants \(c_{\zeta_0}\) and
\(\ell_{\zeta_0}\) are independent of \(t\); the fixed shift will be
retained explicitly in the exponential.

\begin{proposition}\label{prop:H-properties}
For $M\geq1$, the functions $H_{a,M,t,\zeta_0}$ have the
following properties.
\begin{enumerate}[label=(\roman*),ref=(\roman*)]
\item\label{part:prop:H-properties:1}
The function $H_{a,M,t,\zeta_0}$ is entire and satisfies:
\begin{enumerate}[label=(\alph*),ref=(i)(\alph*)]
\item\label{part:prop:H-properties:1:1} $H_{a,M,t,\zeta_0}(\zeta_0)=1$;
\item\label{part:prop:H-properties:1:2} $H_{a,M,t,\zeta_0}\bigl(i(a+j)\bigr)=0$
for $0\leq j<M$.
\end{enumerate}

\item\label{part:prop:H-properties:2}
The function $H_{a,M,t,\zeta_0}$ is the Fourier transform
of a finite complex measure $\mu_{a,M,t,\zeta_0}$
supported in $[-t,t]$:
\[
  H_{a,M,t,\zeta_0}(\zeta)
  =\int_{-t}^t e^{-i\zeta u}
    \dd\mu_{a,M,t,\zeta_0}(u).
\]
Its total variation satisfies:
\begin{enumerate}[label=(\alph*),ref=(ii)(\alph*)]
\item\label{part:prop:H-properties:2:1} For $a=\frac12$,
\[
  \norm{\mu_{\frac12,M,t,\zeta_0}}_{\TV}
  \leq
  C_{\frac12,\zeta_0}(t)(1+M)^{1/2}
  e^{M\varkappa(t)}.
\]
\item\label{part:prop:H-properties:2:2} For $a=1$,
\[
  \norm{\mu_{1,M,t,\zeta_0}}_{\TV}
  \leq
  c_{\zeta_0}^{-1}
  e^{(M+\ell_{\zeta_0})\varkappa(t)}.
\]
\end{enumerate}

\item\label{part:prop:H-properties:3}
On the real axis, the following estimates hold:
\begin{enumerate}[label=(\alph*),ref=(iii)(\alph*)]
\item\label{part:prop:H-properties:3:1}
\[
  \sup_{x\in\R}\abs{H_{\frac12,M,t,\zeta_0}(x)}
  \leq
  C_{\frac12,\zeta_0}(t)(1+M)^{1/2}
  e^{M\varkappa(t)}.
\]
\item\label{part:prop:H-properties:3:2}
\[
  \sup_{x\in\R}\abs{H_{1,M,t,\zeta_0}(x)}
  \leq
  c_{\zeta_0}^{-1}
  e^{(M+\ell_{\zeta_0})\varkappa(t)}.
\]
\end{enumerate}
\end{enumerate}
\end{proposition}

\begin{proof}
Holomorphy follows by differentiating under the integral sign in
\eqref{eq:an-def}.  Then
\[
  \phi_{a,n,t}\bigl(i(a+j)\bigr)
  =\frac1\pi\int_0^\pi v_t(\theta)^j\cos(n\theta)\dd\theta=0
  \qquad(0\leq j<M),
\]
because $v_t(\theta)^j$ is a polynomial of degree $j<n$ in
$\cos\theta$.  This proves Proposition \ref{prop:H-properties}\ref*{part:prop:H-properties:1:2}.

Define $\mu_{a,M,t,\zeta_0}$ as the pushforward under
$u=\log v_t(\theta)$ of the complex measure
\[
  \frac{1}{\pi \phi_{a,n,t}(\zeta_0)}
  v_t(\theta)^{-a}\cos(n\theta)\dd\theta.
\]
The range assertion \eqref{eq:v-range} ensures that the support is contained in $[-t,t]$, and
the definition gives Proposition \ref{prop:H-properties}\ref*{part:prop:H-properties:2}.  Pushforward does not increase the total variation of a measure, so
\begin{align*}
  \norm{\mu_{a,M,t,\zeta_0}}_{\TV}
  &\leq\frac{1}{\pi\abs{\phi_{a,n,t}(\zeta_0)}}
  \int_0^\pi
  v_t(\theta)^{-a}\abs{\cos(n\theta)}\dd\theta\\
  &\leq\frac{1}{\pi\abs{\phi_{a,n,t}(\zeta_0)}}
  \int_0^\pi v_t(\theta)^{-a}\dd\theta.
\end{align*}
The elementary integral formula gives
\[
  \frac1\pi\int_0^\pi
  v_t(\theta)^{-1}\dd\theta=1.
\]
Cauchy--Schwarz therefore implies
\[
  \frac1\pi\int_0^\pi
  v_t(\theta)^{-1/2}\dd\theta
  \leq
  \left(
    \frac1\pi\int_0^\pi v_t(\theta)^{-1}\dd\theta
  \right)^{1/2}
  =1.
\]
Consequently, for both allowed values of $a$,
\[
  \norm{\mu_{a,M,t,\zeta_0}}_{\TV}
  \leq\frac1{\abs{\phi_{a,n,t}(\zeta_0)}}.
\]

Suppose first that \(a=\frac12\).  Put
\(\ell=\ell_{\frac12,\zeta_0}(t)\).  From
Lemma \ref{lem:coefficient}\ref*{part:lem:coefficient:2}, \(n=M+\ell\), and
\(\eta_t^{-M}=e^{M\varkappa(t)}\), we obtain
\begin{align*}
  \norm{\mu_{\frac12,M,t,\zeta_0}}_{\TV}
  &\leq
  c_{\frac12,\zeta_0}^{-1}
  \eta_t^{-M-\ell}(1+M+\ell)^{1/2}\\
  &\leq
  C_{\frac12,\zeta_0}(t)
  (1+M)^{1/2}e^{M\varkappa(t)}.
\end{align*}
This proves Proposition \ref{prop:H-properties}\ref*{part:prop:H-properties:2:1}.

Now let \(a=1\).  Here \(n=M+\ell_{\zeta_0}\), and the uniform estimate
\eqref{eq:coefficient-lower-one} gives
\[
  \norm{\mu_{1,M,t,\zeta_0}}_{\TV}
  \leq
  c_{\zeta_0}^{-1}\eta_t^{-M-\ell_{\zeta_0}}
  =
  c_{\zeta_0}^{-1}
  e^{(M+\ell_{\zeta_0})\varkappa(t)}.
\]
This proves Proposition \ref{prop:H-properties}\ref*{part:prop:H-properties:2:2}.  The estimates
Proposition \ref{prop:H-properties}\ref*{part:prop:H-properties:3:1} and Proposition \ref{prop:H-properties}\ref*{part:prop:H-properties:3:2} follow from
Proposition \ref{prop:H-properties}\ref*{part:prop:H-properties:2}.
\end{proof}

\subsection{The beta kernel and cancellation}
\label{sec:beta-kernel}
For \(a>0\) and \(M\in\N_0\), write
\begin{equation*}
  Q_{a,M}(w):=\Gamma_{a,a+M}(w)
  =\prod_{j=0}^{M-1}\left(1+\frac{w}{a+j}\right),
  \qquad Q_{a,0}\equiv1.
\end{equation*}
For \(M\geq1\), the elementary gamma-function calculation
\begin{equation}\label{eq:beta-quotient-early}
\begin{split}
  \frac{B(a+w,M)}{B(a,M)}
  &=
  \frac{\Gamma(a+w)\Gamma(M)}
       {\Gamma(a+w+M)}
  \frac{\Gamma(a+M)}
       {\Gamma(a)\Gamma(M)}\\
  &=
  \frac{\Gamma(a+w)\Gamma(a+M)}
       {\Gamma(a+w+M)\Gamma(a)}
  =
  \frac1{Q_{a,M}(w)}
\end{split}
\end{equation}
expresses the reciprocal pole polynomial as a quotient of beta
functions.  
From now on,
\[
  a\in\left\{\frac12,1\right\}.
\]
For \(M\geq1\), define
\begin{equation}\label{eq:beta-density}
  h_{a,M}(s)
  :=
  \frac{e^{-as}(1-e^{-s})^{M-1}}{B(a,M)}
  \mathbf1_{[0,\infty)}(s).
\end{equation}
This is a nonnegative function of integral one.  The substitution
\(y=e^{-s}\), followed by \eqref{eq:beta-quotient-early}, gives
\begin{equation}\label{eq:beta-transform}
\begin{split}
  \int_0^\infty h_{a,M}(s)e^{-i\zeta s}\dd s
  &=
  \frac{B(a+i\zeta,M)}{B(a,M)}\\
  &=
  \frac1{Q_{a,M}(i\zeta)}
  \qquad(\zeta\in\R).
\end{split}
\end{equation}
Assume $M\geq1$, and let
\begin{equation*}
  k_{a,M,t,\zeta_0}:=h_{a,M}*\mu_{a,M,t,\zeta_0}.
\end{equation*}

\begin{theorem}
\label{thm:coupled-kernel}
The following assertions hold for $k_{a,M,t,\zeta_0}$:
\begin{enumerate}[label=(\roman*),ref=(\roman*)]
\item\label{part:thm:coupled-kernel:1} 
The kernel $k_{a,M,t,\zeta_0}\in L^1(\R)$ is integrable and compactly supported
\begin{equation}
  \supp k_{a,M,t,\zeta_0}\subset[-t,t].
\end{equation}
\item\label{part:thm:coupled-kernel:2} 
The following norm estimates hold: 
\begin{align}
  \norm{k_{\frac12,M,t,\zeta_0}}_{L^1}
  &\leq
  C_{\frac12,\zeta_0}(t)(1+M)^{1/2}
  e^{M\varkappa(t)},\\
  \norm{k_{1,M,t,\zeta_0}}_{L^1}
  &\leq
  c_{\zeta_0}^{-1}
  e^{(M+\ell_{\zeta_0})\varkappa(t)}.
  \end{align}
\item\label{part:thm:coupled-kernel:3} The Fourier--Laplace transform is given by 
\begin{equation}
  \frac{H_{a,M,t,\zeta_0}(\zeta)}{Q_{a,M}(i\zeta)}
  =\int_{-t}^t k_{a,M,t,\zeta_0}(s)e^{-i\zeta s}\dd s
  \qquad(\zeta\in\C).
\end{equation}
In particular, the quotient is entire of exponential type at most $t$.
\end{enumerate}
\end{theorem}

\begin{proof}
For readability, write
\[
  k:=k_{a,M,t,\zeta_0},
  \qquad
  \mu:=\mu_{a,M,t,\zeta_0}.
\]
For a finite complex measure $\mu$ and $f\in L^1(\R)$, we recall that
\[
  \norm{f*\mu}_{L^1}
  \leq\norm f_{L^1}\norm\mu_{\TV}.
\]
Indeed, this follows from 
$\abs{(f*\mu)(s)}\leq\int\abs{f(s-u)}\dd|\mu|(u)$, changing the order of integration
and translation invariance.
Taking $f=h_{a,M}$ and using $\|h_{a,M}\|_{L^1}=1$,
we obtain the two estimates in Theorem \ref{thm:coupled-kernel}\ref*{part:thm:coupled-kernel:2}
from Proposition \ref{prop:H-properties}\ref*{part:prop:H-properties:2:1} and Proposition \ref{prop:H-properties}\ref*{part:prop:H-properties:2:2},
respectively.

If $s<-t$ and $u\in[-t,t]$, then $s-u<0$, so
$h_{a,M}(s-u)=0$.  Hence $k(s)=0$ on the left of $-t$.  If $s>t$, then
$s-u>0$ for every $u\in[-t,t]$, and the binomial expansion gives
\begin{align*}
  k(s)
  &=\frac1{B(a,M)}\sum_{j=0}^{M-1}(-1)^j\binom{M-1}{j}
    e^{-(a+j)s}
    \int_{-t}^t e^{(a+j)u}\dd\mu(u)\\
  &=\frac1{B(a,M)}\sum_{j=0}^{M-1}(-1)^j\binom{M-1}{j}
    e^{-(a+j)s}
    H_{a,M,t,\zeta_0}\bigl(i(a+j)\bigr)=0.
\end{align*}
This proves Theorem \ref{thm:coupled-kernel}\ref*{part:thm:coupled-kernel:1}.

For real \(\zeta\), the convolution theorem and
\eqref{eq:beta-transform} give Theorem \ref{thm:coupled-kernel}\ref*{part:thm:coupled-kernel:3}.  The
zeros in Proposition \ref{prop:H-properties}\ref*{part:prop:H-properties:1:2} cancel the simple zeros of
$Q_{a,M}(i\zeta)$, so the quotient is entire.  The right-hand side is also
entire because $k$ has compact support.  Equality on the real axis therefore
extends to all $\zeta\in\C$.
\end{proof}

Theorem \ref{thm:coupled-kernel} is restricted to $M\geq1$
because, for $M=0$, the expression for $h_{a,0}$ in
\eqref{eq:beta-density} requires a distributional
interpretation. One sets
\[
  Q_{a,0}\equiv H_{a,0,t,\zeta_0}\equiv1.
\]
Accordingly, the quotient is the constant function $1$,
which is the Fourier--Laplace transform of the point mass
$\delta_0$.
Thus the compact-support and exponential-type conclusions
remain valid in the setting of compactly supported
distributions, but no $L^1$ kernel is available in degree zero.
This case will be treated explicitly whenever it occurs below.

\section{The rank-one Paley--Wiener multiplier}
\label{app:universal}
We combine the two pole lattices of the preceding appendix into the multiplier used in the higher-rank construction.

We set $q_M(w):=\Gamma_{1,M+1}(w)$.
The elementary even--odd factorization
\begin{equation*}
  \Gamma_{1,N+1}(w)\Gamma_{\frac12,N+\frac12}(w)
  =q_{2N}(2w)
\end{equation*}
shows that
\begin{equation}\label{eq:EN-q}
  E_N(w)=q_{2N}(2w)^2.
\end{equation}

For $S>0$, $N\in\N_0$, and $z_0\in\C$ with $\mathrm{Re}\,(iz_0)\geq0$, define
\begin{equation}\label{eq:B-def}
  B_{N,S,z_0}(z)
  :=H_{1,2N,\tfrac{S}{4},\,2z_0}(2z)^2.
\end{equation}

\begin{proposition}
\label{prop:B-properties}
The functions $B_{N,S,z_0}$ satisfies the following properties: 
\begin{enumerate}[label=(\roman*),ref=(\roman*)]
\item\label{part:prop:B-properties:1}$  B_{N,S,z_0}(z_0)=1$.
\item\label{part:prop:B-properties:2}
If $N=0$, then
\begin{equation}
  B_{0,S,z_0}\equiv E_0\equiv1.
\end{equation}
\item\label{part:prop:B-properties:3}
For every $N\in\N_0$, both $B_{N,S,z_0}$ and
\begin{equation}
  \frac{B_{N,S,z_0}(z)}{E_N(iz)}
\end{equation}
are Fourier--Laplace transforms of compactly supported distributions with
support in $[-S,S]$.  If $N\geq1$, the quotient is in fact the transform of
an $L^1$-function supported in $[-S,S]$; if $N=0$, it is the transform of
$\delta_0$.
\item\label{part:prop:B-properties:4} On the real axis the following uniform  estimate holds for $x\in \R$
\begin{equation}
  \sup_{x\in\R}\abs{B_{N,S,z_0}(x)}
  \leq C_{z_0}
  \exp\!\left(
    (4N+2\ell_{2z_0})
    \varkappa\!\left(\tfrac S4\right)
  \right).
\end{equation}
\end{enumerate}
\end{proposition}

\begin{proof}
If $N=0$, then $H_{1,0,\tfrac{S}{4},2z_0}\equiv1$ by convention, while
$q_0=E_0\equiv1$.  Set
\begin{equation}\label{eq:C-z0-def}
  C_{z_0}:=\max\{1,c_{2z_0}^{-2}\}.
\end{equation}
Then Proposition \ref{prop:B-properties}\ref*{part:prop:B-properties:2} holds, both transforms are represented by
\(\delta_0\), and all assertions follow.

Assume now that $N\geq1$.  Theorem \ref{thm:coupled-kernel}, applied with
$M=2N$, gives
\[
  \frac{H_{1,2N,\frac{S}{4},\,2z_0}(\zeta)}{q_{2N}(i\zeta)}
\]
as the Fourier transform of an $L^1$-function supported in
$[-\tfrac{S}{4},\tfrac{S}{4}]$.  Substituting $\zeta=2z$ expands the support to
$[-S/2,S/2]$, and squaring convolves the two kernels, giving support in
$[-S,S]$.  The same scaling-and-squaring argument applied to the measure
representation of $H$ gives the support statement for $B$ itself.
Equation \eqref{eq:EN-q} gives the quotient in
Proposition \ref{prop:B-properties}\ref*{part:prop:B-properties:3}.  Finally,
Proposition \ref{prop:H-properties}\ref*{part:prop:H-properties:3:2}, applied with
\[
  M=2N,\qquad t=\frac S4,\qquad \zeta_0=2z_0,
\]
gives
\[
  \abs{H_{1,2N,\frac{S}{4},\,2z_0}(2x)}
  \leq
  c_{2z_0}^{-1}
  \exp\!\left(
    (2N+\ell_{2z_0})\varkappa(\tfrac{S}{4})
  \right).
\]
Squaring and using \eqref{eq:C-z0-def} proves
Proposition \ref{prop:B-properties}\ref*{part:prop:B-properties:4}.  In particular, \(C_{z_0}\) is independent of \(S\).
\end{proof}

We use the following standard form of Bernstein's theorem.

\begin{lemma}\label{lem:bernstein}
Let $F:\C\to\End(E)$ be entire of exponential type at most $\sigma$, where
$E$ is finite dimensional.  If
\[
  \sup_{x\in\R}\norm{F(x)}_{\op}\leq A,
\]
then
\begin{equation*}
  \norm{F(x+iy)}_{\op}\leq Ae^{\sigma\abs y}
  \qquad(x,y\in\R).
\end{equation*}
\end{lemma}

\begin{proof}
Apply the scalar Bernstein theorem to every matrix coefficient
$\langle F(z)v,w\rangle$ with $v,w$ unit vectors, and then take the
supremum.  See, for example, \cite[Chapter~6, especially §6.2]{Boas}.
\end{proof}

\begin{proposition}
\label{prop:rank-one-estimate}
Let $J(z)$ be an $\End(E)$-valued rational function such that
$E_N(iz)J(z)$ is polynomial and $\norm{J(x)}_{\op}=1$ for $x\in\R$.
\begin{enumerate}[label=(\roman*),ref=(\roman*)]
\item\label{part:prop:rank-one-estimate:1} 
The function $B_{N,S,z_0}(z)J(z)$ is entire of exponential type at most $S$.
\item\label{part:prop:rank-one-estimate:2} The following quantitative estimate holds: 
\begin{equation}
  \norm{B_{N,S,z_0}(z)J(z)}_{\op}
  \leq C_{z_0}
  \exp\!\left(
    (4N+2\ell_{2z_0})\varkappa(\tfrac{S}{4})
  \right)
  e^{S\abs{\mathrm{Im}\, z}}.
\end{equation}
The same bound holds for $\abs{B_{N,S,z_0}(z)}$.
\end{enumerate}
\end{proposition}

\begin{proof}
Write
\[
  B_{N,S,z_0}(z)J(z)
  =\frac{B_{N,S,z_0}(z)}{E_N(iz)}\,
   \bigl(E_N(iz)J(z)\bigr).
\]
By Proposition \ref{prop:B-properties}, the first factor is the transform
of a compactly supported distribution supported in $[-S,S]$; for
$N\geq1$ it is represented by an $L^1$-kernel, whereas for $N=0$ it is
$\delta_0$.  The second factor is polynomial.  Multiplication by a
polynomial corresponds to differentiating the compactly supported
distribution and therefore does not enlarge its support.  Hence the product is entire of type at most
$S$.  On the real axis, unitarity of $J$ and Proposition \ref{prop:B-properties}\ref*{part:prop:B-properties:4} give the
required uniform bound.  Lemma \ref{lem:bernstein} proves
Proposition \ref{prop:rank-one-estimate}\ref*{part:prop:rank-one-estimate:2}.  The scalar assertion is identical.
\end{proof}
\section[Runge Approximation for Crown Domains
and Connected Multiplication Fibers]{Runge Approximation for Crown Domains}\label{Appendix Runge}

\subsection{Setting and main results}
When dealing with a Riemannian symmetric space $Z=G/K$ of noncompact type, we can make more restrictive assumptions on $G$.
We work in the complexification setting of
\cite{Kroetz2004}. Let $G_{\C}$ be a simply connected complex
semisimple Lie group, let $G$ be the connected real form
under consideration, and let $K$ be its connected maximal
compact subgroup. Write
\[
\mathfrak g=\mathfrak k\oplus\mathfrak s
\]
for the Cartan decomposition, and recall 
$Z_\C=G_{\C}/K_\C$ with its standard base point $z_0=K_\C$.

The space $Z_\C$ is a smooth affine algebraic $G_\C$-variety.
We recall the maximal abelian subspace
$\mathfrak a\subset\mathfrak s$ and the restricted root system $\Sigma$. Set 
\[
\Omega=
\{X\in\mathfrak a:|\alpha(X)|<\pi/2
\text{ for every }\alpha\in\Sigma\}.
\]
The crown domain is defined by
\[
\Xi=G\exp(i\Omega)\cdot z_0.
\]
It is a connected open subset of $Z_\C$, independent of the choice of $\af$. It is known that $\Xi$ is Stein. 
Recall $M=Z_K(A)$ and set $M_\C=Z_{K_\C}(A)$.

Write $\C[Z_\C]$ for the regular functions on $Z_\C$.
These are the $G_{\C}$-finite holomorphic functions.
All spaces of holomorphic functions are equipped with
the topology of uniform convergence on compact subsets.

\begin{theorem}\label{thm:main-Runge}
The restriction of regular functions is dense:
\[
\overline{\C[Z_\C]|_\Xi}^{\,\OO(\Xi)}=\OO(\Xi).
\]
In particular, $\Xi$ is Runge in $Z_\C$.
\end{theorem}

For $r>0$, recall $\kf_r=\{X\in\mathfrak k:\|X\|<r\}$ and the $K$-bi-invariant domain $K_\C(r)=K\exp(i\kf_r)\subset K_\C$.

\begin{theorem}\label{thm:main-fibers}
For every $r>0$, every nonempty fiber of
\[
q_r:K_\C(r)\times\Xi\longrightarrow Z_\C,
\qquad q_r(k,z)=k\cdot z,
\]
is connected.
\end{theorem}

\subsection{Quotient geometry and the saturated enlargement}
Recall the little Weyl group $W=N_K(\mathfrak a)/M$ and set 
\[
F=A_{\C}\cap K_\C\qquad\hbox{and}\qquad
T=A_{\C}\cdot z_0\simeq A_{\C}/F.
\]
The group $F$ is finite and every $f\in F$ satisfies $f^2=1$.
Indeed, $\theta(f)=f$ because $f\in K_\C$, whereas
$\theta(f)=f^{-1}$ because $f\in A_\C$.
The quotient $T$ is an algebraic torus.

Let
\[
P:Z_\C\longrightarrow B=Z_\C/\!/K_\C
\]
be the affine categorical quotient.
The restriction
\[
P_A=P|_T:T\longrightarrow B
\]
identifies $B$ with the finite Weyl-group quotient $T/W$.
In particular,
\begin{equation}\label{eq:invariant-rings}
\C[Z_\C]^{K_\C}\simeq\C[T]^W\simeq\C[B].
\end{equation}

We record the structural input.

\begin{proposition}\label{prop:quotient}
The following assertions hold.
\begin{enumerate}[label=(\roman*),ref=(\roman*)]
\item\label{part:prop:quotient:1} The map $P_A$ is finite, proper, open and onto.
Its fibers are the $W$-orbits.
\item\label{part:prop:quotient:2} Every fiber of $P$ contains a unique closed $K_\C$-orbit.
That closed orbit is contained in the closure of every
$K_\C$-orbit in the fiber.
\item\label{part:prop:quotient:3} The closed $K_\C$-orbits are precisely those meeting $T$.
\item\label{part:prop:quotient:4} Let $T_{\mathrm{reg}}$ be the regular semisimple locus
in $T$, with stabilizer $M_\C$ and free little-Weyl-group action.
We use the corresponding open dense regular semisimple locus
$Z_{\C,\mathrm{rs}}=K_\C T_{\mathrm{reg}}$.
The quotient description recalled below gives
\[
K_\C/M_\C\times_W T_{\mathrm{reg}}
\longrightarrow Z_{\C, \mathrm{rs}},
\qquad [kM_\C,s]\longmapsto k\cdot s,
\]
is a biholomorphism.
\end{enumerate}
\end{proposition}

These statements are the standard quotient facts recalled
in Lemmas 1.2.1--1.2.2 and Propositions 1.2.3--1.2.4 of
\cite{Kroetz2004}.

Define
\[
S=A\exp(i\Omega)\cdot z_0\subset T,
\qquad
D=P(S)\subset B,
\qquad
\cM=P^{-1}(D)\subset Z_\C.
\]
The domain $S$ is $W$-invariant. Thus
\begin{equation}\label{eq:PAinverse}
P_A^{-1}(D)=S.
\end{equation}
Since $P_A$ is open, $D$ and $\cM$ are open.

\begin{theorem}\label{thm:input-convexity}
One has $\Xi\subset \cM$.
\end{theorem}

This is Corollary 2.2(2) of \cite{Kroetz2004}, following
from its Theorem 2.1.

\begin{proposition}\label{prop:saturation}
The enlargement $\cM$ is exactly the complex saturation: $\cM=K_\C\cdot\Xi$.
In particular, $\cM$ is connected.
\end{proposition}

\begin{proof}
Theorem \ref{thm:input-convexity} and $K_\C$-invariance of $\cM$
give $K_\C\cdot\Xi\subset \cM$.

Conversely, let $z\in \cM$. Choose $s\in S$ with
$P(s)=P(z)$. The orbit $K_\C\cdot s$ is the unique closed
orbit in that quotient fiber. Hence
\[
s\in\overline{K_\C\cdot z}.
\]
Since $s\in S\subset\Xi$ and $\Xi$ is open, the orbit
$K_\C\cdot z$ meets $\Xi$. Thus $z\in K_\C\cdot\Xi$.

The saturation is connected, since $K_\C$ and $\Xi$ are
connected.
\end{proof}

\subsection{Runge properties of the slice $S$ and the enlargement $\cM$}

We first record the standard relation between Runge approximation
and holomorphic hulls. For a compact subset $C$ of a reduced Stein
space $Y$, we write
\[
\widehat C_{\OO(Y)}
=\{y\in Y:|g(y)|\leq\sup\nolimits_C|g|\text{ for all }g\in\OO(Y)\}
\]
for its holomorphic hull. This is a compact set, and $C$ is called
$\OO(Y)$-convex if $\widehat C_{\OO(Y)}=C$.
The Oka--Weil theorem asserts that every function which is holomorphic
on a neighborhood of a compact $\OO(Y)$-convex set $L\subset Y$ is a
uniform limit on $L$ of functions in $\OO(Y)$; see
\cite[Theorem~5.1]{FFW}.
An open subset $U\subset Y$ is called Runge in $Y$ if the restriction
map $\OO(Y)\to\OO(U)$ has dense image.

\begin{lemma}\label{lem:hull-criterion}
Let $Y$ be a reduced Stein space and let $U\subset Y$ be open.
\begin{enumerate}[label=(\roman*),ref=(\roman*)]
\item\label{part:lem:hull-criterion:1}
If $\widehat C_{\OO(Y)}\subset U$ for every compact $C\subset U$,
then $U$ is Runge in $Y$.
\item\label{part:lem:hull-criterion:2}
If $U$ is Stein and Runge in $Y$, then
$\widehat C_{\OO(Y)}\subset U$ for every compact $C\subset U$.
\end{enumerate}
\end{lemma}

\begin{proof}
For \ref{part:lem:hull-criterion:1}, let $g\in\OO(U)$ and let
$C\subset U$ be compact. The hull $L=\widehat C_{\OO(Y)}$ is compact,
$\OO(Y)$-convex and contained in $U$. Thus $g$ is holomorphic on a
neighborhood of $L$, and the Oka--Weil theorem shows that $g$ is a
uniform limit on $L\supset C$ of functions in $\OO(Y)$.

For \ref{part:lem:hull-criterion:2}, let $C\subset U$ be compact and
put
\[
L=\widehat C_{\OO(Y)},\qquad L_1=\widehat C_{\OO(U)}.
\]
Both sets are compact, the second one as a subset of $U$ because $U$
is Stein. We claim that $L\cap U=L_1$. The inclusion
$L_1\subset L\cap U$ holds because restrictions of functions in
$\OO(Y)$ belong to $\OO(U)$. Conversely, let $y\in L\cap U$ and
$g\in\OO(U)$. Since $U$ is Runge in $Y$, the function $g$ is a
uniform limit on the compact set $C\cup\{y\}$ of functions
$g_n\in\OO(Y)$, and $|g_n(y)|\leq\sup_C|g_n|$ gives
$|g(y)|\leq\sup_C|g|$. Hence $y\in L_1$.

Consequently, $L$ is the disjoint union of the compact sets $L_1$ and
$L_2:=L\setminus U$. Suppose that $L_2\neq\emptyset$. The function
which is $0$ on a neighborhood of $L_1$ and $1$ on a disjoint
neighborhood of $L_2$ is holomorphic on a neighborhood of the
$\OO(Y)$-convex set $L$. By the Oka--Weil theorem, there is
$g\in\OO(Y)$ with $|g|<\frac12$ on $L_1$ and $|g-1|<\frac12$ on $L_2$.
For $y\in L_2$ this gives $|g(y)|>\frac12>\sup_C|g|$, which
contradicts $y\in\widehat C_{\OO(Y)}$. Hence $L_2=\emptyset$ and
$L=L_1\subset U$.
\end{proof}

We recall two elementary facts in a form suitable for use
below.

\begin{lemma}\label{lem:Runge-preimage}
Let $Y,Z$ be reduced Stein spaces, let $f:Y\to Z$ be
holomorphic, and let $V\subset Z$ be a Stein Runge open set.
Then $f^{-1}(V)$, with its open-subspace structure, is Stein
and Runge in $Y$.
\end{lemma}

\begin{proof}
The graph of $f|_{f^{-1}(V)}$ is a closed analytic subspace
of the Stein space $Y\times V$ and is isomorphic to
$f^{-1}(V)$. Hence $f^{-1}(V)$ is Stein.

For compact $C\subset f^{-1}(V)$, holomorphic hulls satisfy
\[
f\bigl(\widehat C_{\OO(Y)}\bigr)
\subset
\widehat{f(C)}_{\OO(Z)}
\subset V.
\]
Here the first inclusion holds because $g\circ f\in\OO(Y)$ for every
$g\in\OO(Z)$, and the second inclusion is
Lemma \ref{lem:hull-criterion}\ref*{part:lem:hull-criterion:2},
applied to the compact subset $f(C)$ of $V$.
Thus $\widehat C_{\OO(Y)}\subset f^{-1}(V)$, and
Lemma \ref{lem:hull-criterion}\ref*{part:lem:hull-criterion:1}
proves the assertion.
\end{proof}

\begin{lemma}\label{lem:Runge-component}
Every connected component of a Stein Runge open subset
$V$ of a Stein manifold $Y$ is Runge in $Y$.
\end{lemma}

\begin{proof}
Let $V_0$ be a connected component and $f\in\OO(V_0)$.
Extend $f$ to $V$ by assigning the value zero on every
other component. Components are open, so the extension
is holomorphic. Approximation on compact subsets of $V$
by $\OO(Y)$ gives approximation on compact subsets of
$V_0$.
\end{proof}

\subsubsection{The slice}

\begin{proposition}\label{prop:slice-Runge}
The domain $S$ is Stein and Runge in the algebraic torus $T$.
\end{proposition}

\begin{proof}
For $\alpha\in\Sigma$, define
\[
q_\alpha(a\cdot z_0)=a^{2\alpha}.
\]
This is a well-defined algebraic character on $T=A_\C/F$ as for $f\in F$, the identity $f^2=1$ gives
$f^{2\alpha}=(f^2)^\alpha=1$.

Let $\Lambda=\C\setminus(-\infty,0]$ 
and put
\[
E=\bigcap_{\alpha\in\Sigma}q_\alpha^{-1}(\Lambda).
\]
The slit domain $\Lambda$ is Stein and Runge in $\C^*$.
For example, the one-dimensional Runge criterion applies:
the complement in $\C^*$ has no relatively compact
connected component. Finite products preserve the Stein
Runge property. Lemma \ref{lem:Runge-preimage}, applied to
the product of the characters $q_\alpha$, shows that
$E$ is Stein and Runge in $T$.

We claim that $S$ is the component of $E$ containing $z_0$.
Certainly $S$ is connected, contains $z_0$, and lies in $E$,
since for $H_0\in\mathfrak a$ and $Y\in\Omega$,
\[
q_\alpha(\exp(H_0+iY)\cdot z_0)
=
e^{2\alpha(H_0)}e^{2i\alpha(Y)},
\qquad |2\alpha(Y)|<\pi.
\]

Conversely, take a path in $E$ starting at $z_0$ and lift
it to the universal covering
\[
\mathfrak a_{\C}\longrightarrow T,
\qquad Z\longmapsto\exp(Z)\cdot z_0,
\]
with initial lift zero. Write its lift as $H_0(t)+iY(t)$.
For every root $\alpha$, the continuous function
$2\alpha(Y(t))$ starts at zero and cannot cross an odd
multiple of $\pi$, since the corresponding character
avoids the negative real axis. Hence
\[
|2\alpha(Y(t))|<\pi
\]
along the path. Thus $Y(t)\in\Omega$, and the entire
path belongs to $S$.

Therefore $S$ is a connected component of $E$.
It is Stein, and Lemma \ref{lem:Runge-component} proves
that it is Runge in $T$.
\end{proof}

\subsection{Runge property of $\cM$}

\begin{proposition}\label{prop:D-Runge}
The domain $D$ is Stein and Runge in $B$.
\end{proposition}

\begin{proof}
By \eqref{eq:PAinverse}, $D$ is the finite analytic quotient
$S/W$. A finite-group quotient of a Stein space is Stein.

Let $f\in\OO(D)$ and let $C\subset D$ be compact.
Properness of $P_A$ implies that
\[
C'=P_A^{-1}(C)
\]
is a compact subset of $S$.

By Proposition \ref{prop:slice-Runge}, the function
$f\circ P_A$ can be approximated on $C'$ by holomorphic
functions on $T$. Since $T$ is an affine algebraic torus,
regular functions are dense in $\OO(T)$; equivalently,
Laurent polynomials are dense on compact sets.
We may therefore approximate by regular functions on $T$.

Average these approximants over $W$. Since $C'$ is
$W$-invariant, approximation is preserved. The averaged
functions belong to $\C[T]^W$, so by
\eqref{eq:invariant-rings} they descend to regular functions
on $B$.

These descended functions approximate $f$ uniformly on
$C$. Thus $D$ is Runge in $B$.
\end{proof}

\begin{corollary}\label{cor:M-Runge}
The enlargement $\cM=P^{-1}(D)$ is Stein and Runge in $Z_\C$.
Moreover, $\C[Z_\C]|_\cM$ is dense in $\OO(\cM)$.
\end{corollary}

\begin{proof}
Apply Lemma \ref{lem:Runge-preimage} to $P:Z_\C\to B$ and
Proposition \ref{prop:D-Runge}.

Regular functions on a smooth affine variety are dense
in its holomorphic functions. Combining that fact with
Runge approximation from $Z_\C$ to $\cM$ gives the final
assertion.
\end{proof}

\subsection{Extension of invariant scalar functions}
We record the following standard fact.

\begin{lemma}\label{lem:local-equivariance}
Let $V$ be a finite-dimensional holomorphic $K_\C$-module,
and let $F:\Xi\to V$ be holomorphic and $K$-equivariant.
Then $F$ is locally $K_\C$-equivariant in the following sense:
for every $z\in\Xi$, the identity
\[
F(k\cdot z)=k\cdot F(z)
\]
holds for all $k$ in the connected component, containing $K$, of the
open set $E_z:=\{k\in K_\C:k\cdot z\in\Xi\}$.
In particular, it holds whenever $k$ lies in a connected subset of
$E_z$ which contains the identity.
\end{lemma}

\begin{proof}
Fix $z\in\Xi$. The set $E_z$ is open in $K_\C$, because $\Xi$ is
open, and it contains $K$, because $\Xi$ is $K$-invariant.
The map
\[
\Psi:E_z\longrightarrow V,\qquad
\Psi(k)=F(k\cdot z)-k\cdot F(z),
\]
is holomorphic and vanishes on $K$.
Let $k_0\in K$. In the holomorphic chart $X\mapsto k_0\exp(X)$ of
$K_\C$, defined for $X$ in a neighborhood of $0$ in
$\kf_\C=\kf\oplus i\kf$, the subgroup $K$ corresponds to the real
form $\kf$. A holomorphic map which vanishes on the real points of
such a neighborhood has vanishing Taylor series at $0$.
Hence $\Psi$ vanishes on a neighborhood of $K$ in $K_\C$.
By the identity theorem, $\Psi$ vanishes on the connected component
of $E_z$ which contains the connected group $K$.
The last assertion follows, since a connected subset of $E_z$ which
contains the identity lies in this component.
\end{proof}

\begin{proposition}\label{prop:scalar-extension}
Restriction induces an isomorphism
\[
\OO(\cM)^{K_\C}\longrightarrow\OO(\Xi)^K.
\]
Equivalently, every $K$-invariant holomorphic function on
$\Xi$ extends uniquely to a $K_\C$-invariant holomorphic
function on $\cM$.
\end{proposition}

\begin{proof}
Let $f\in\OO(\Xi)^K$. Its restriction to $S$ is
$W$-invariant, because Weyl-group representatives lie
in $K$. The finite quotient $S/W=D$ gives a unique
$h\in\OO(D)$ with
\[
f|_S=h\circ P_A.
\]
Define
\[
\widetilde f=h\circ P\in\OO(\cM)^{K_\C}.
\]

It remains to show that $\widetilde f=f$ on $\Xi$.
Choose a regular point $s_0\in S$. The regular
semisimple parametrization in
Proposition \ref{prop:quotient} implies that the action
map
\[
K_\C\times S\longrightarrow Z_\C
\]
is a submersion at $(e,s_0)$.

By Lemma \ref{lem:local-equivariance}, $f$ is locally
$K_\C$-invariant. It agrees with $\widetilde f$ on the slice,
and hence on a nonempty open neighborhood in $\Xi$.
The identity theorem and connectedness of $\Xi$ give
agreement everywhere.

Uniqueness follows from connectedness of $\cM$ and the
identity theorem.
\end{proof}

\subsection{Polynomial covariants and meromorphic extension}

For a finite-dimensional algebraic $K_\C$-module $V$, a
\emph{regular covariant} means a $K_\C$-equivariant regular
map $Z_\C\to V$.

Finite-dimensional holomorphic representations of the
complexification of a compact group are algebraic, so
this terminology applies to the representations used
below.
Note that the real form $M$ of $M_\C$ meets all connected component of $M_\C$ and thus $V^M=V^{M_\C}$.
\begin{lemma}\label{lem:closed-orbit-covariant}
Let $s_0\in T_{\mathrm{reg}}$. For every $v\in V^{M_\C}$, there is a regular covariant
$Q:Z_\C\to V$ such that
\[
Q(s_0)=v.
\]
\end{lemma}

\begin{proof}
The closed orbit $K_\C\cdot s_0\simeq K_\C/M_\C$ carries the
regular equivariant map
\[
k\cdot s_0\longmapsto k\cdot v.
\]
Since the orbit is a closed affine subvariety of $Z_\C$,
extend its coordinate functions to obtain a regular map
$Q_0:Z_\C\to V$.

Average over the compact group $K$:
\[
Q(z)=\int_K k^{-1}\cdot Q_0(k\cdot z)\,dk.
\]
This is regular, since regular functions on an affine
algebraic $K_\C$-variety are locally finite under $K_\C$.
It is $K$-equivariant, and hence $K_\C$-equivariant by
holomorphicity and connectedness of $K_\C$.

On $K_\C\cdot s_0$, the original map was already equivariant,
so averaging does not change it. In particular,
$Q(s_0)=v$.
\end{proof}

\begin{theorem}\label{thm:vector-extension}
Let $V$ be a finite-dimensional holomorphic $K_\C$-module.
Every holomorphic $K$-equivariant map
$F:\Xi\longrightarrow V$
extends uniquely to a holomorphic $K_\C$-equivariant map $
\widetilde F:\cM\longrightarrow V.$
\end{theorem}

\begin{proof} The proof is divided into four steps.

\medskip
\noindent
\textit{Step 1: invariant values on the slice.} As 
$M$ fixes every point of $S$, the 
$K$-equivariance gives
\[
F(s)\in V^{M}=V^{M_\C}
\qquad(s\in S).
\]
Write
\[
n=\dim V^{M}.
\]
If $n=0$, then $F$ vanishes on $S$.
Local equivariance and the submersion at a regular slice
point show that $F$ vanishes on a nonempty open subset
of $\Xi$. Thus $F=0$, and the assertion is immediate.

Assume henceforth that $n>0$, and fix a regular point
$s_0\in S$.

\medskip
\noindent
\textit{Step 2: polynomial frames and invariant pairings.}
Choose a basis $v_1,\ldots,v_n$ of $V^{M}$.
Since $M$ is reductive, the pairing between
$(V^*)^{M}$ and $V^{M}$ is nondegenerate. Choose
$\lambda_1,\ldots,\lambda_n\in(V^*)^{M}$ dual to this basis.

Lemma \ref{lem:closed-orbit-covariant} gives regular
equivariant maps
\[
Q_i:Z_\C\to V,\qquad E_j:Z_\C\to V^*
\]
with
\[
Q_i(s_0)=v_i,\qquad E_j(s_0)=\lambda_j.
\]
Define the matrix of $K_\C$-invariant regular functions
\[
A_{ji}(z)=\langle E_j(z),Q_i(z)\rangle\qquad (z\in Z_\C).
\]
Then
\[
A(s_0)=I,\qquad
\Delta=\det A\in\C[Z_\C]^{K_\C},\qquad \Delta(s_0)=1.
\]

On $\Xi$, define
\[
b_j(z)=\langle E_j(z),F(z)\rangle.
\]
These are $K$-invariant holomorphic functions.
By Proposition \ref{prop:scalar-extension}, they extend
to functions
\[
\widetilde b_j\in\OO(\cM)^{K_\C}.
\]
Write $\widetilde b$ for the corresponding column vector.

\medskip
\noindent
\textit{Step 3: a meromorphic extension.}
Define
\[
F_{\mathrm{mer}}(z)
=
\sum_{i=1}^n Q_i(z)
\bigl(A(z)^{-1}\widetilde b(z)\bigr)_i.
\]
Cramer's rule gives $
A^{-1}=\frac{\operatorname{adj}(A)}{\Delta}$ 
and shows that $A^{-1}$ is a meromorphic matrix-valued function on $\cM$ and that $F_{\mathrm{mer}}$ is a meromorphic map $\cM\to V$.
The coefficients of $A^{-1}$ are $K_\C$-invariant and the $Q_i$ are
equivariant. Consequently,
\[
F_{\mathrm{mer}}(k\cdot x)=k\cdot F_{\mathrm{mer}}(x)
\]
as an identity of meromorphic maps.

For $s\in S$ sufficiently close to $s_0$, the vectors
$Q_i(s)$ form a basis of $V^{M}$, and $F(s)\in V^{M}$.
The equations
\[
\langle E_j(s),F(s)\rangle=b_j(s)
\]
therefore imply $
F_{\mathrm{mer}}(s)=F(s)$.
Both maps are holomorphic near $s_0$, and local
equivariance propagates this equality to a nonempty
open subset of $\Xi$.
The meromorphic identity theorem gives
\[
F_{\mathrm{mer}}|_\Xi=F.
\]
In particular, the meromorphic map is holomorphic at
every point of $\Xi$.

\medskip
\noindent
\textit{Step 4: holomorphy on the saturation.}
Let $x\in \cM$. By Proposition \ref{prop:saturation},
write $x=k\cdot z$ with $z\in\Xi$.
Choose an open neighborhood $U\subset\Xi$ of $z$.
On $kU$, the meromorphic equivariance identity gives
\[
F_{\mathrm{mer}}(w)
=
k\cdot F(k^{-1}\cdot w).
\]
The right-hand side is holomorphic on $kU$.
Thus $F_{\mathrm{mer}}$ is holomorphic at $x$.

Hence $F_{\mathrm{mer}}$ is the desired holomorphic
extension on all of $\cM$. Its equivariance is already
established. Uniqueness follows from the identity
theorem.
\end{proof}

\subsection{Finite types and Runge approximation}

The action on scalar functions is
\[
(k\cdot f)(z)=f(k^{-1}\cdot z).
\]

\begin{corollary}\label{cor:finite-extension}
Every $K$-finite holomorphic function on $\Xi$ extends
uniquely to a $K$-finite holomorphic function on $\cM$.
\end{corollary}

\begin{proof}
Let $f\in\OO(\Xi)$ be $K$-finite and set
\[
E=\operatorname{span}\{k\cdot f:k\in K\}.
\]
The finite-dimensional representation of $K$ on $E$
extends to a holomorphic representation of $K_\C$.

The evaluation map
\[
\operatorname{ev}:\Xi\to E^*,
\qquad
\operatorname{ev}(z)(u)=u(z),
\]
is holomorphic and $K$-equivariant.
Apply Theorem \ref{thm:vector-extension}.
Pairing the extended evaluation map with $f\in E$
gives a holomorphic extension of $f$.
Its translates remain in the finite-dimensional space
obtained by pairing with elements of $E$, so it is
$K$-finite.
\end{proof}
The left regular action of $K$ on the Fr\'echet space $\OO(\Xi)$ is continuous and thus the Peter--Weyl theorem implies: 

\begin{lemma}\label{lem:Kfinite-density}
The $K$-finite vectors are dense in $\OO(\Xi)$.
\end{lemma}

\begin{proof}[Proof of Theorem \ref{thm:main-Runge}]
Let $f\in\OO(\Xi)$, let $C\subset\Xi$ be compact, and
let $\varepsilon>0$.
By Lemma \ref{lem:Kfinite-density}, choose a $K$-finite
$f_0$ such that
\[
\sup_C|f-f_0|<\varepsilon/2.
\]
By Corollary \ref{cor:finite-extension}, $f_0$ extends
to $\widetilde f_0\in\OO(\cM)$.
By Corollary \ref{cor:M-Runge}, choose $p\in\C[Z_\C]$ with
$
\sup_C|\widetilde f_0-p|<\varepsilon/2$.
Then $
\sup_C|f-p|<\varepsilon$, which proves the density of $\C[Z_\C]|_\Xi$.
\end{proof}

\begin{corollary}
For every irreducible representation $\tau$ of $K$,
\[
\overline{\C[Z_\C][\tau]|_\Xi}^{\,\OO(\Xi)}
=
\OO(\Xi)[\tau].
\]
\end{corollary}

\begin{proof}
Apply the continuous isotypic projection
\[
\mathsf P_\tau (f)
=
d_\tau\int_K\overline{\chi_\tau(k)}(k\cdot f)\,dk
\]
to regular-function approximants.
Regular functions remain regular under this projection,
because their $K$-translates span finite-dimensional
spaces.
\end{proof}

\subsection{From Runge approximation to imaginary-orbit convexity}

We use the standard Steinness theorem for the crown.
Together with Theorem \ref{thm:main-Runge} and
Lemma \ref{lem:hull-criterion}\ref*{part:lem:hull-criterion:2},
it gives the ambient holomorphic-hull property:
\begin{equation}\label{eq:hull-property}
C\subset\Xi\text{ compact}
\quad\Longrightarrow\quad
\widehat C_{\OO(Z_\C)}\subset\Xi.
\end{equation}

We note a  maximum principle in bounded strips.
\begin{lemma}
Let $F$ be holomorphic on $0<\re\zeta<1$, continuous
and bounded on the closed strip. If
\[
|F(is)|\leq A,\qquad |F(1+is)|\leq A
\quad(s\in\R),
\]
then $|F(t)|\leq A$ for $0\leq t\leq1$.
\end{lemma}

This is the bounded case of the three-lines theorem.

\begin{theorem}\label{thm:imaginary-convexity}
Let $Y\in\mathfrak k$ and $z\in\Xi$. If $
\exp(iY)\cdot z\in\Xi$, 
then
\[
\exp(itY)\cdot z\in\Xi
\qquad(0\leq t\leq1).
\]
\end{theorem}

\begin{proof}
Put
\[z_1=\exp(iY)\cdot z,\qquad
C=K\cdot z\cup K\cdot z_1.
\]
Then $C$ is compact and contained in $\Xi$. For $f\in\OO(Z_\C)$, consider
\[
F(\zeta)=f(\exp(i\zeta Y)\cdot z) \qquad (\zeta=t+is, t\in [0,1],s\in\R),
\]
and note that 
\[
\exp(i(t+is)Y)\cdot z
=
\exp(-sY)\exp(itY)\cdot z.
\]
Since $\exp(-sY)\in K$, the image of the closed strip
under the orbit map is contained in the compact set
\[
K\cdot\{\exp(itY)\cdot z:0\leq t\leq1\}.
\]
Thus $F$ is bounded on the strip. On both boundary lines, $|F|\leq\sup_C|f|$.
The strip maximum principle therefore implies
\[
|f(\exp(itY)\cdot z)|\leq\sup_C|f|
\qquad(0\leq t\leq1)
\]
and thus $\exp(itY)\cdot z\in\widehat C_{\OO(Z_\C)}$. Apply \eqref{eq:hull-property}.
\end{proof}

\subsection{Connected multiplication fibers}

Let
\[
\mathcal P=K\backslash K_\C,\qquad o=K,
\]
and let $p:K_\C\to\mathcal P$ be the quotient map.
The chosen $\Ad(K)$-invariant inner product on
$\mathfrak k$ gives $\mathcal P$ its corresponding
symmetric-space metric.

Polar decomposition identifies $\mathcal P$
diffeomorphically with $i\mathfrak k$.
The space is a Hadamard manifold: it is complete, simply
connected and nonpositively curved.
Its geodesics have the form
\[
t\longmapsto K\exp(itY)k \qquad (k\in K_\C).
\]
Moreover,
\begin{equation}\label{eq:metric-ball}
p^{-1}(B_{\mathcal P}(o,r))=K_\C(r)\end{equation}
and we note that metric balls are geodesically convex. For $x\in Z_\C$, define
\[
D_x=\{Kk\in\mathcal P:k\cdot x\in\Xi\}.
\]
This is well-defined and open because $\Xi$ is
$K$-invariant.

\begin{lemma}\label{lem:Dx-convex}
Every nonempty $D_x$ is geodesically convex.
\end{lemma}

\begin{proof}
Let
\[
\gamma(t)=K\exp(itY)k,\qquad 0\leq t\leq1,
\]
have endpoints in $D_x$.
Then $k\cdot x\in\Xi$ and $\exp(iY)k\cdot x\in\Xi$.
Theorem \ref{thm:imaginary-convexity} therefore gives
\[
\exp(itY)k\cdot x\in\Xi
\qquad(0\leq t\leq1).
\]
Thus $\gamma$ lies in $D_x$.
\end{proof}

\begin{proof}[Proof of Theorem \ref{thm:main-fibers}]
Fix $x\in Z_\C$. Projection to the first coordinate
identifies $q_r^{-1}(x)$ with
\[
A_x(r)
=
\{a\in K_\C(r):a^{-1}\cdot x\in\Xi\}.
\]

Inversion preserves $K_\C(r)$. Indeed, for $k\in K$ and
$Y\in\kf_r$,
\[
(k\exp(iY))^{-1}
=
k^{-1}\exp(-i\Ad(k)Y),
\]
and $\|\Ad(k)Y\|=\|Y\|$.
Therefore inversion identifies $A_x(r)$ with
\[
E_x(r)
=
\{k\in K_\C(r):k\cdot x\in\Xi\}.
\]
By \eqref{eq:metric-ball},
\[
E_x(r)
=
p^{-1}\bigl(D_x\cap B_{\mathcal P}(o,r)\bigr).
\]

By Lemma \ref{lem:Dx-convex}, $D_x$ is geodesically
convex, and so is the metric ball.
Their intersection is consequently connected whenever
nonempty.

Finally, $p:K_\C\to K\backslash K_\C$ is a locally trivial
bundle with connected fiber $K$. Its restriction over
the connected open set
$D_x\cap B_{\mathcal P}(o,r)$ has connected total space.
Thus $E_x(r)$, and hence $q_r^{-1}(x)$, is connected.
\end{proof}


\begin{thebibliography}{9}

\bibitem{AG} D.~N.~Akhiezer and S.~G.~Gindikin, {\it On Stein extensions of real symmetric spaces},
Math. Ann. {\bf 286} (1990), no. {\bf 1-3}, 1--12.

\bibitem{BK} J.~Bernstein and B.~Kr\"otz,  {\it Smooth Fr\'echet globalizations of Harish--Chandra modules}, Israel J. Math. {\bf 199} (2014), no. {\bf 1}, 45–111.

\bibitem{BHH} D.~Burns, S.~Halverscheid and R.~Hind, {\it The geometry of Grauert tubes
and complexification of symmetric spaces}, Duke Math. J. {\bf 118} (2003),
no. {\bf 3}, 465--491.

\bibitem{Boas}
R.~P.~Boas, Jr., Entire Functions, Academic Press, New York, 1954.

\bibitem{C}W.~Casselman, {\it Canonical extensions of Harish--Chandra modules to representations of
$G$}, Can. J. of Math. {\bf 41} (1989), 385--438.

\bibitem{CK} M.~G.~Collier and J.~A.~Kelingos, {\it Mean growth of harmonic functions of Beurling type},
Canad. Math. Bull. {\bf 27} (1984), no. {\bf 4}, 405--409.

\bibitem{FFW} J.~E.~Forn\ae ss, F.~Forstneri\v{c}, and E.~F.~Wold,
{\it Holomorphic approximation: the legacy of Weierstrass, Runge,
Oka--Weil, and Mergelyan}, in: Advancements in Complex Analysis,
Springer, Cham, 2020, 133--192.

\bibitem{GKKS}
H.~Gimperlein, B.~Kr\"{o}tz, J.~Kuit, and H.~Schlichtkrull,
\emph{A Paley--Wiener theorem for Harish--Chandra modules},
 Cambridge J.~Math.~\textbf{10} (2022), 689--742.

\bibitem{GK26}
H.~Gimperlein, B.~Kr\"{o}tz, \emph{A sharp analytic Dixmier--Malliavin theorem}, preprint (2026).
 
\bibitem{GK} S.~Gindikin and B.~Kr\"otz, {\it Invariant Stein domains in Stein symmetric spaces and a nonlinear complex convexity theorem}, Int. Math. Res. Not. 2002, no. {\bf 18}, 959--971. 


\bibitem{GW} R.~Goodman and N.~Wallach, {\it Whittaker vectors and conical vectors}, J. Funct. Anal. {\bf 39(2)} (1980), 199--279.

\bibitem{HC-harmonic-I}
Harish-Chandra,
\emph{Harmonic analysis on real reductive groups I.
The theory of the constant term},
J. Funct. Anal. \textbf{19} (1975), 104--204.

\bibitem{He} S.~Helgason, {\it The surjectivity of invariant differential operators on symmetric
spaces. I}, Ann. of Math. {\bf (2) 98} (1973), 451--479.

\bibitem{6J}M.~Kashiwara, A.~Kowata, K.~Minemura, K.~Okamoto, T.~Oshima,
and M.~Tanaka, {\it Eigenfunctions of invariant differential operators on a
symmetric space}, Ann. of Math. {\bf (2) 107} (1978), no. {\bf 1}, 1--39.

\bibitem{KaSch} M.~Kashiwara and W.~Schmid, {\it Quasi-equivariant $\mathcal D$-modules, equivariant
derived category, and representations of reductive Lie groups}, in: Lie Theory and Geometry,
Progr. Math. {\bf 123}, Birkh\"auser Boston, 1994, 457--488.

\bibitem{Kroetz2004}
B.~Kr\"otz,
\emph{A convexity property for real orbits in complexified
Riemannian symmetric spaces},
Mathematical Research Letters \textbf{11} (2004),
197--211.

\bibitem{KS} B.~Kr\"otz and H.~ Schlichtkrull, {\it Holomorphic extension of eigenfunctions},
Math. Ann. {\bf 345} (2009), no. {\bf 4}, 835--841.

\bibitem{KSt} B.~ Kr\"otz and R. J.~ Stanton, {\it Holomorphic extensions of representations.
II. Geometry and harmonic analysis}, Geom. Funct. Anal. {\bf 15} (2005), no.
{\bf 1}, 190--245.

\bibitem{L} J.~B.~Lewis, {\it Eigenfunctions on symmetric spaces with distribution-valued boundary
forms}, J. Funct. Anal. {\bf 29} (1978), no. {\bf 3}, 287--307.

\bibitem{OS} T.~Oshima and J.~Sekiguchi, {\it Eigenspaces of invariant differential operators on an
affine symmetric space}, Invent. Math. {\bf 57} (1980), no. {\bf 1}, 1--81.

\bibitem{Sch} W.~Schmid, {\it Boundary value problems for group invariant differential equations},
in: The mathematical heritage of \'Elie Cartan (Lyon, 1984), Ast\'erisque 1985,
Num\'ero Hors S\'erie, 311--321.

\bibitem{W1} N.~Wallach, {\it Asymptotic expansions of generalized matrix entries of representations
of real reductive groups}, in: Lie Group Representations I (College Park, Md., 1982/1983),
Lecture Notes in Math. {\bf 1024}, Springer, Berlin, 1983, 287--369.

\bibitem{W2}
N.~Wallach, Real Reductive Groups II, Academic Press, New York, 1992.

\end{thebibliography}
\end{document}